\documentclass[10pt,reqno]{amsart}
\usepackage[T1]{fontenc}
\usepackage[utf8]{inputenc}
\usepackage{lmodern}
\usepackage{amsmath,amsfonts,amsthm,amssymb,mathtools}
\usepackage{cite,enumitem,microtype}
\usepackage[english]{babel}
\usepackage[left=2.9cm,right=2.9cm,top=2.8cm,bottom=2.8cm]{geometry}
\usepackage[colorlinks=true,urlcolor=blue,citecolor=red,linkcolor=blue,
linktocpage,pdfpagelabels,bookmarksnumbered,bookmarksopen]{hyperref}
\allowdisplaybreaks
\numberwithin{equation}{section}
\newtheorem{theorem}{Theorem}[section]
\newtheorem{proposition}{Proposition}[section]
\newtheorem{lemma}{Lemma}[section]

\newtheorem{openproblem}{Open problem}
\theoremstyle{definition}

\theoremstyle{remark}
\newtheorem{remark}{Remark}[section]
\newcommand{\R}{\mathbb R}
\newcommand{\Hh}{H^1_0(\Omega)}
\newcommand{\dd}{\,dx}
\newcommand{\nod}{\mathrm{nod}}
\newcommand{\pc}{p_{\mathrm K}}
\newcommand{\mnd}{m_{\nod}}

\DeclareMathOperator{\dist}{dist}

\title[Normalized nodal Kirchhoff solutions]{Normalized nodal ground states for Kirchhoff equations: action characterization and two-peak concentration}
\author[V.~D.~R\u{a}dulescu]{Vicen\c{t}iu D. R\u{a}dulescu\textsuperscript{1,2}}
\address{\textsuperscript{1}\,AGH University of Krak\'ow, Faculty of Applied Mathematics,
	30-059 Krak\'ow, Poland}
\address{\textsuperscript{2}\,Brno University of Technology, Faculty of Electrical Engineering and Communication,
	Technick\'a 2848/10, 61600 Brno, Czech Republic}
\email{radulescu@agh.edu.pl}
\thanks{Corresponding author: Vicen\c{t}iu D. R\u{a}dulescu (\href{mailto:radulescu@agh.edu.pl}{\nolinkurl{radulescu@agh.edu.pl}}).}
\author[D.-B.~Wang]{Da-Bin Wang\textsuperscript{3}}
\address{\textsuperscript{3}\,Department of Mathematics, Shantou University,
	Shantou, 515063, People's Republic of China}
\email{wangdb96@163.com}
\author[H.~B.~Zhang]{Huabo Zhang\textsuperscript{4}}
\address{\textsuperscript{4}\,School of Mathematics and Statistics,
	Nantong University, Nantong, People's Republic of China}
\email{lutzhb@163.com}
\date{}
\hypersetup{pdftitle={Normalized nodal ground states for Kirchhoff equations: action characterization and two-peak concentration}
pdfauthor={Vicențiu D. Rădulescu, Da-Bin Wang, Huabo Zhang},
pdfsubject={Mathematical manuscript},
pdfkeywords={Kirchhoff equations; Normalized nodal solutions; Action ground states; Prescribed mass; Two-peak concentration; Finite-dimensional reduction; Asymptotic analysis}}

\begin{document}
\begin{abstract} We study least-energy normalized nodal solutions of a Kirchhoff equation with Dirichlet boundary conditions on smooth bounded domains. Our first main result establishes a variational connection between fixed-mass energy minimization and fixed-frequency action minimization: in the mass-subcritical range with $p>4$, every least-energy normalized nodal solution is a nodal action ground state at its own frequency, provided its mass exceeds an explicitly characterized threshold. We then investigate the two opposite mass regimes. As the mass tends to infinity, the positive and negative parts develop two sharply localized peaks, each carrying asymptotically half of the total mass. Their concentration centers approach optimal two-ball configurations determined solely by the geometry of the domain. In the small-mass regime, a finite-dimensional reduction near the second Dirichlet eigenspace identifies the limiting profiles and yields higher-order expansions of the least energy and the associated frequency. This analysis also covers the mass-supercritical range on star-shaped domains. Finally, we construct smooth planar domains for which the action-ground-state characterization fails at arbitrarily small masses. These results reveal a sharp distinction between the large-mass variational regime and the small-mass spectral regime for nonlocal Kirchhoff equations.

	\medskip
	\begin{flushleft}
	\end{flushleft}
	\smallskip
	\begin{flushleft}
	\end{flushleft}
\end{abstract}
\maketitle
\markboth{NORMALIZED NODAL KIRCHHOFF SOLUTIONS}{NORMALIZED NODAL KIRCHHOFF SOLUTIONS}

\tableofcontents
\section{Introduction and main results}\label{sec:intro}
The study of normalized solutions of nonlinear elliptic equations involves two complementary variational viewpoints: minimizing the energy under a prescribed mass constraint and minimizing the associated action at a fixed frequency. Although these formulations are closely related through the Lagrange multiplier, their equivalence is far from automatic, particularly for sign-changing solutions and nonlocal diffusion operators. The purpose of this paper is to investigate this relationship for Kirchhoff equations and to show how the nonlocal coupling between the positive and negative parts influences both their variational characterization and their asymptotic profiles.

We consider normalized nodal solutions of a Kirchhoff equation on a bounded domain. Let $\Omega\subset\R^N$, $N\ge1$, be a bounded domain with smooth boundary, and denote by $\Hh$ the closure of $C_c^\infty(\Omega)$ in $H^1(\Omega)$. Given $a,b>0$ and a mass $\mu>0$, we look for solutions with prescribed $L^2$ norm. Throughout the paper, the exponent $p$ satisfies
\begin{equation}\label{eq:basic}
	4<p<2^*,\qquad
	2^*=\begin{cases}2N/(N-2),&N\ge3,\\+\infty,&N=1,2.\end{cases}
\end{equation}
More precisely, we seek $u\in\Hh$ and a Lagrange multiplier $\lambda\in\R$ satisfying
\begin{equation}\label{eq:problem}
	\begin{cases}
		-\left(a+b\displaystyle\int_\Omega|\nabla u|^2\dd\right)\Delta u
		+\lambda u=|u|^{p-2}u&\text{in }\Omega,\\
		u=0&\text{on }\partial\Omega,\\
		\displaystyle\int_\Omega u^2\dd=\mu.
	\end{cases}
\end{equation}
Throughout the paper, $N\in\{1,2,3\}$ and the functions under consideration are real-valued. Further assumptions on the domain will be specified where needed. We call $u$ is \emph{nodal} if both parts $u^+=\max\{u,0\}$ and $u^-=\min\{u,0\}$ are nonzero.

The energy for \eqref{eq:problem} is
\begin{equation}\label{eq:energy}
	E(u)=\frac a2\int_\Omega|\nabla u|^2\dd
	+\frac b4\left(\int_\Omega|\nabla u|^2\dd\right)^2
	-\frac1p\int_\Omega|u|^p\dd.
\end{equation}
On the mass sphere
\[
S_\mu=\left\{u\in\Hh:\int_\Omega u^2\dd=\mu\right\}
\]
the critical points of $E$ are precisely the weak solutions of \eqref{eq:problem}, with the multiplier arising from the constraint. Testing the equation with $u$ gives
\begin{equation}\label{eq:frequency}
	\lambda(u)=\frac1\mu\left[
	\int_\Omega|u|^p\dd-a\int_\Omega|\nabla u|^2\dd
	-b\left(\int_\Omega|\nabla u|^2\dd\right)^2\right].
\end{equation}
Among all nodal solutions at a given mass, we are interested in those of least energy. To make this precise, set
\begin{align}
	\mathcal Z_\mu^{\nod}
	&=\{u\in S_\mu:(E|_{S_\mu})'(u)=0,\ u^+\ne0,\ u^-\ne0\},\label{eq:solutions}\\
	\mnd(\mu)&=\inf_{u\in\mathcal Z_\mu^{\nod}}E(u).\label{eq:least}
\end{align}
A function attaining \eqref{eq:least} is called a \emph{least energy normalized nodal solution}. Note that the infimum is taken over all nodal solutions with mass $\mu$, regardless of the value of their Lagrange multiplier.

Nodal Kirchhoff problems without a mass constraint have been studied both on bounded domains and in the whole space, by means of constrained minimization, invariant sets and other variational methods. See for examples, \cite{zhangperera,maozhang,figueiredonascimento,shuai,tang,lubounded,dengpengshuai,figueiredosantos,yenodal,dengshuai,cassani,sunli,linie}. Related problems involving critical growth and other nonlocal terms are considered in \cite{zhangcritical,zhangquasilinear,wangdabin2020}. For existence, multiplicity and qualitative properties of normalized Kirchhoff solutions in various settings, we refer to \cite{yesharp,luowang,qizou,helv,fengl,chentang,zhuliliang,wangchang,penghuizhang}.

For the problems \eqref{eq:problem}, Wang-Chang~\cite[Theorem~1.2]{wangchang2026} proved that a least energy normalized nodal solution exists for every mass in the Mass-subcritical range. Their result also covers sufficiently small masses at the critical exponent and, when the domain is star-shaped, in the supercritical range. Moreover, as the mass tends to zero, every family of least energy normalized nodal solutions, divided by the square root of the mass, approaches the unit sphere of the second Dirichlet eigenspace of the laplacian. We recall that their multiplier has the opposite sign to $\lambda$ in \eqref{eq:problem}. This convergence result will be used in our small-mass analysis.

For the local nonlinear Schr\"odinger equation, Pierotti-Verzini~\cite{pierotti} obtained existence results for normalized bound states on bounded domains, including sign-changing solutions with the mass ranges described through Dirichlet eigenvalues; see also \cite{noris,bartschsoave} for related normalized problems. A different perspective was developed by Dovetta-Serra-Tilli~\cite{dovettaserratilli}, who compared energy ground states at fixed mass with action ground states at fixed frequency. More recently, De Coster-Dovetta-Galant-Serra~\cite{action} characterized the masses of nodal action ground states and used the dependence of the action level on the frequency to study normalized nodal solutions and their least energy property. This leads naturally to the corresponding question for \eqref{eq:problem}, where the Kirchhoff operate is nonlocal.

Another ingredient in our study is a reduction argument near the second eigenspace of the laplacian. For a local semilinear equation, Correia-Figueira~\cite{correiafigueira} used Lyapunov-Schmidt reduction to analyze bifurcation near a multiple Dirichlet eigenvalue. They solved the equation in the complement of the eigenspace and reduced the remaining conditions to a finite-dimensional system. In a similar spirit, we eliminate the normal component and compare the energy on the second eigensphere, thereby refining the small-mass spectral limit of Wang-Chang~\cite{wangchang2026}.

Our first aim is to compare least energy normalized nodal solutions of \eqref{eq:problem} with nodal action ground states at their own frequency. We also investigate their behavior in the limits of large and small mass. A feature of the Kirchhoff problem is that its two sign parts are coupled through the gradient term:
\begin{equation}\label{eq:coupling}
	E(u)=E(u^+)+E(u^-)
	+\frac b2\left(\int_\Omega|\nabla u^+|^2\dd\right)
	\left(\int_\Omega|\nabla u^-|^2\dd\right).
\end{equation}

Let $0<\Lambda_1<\Lambda_2\le\Lambda_3\le\cdots$ denote the Dirichlet eigenvalues of the laplacian, repeated according to multiplicity. Since the domain is connected, $\Lambda_1$ is simple and a first eigenfunction can be chosen positive in $\Omega$.

The common Kirchhoff diffusion coefficient allows us to solve the coupled nodal scaling equations. To study the limiting profiles and the corrections to the energy and frequency at small mass, we use an eigenspace reduction as in \cite{correiafigueira}.

We write $\|v\|_r$ for the $L^r(\Omega)$ norm and equip $H^1_0(\Omega)$ with the norm $\|\nabla v\|_2$. Its dual space is $H^{-1}(\Omega)$, and $\langle f,v\rangle$ denotes the duality pairing; we use the same notation for other spaces and their duals. We also write $f[v]$ for the action of a functional $f$ on $v$. In a dual equation, a function $u$ represents the functional $v\mapsto\int_\Omega uv\,dx$. For $A\subset H^1_0(\Omega)$, we set $\operatorname{dist}_{H^1_0}(v,A)=\inf_{w\in A}\|v-w\|_{H^1_0}$. Unless otherwise specified, $C$ and $C_j$ denote positive constants that may change from one estimate to another.

For fixed $\lambda$, let
\begin{equation}\label{eq:action}
	I_\lambda(u)=E(u)+\frac\lambda2\int_\Omega u^2\dd.
\end{equation}
At a fixed frequency, we compare the action among nodal solutions of the equation. Accordingly, set
\begin{align}
	\mathcal C_\lambda^{\nod}
	&=\{u\in\Hh:u^\pm\ne0,\ I_\lambda'(u)=0\},\notag\\
	c_{\mathrm{act}}(\lambda)
	&=\inf_{u\in\mathcal C_\lambda^{\nod}}I_\lambda(u).
	\label{eq:actual-action-level}
\end{align}
A \emph{nodal action ground state} is a function attaining this infimum. In contrast with \eqref{eq:least}, the minimum achievements $u$ now have the same frequency, but their masses may be different. For the variational construction, we also introduce the nodal Nehari set and its minimum level:
\begin{align}
	\mathcal N_\lambda^{\nod}
	&=\{u\in\Hh:u^\pm\ne0,\ \langle I_\lambda'(u),u^+\rangle=\langle I_\lambda'(u),u^-\rangle=0\},\label{eq:Nehari}\\
	d(\lambda)&=\inf_{u\in\mathcal N_\lambda^{\nod}}I_\lambda(u),\qquad
	\mathcal G_\lambda=\{u\in\mathcal N_\lambda^{\nod}:I_\lambda(u)=d(\lambda)\}.
	\label{eq:ground}
\end{align}
\subsection{Main results}
We begin by introducing the constants needed for the action comparison.

Let $C_{N,p}>0$ be a constant for which the Gagliardo-Nirenberg inequality takes the form
\begin{equation}\label{eq:GN}
	\int_\Omega|u|^p\dd
	\le C_{N,p}
	\left(\int_\Omega u^2\dd\right)^{\frac{2N-(N-2)p}{4}}
	\left(\int_\Omega|\nabla u|^2\dd\right)^{\frac{N(p-2)}4}.
\end{equation}
Comparison with the quartic gradient term leads to the Kirchhoff mass-critical exponent
\begin{equation}\label{eq:critical}
	\pc=2+\frac8N.
\end{equation}
The terms mass-subcritical, mass-critical and mass-supercritical are used relative to this exponent.

Fix $C_p>0$ such that
\begin{equation}\label{eq:sobolev}
	\|v\|_{L^p(\Omega)}\le C_p\|\nabla v\|_{L^2(\Omega)},
	\qquad v\in\Hh.
\end{equation}

Choose $\delta>0$ such that
\begin{equation}\label{eq:delta-choice}
	0<\delta\le
	\min\left\{
	\frac{a(\Lambda_2-\Lambda_1)}2,\
	\frac{b\Lambda_1}{2}
	\left(\frac{a(\Lambda_2-\Lambda_1)}
	{2\Lambda_2 C_p^p}\right)^{2/(p-2)}
	\right\}.
\end{equation}
Set
\begin{equation}\label{eq:extended-constants}
	\ell_\delta=-a\Lambda_1-\delta,\qquad
	\kappa_\delta=\frac{a(\Lambda_2-\Lambda_1)-\delta}{\Lambda_2},
	\qquad
	\eta_\delta=\left(\frac{\kappa_\delta}{C_p^p}\right)^{2/(p-2)}.
\end{equation}
The frequency range used below is the left-closed, unbounded interval (closed ray)
\begin{equation}\label{eq:Jdelta}
	J_\delta=[\ell_\delta,\infty).
\end{equation}
The constants satisfy
\begin{equation}\label{eq:delta-gap}
	\kappa_\delta>0,\qquad
	\frac{\delta}{\Lambda_1}\le\frac{b\eta_\delta}{2}<b\eta_\delta.
\end{equation}

Our analysis leads to four complementary conclusions. First, we establish a fixed-frequency variational characterization of normalized nodal ground states and identify a mass threshold above which the two minimization procedures agree. Second, we obtain a sharp description of the large-mass regime, including the concentration scale, the asymptotic distribution of mass and the geometric selection of the two concentration centers. Third, we refine the small-mass spectral limit by reducing the constrained problem to a finite-dimensional variational problem on the second eigensphere. Finally, we show that the action characterization cannot, in general, be extended to arbitrarily small masses. The precise statements are collected below.

The first result concerns the action level at fixed frequency. For $p>4$, we prove that the level is attained and that its minimizers are compact under convergent variations of the frequency in $J_\delta$. The left and right derivatives of the level can then be expressed in terms of the masses of its minimizers.

\begin{theorem}\label{thm:action}
	Assume \eqref{eq:basic} and $p>4$. For every $\lambda\in J_\delta$, the level $d(\lambda)$ is positive and attained. Its minimizers are precisely the nodal action ground states; in particular,
	$d(\lambda)=c_{\mathrm{act}}(\lambda)$ and every $u\in\mathcal G_\lambda$ is a nodal weak solution of the equation in \eqref{eq:problem}. Suppose that $\lambda_n\in J_\delta$, $\lambda_n\to\lambda\in J_\delta$ and $u_n\in\mathcal G_{\lambda_n}$. Then $d(\lambda_n)\to d(\lambda)$, and a subsequence of $u_n$ converges strongly in $\Hh$ to an element of $\mathcal G_\lambda$.
	
	The function $d(\lambda)$ is strictly increasing and locally Lipschitz continuous on $J_\delta$ in its relative topology. At every $\lambda>\ell_\delta$, its left and right derivatives satisfy
	\begin{equation}\label{eq:dder-main}
		d'_+(\lambda)=\frac12\min_{u\in\mathcal G_\lambda}\int_\Omega u^2\dd,
		\qquad
		d'_-(\lambda)=\frac12\max_{u\in\mathcal G_\lambda}\int_\Omega u^2\dd,
	\end{equation}
	while at the left endpoint,
	\begin{equation}\label{eq:endpoint-derivative}
		d'_+(\ell_\delta)=\frac12\min_{u\in\mathcal G_{\ell_\delta}}\int_\Omega u^2\dd.
	\end{equation}
	If $\lambda_*>\ell_\delta$ is a local minimum of $d(\lambda)-\mu\lambda/2$, then every element of $\mathcal G_{\lambda_*}$ has mass $\mu$.
\end{theorem}

For $4<p<\min\{\pc,2^*\}$, set
\begin{equation}\label{eq:muA}
	\mu_A:=\inf_{\lambda>0}\frac{2d(\lambda)}\lambda.
\end{equation}

By Wang--Chang~\cite[Theorem~1.2]{wangchang2026}, in this range a least energy normalized nodal solution exists for every $\mu>0$. The following result characterizes the sign of its least energy.

\begin{theorem}\label{thm:all-masses}
	Assume $4<p<\min\{\pc,2^*\}$. The infimum in \eqref{eq:muA} is attained, $\mu_A\in(0,\infty)$, and
	\[
	\mnd(\mu)>0\quad(0<\mu<\mu_A),\qquad
	\mnd(\mu_A)=0,\qquad
	\mnd(\mu)<0\quad(\mu>\mu_A).
	\]
\end{theorem}
Next, we notice some notations. For $\mu>0$, define
\begin{equation}\label{eq:nonpositive-barrier}
	L(\mu)=\frac{a(p-2)\Lambda_1}{2p}\mu
	+\frac{b(p-4)\Lambda_1^2}{4p}\mu^2.
\end{equation}
For $\ell_\delta\le\ell\le0$ and $\lambda>\ell$, let $\rho_\ell(\lambda)$ be the unique positive root of
\begin{equation}\label{eq:rho-cutoff}
	L\big(\mu\big)
	+\left(\frac\lambda2-\frac\ell p\right)\mu=d(\lambda).
\end{equation}
In fact, let
\[
A=\frac{b(p-4)\Lambda_1^2}{4p},\qquad
B=\frac{a(p-2)\Lambda_1}{2p}+\frac{\lambda}{2}-\frac{\ell}{p},
\]
we obtain $A\mu^2+B\mu-d(\lambda)=0$. Since $p>4$ and $b>0$, we have
$A>0$. Also $\lambda>\ell\ge\ell_\delta$, so Theorem~\ref{thm:action}
gives $d(\lambda)>0$. Hence $\sqrt{B^2+4A d(\lambda)}>|B|$, and the
two roots satisfy
\[
\frac{-B-\sqrt{B^2+4A d(\lambda)}}{2A}<0<
\frac{-B+\sqrt{B^2+4A d(\lambda)}}{2A}=\rho_\ell(\lambda).
\]
Set
\begin{align}
	T(\ell,\lambda)&=\max\left\{\frac{2(d(\lambda)-d(\ell))}{\lambda-\ell},\ \rho_\ell(\lambda)\right\},\label{eq:comparison-T}\\
	\mu_+=\inf_{\lambda>0}T(0,\lambda),\;
	\mu_{\mathrm{cmp}}&=\inf_{\substack{\ell_\delta\le\ell\le0\\\lambda>\ell}}T(\ell,\lambda).
	\label{eq:optimized-thresholds}
\end{align}
For any fixed $\lambda_0>0$, Theorem~\ref{thm:action} gives
$0<d(0),d(\lambda_0)<\infty$. The defining quadratic for
$\rho_0(\lambda_0)$ has a finite positive root. Consequently,
\[
\mu_{\mathrm{cmp}}\le\mu_+\le T(0,\lambda_0)<\infty.
\]
We also define
\begin{align*}
	\mu_\delta&:=\inf\left\{\int_\Omega u^2\dd:\lambda\in J_\delta,\ u\in\mathcal G_\lambda\right\},\\
	\mu_{\mathrm{act}}&:=\inf\left\{\int_\Omega u^2\dd:\lambda\ge-a\Lambda_1,\ u\in\mathcal G_\lambda\right\},\\
	b_\delta&:=b-\frac\delta{\Lambda_1\eta_\delta}>0,
\end{align*}
where the positivity of $b_\delta$ follows from \eqref{eq:delta-gap}.

The derivative formulas allow us to select the mass of an action ground state by minimizing $d(\lambda)-\mu\lambda/2$. To compare the resulting state with every least energy nodal solution, we also need to control solutions whose frequencies lie below the chosen cutoff. This leads to the following thresholds.

\begin{theorem}\label{thm:optimized-comparison}
	Assume $4<p<\min\{\pc,2^*\}$. The thresholds satisfy
	\begin{equation}\label{eq:improved-order}
		0<\mu_\delta<\mu_{\mathrm{cmp}}\le\mu_+<\mu_A.
	\end{equation}
	For every $\mu\ge\mu_{\mathrm{cmp}}$, each least energy normalized nodal solution is a nodal action ground state at its own frequency $\lambda_{\mu}$, which is greater than $\ell_\delta$. If $\mu\ge\mu_+$, every least energy normalized nodal solution has positive frequency.
	If $\mu>T(\ell,\lambda)$ for an admissible pair $(\ell,\lambda)$, then
	\begin{equation}\label{eq:cutoff-energy-level}
		\mnd(\mu)=\min_{\nu\ge\ell}\left(d(\nu)-\frac{\mu\nu}{2}\right),
	\end{equation}
	and every minimizing frequency is greater than $\ell$. For $\mu\ge\mu_+$, we have
	\begin{equation}\label{eq:large-level}
		\mnd(\mu)=\min_{\nu\ge0}\left(d(\nu)-\frac{\mu\nu}{2}\right).
	\end{equation}
	At any minimizing frequency in these formulas, every nodal action ground state has mass $\mu$ and energy $\mnd(\mu)$.
\end{theorem}

We next turn to the behavior of least energy nodal solutions as the mass becomes large. Let $Q$ be the positive radial ground state, centered at zero, of
\[
-\Delta Q+Q=Q^{p-1}\quad\text{in }\R^N,\qquad Q\in H^1(\R^N),
\]
and set
\[
A_Q=\int_{\R^N}|\nabla Q|^2dx,\qquad M_Q=\int_{\R^N}Q^2dx,
\qquad P_Q=A_Q+M_Q=\int_{\R^N}Q^pdx,
\qquad m_Q=\frac{A_Q}{N}.
\]
For $x,y\in\overline\Omega$, we define
\begin{equation}\label{geo:packing}
	\Phi(x,y)=\min\left\{\dist(x,\partial\Omega),\dist(y,\partial\Omega),
	\frac{|x-y|}{2}\right\},\qquad
	R_2=\max_{\overline\Omega\times\overline\Omega}\Phi>0.
\end{equation}
After denote the set of maximizing ordered pairs by $\mathcal P_2$, $R_2$ is the largest radius of two disjoint open balls contained in $\Omega$.

\begin{theorem}\label{geo:mass-theorem}
	Assume $1\le N\le3$, $a,b>0$, and
	$4<p<\min\{2+8/N,2^*\}$. Let $\Omega$ be a smooth bounded domain. There exists a finite constant $M>0$ such that, for every $\mu\ge M$ and every least energy normalized nodal solution $u_\mu$ with multiplier $\lambda_\mu$, one has $\lambda_\mu>0$ and the conclusions below hold. As $\mu\to\infty$, uniformly over all such solutions, $\lambda_\mu\to\infty$. Define
	$
	c_\mu=a+b\|\nabla u_\mu\|_2^2,$ then
	$\varepsilon_\mu=\sqrt{c_\mu/\lambda_\mu}\longrightarrow0.$
	
	\begin{enumerate}[label=\textup{(\roman*)},leftmargin=*]
		\item The function $u_\mu$ has exactly one positive local maximum $x_\mu^+$ and one negative local minimum $x_\mu^-$. These are also its global maximum and minimum, respectively, and $u_\mu$ has exactly two nodal domains. Extending $u_\mu$ by zero outside $\Omega$, we have
		\begin{align}
			\lambda_\mu^{-1/(p-2)}u_\mu^+(x_\mu^++\varepsilon_\mu\,\cdot)
			&\longrightarrow Q\quad\text{strongly in }H^1(\R^N),\notag\\
			-\lambda_\mu^{-1/(p-2)}u_\mu^-(x_\mu^-+\varepsilon_\mu\,\cdot)
			&\longrightarrow Q\quad\text{strongly in }H^1(\R^N).
			\label{geo:strong-signs}
		\end{align}
		The peak locations satisfy
		\begin{equation}\label{geo:mass-packing}
			\Phi(x_\mu^+,x_\mu^-)\longrightarrow R_2,\qquad
			\dist\big((x_\mu^+,x_\mu^-),\mathcal P_2\big)\longrightarrow0.
		\end{equation}
		Define
		\[
		r_\mu(y)=\lambda_\mu^{-1/(p-2)}u_\mu(\varepsilon_\mu y)
		-Q\left(y-\frac{x_\mu^+}{\varepsilon_\mu}\right)
		+Q\left(y-\frac{x_\mu^-}{\varepsilon_\mu}\right),
		\]
		and note that
		\begin{equation}\label{geo:strong-remainder}
			\|r_\mu\|_{H^1(\R^N)}+\|r_\mu\|_{L^\infty(\R^N)}\longrightarrow0.
		\end{equation}
		The packing defect satisfies
		\begin{align}
			0\le R_2-\Phi(x_\mu^+,x_\mu^-)
			&\le\frac{N-1}{2}\varepsilon_\mu|\log\varepsilon_\mu|+C\varepsilon_\mu.
			\label{geo:main-rate}
		\end{align}
		\begin{equation}\label{geo:mass-split-main}
			\frac{\|u_\mu^+\|_2^2}{\mu}\longrightarrow\frac12,
			\qquad \frac{\|u_\mu^-\|_2^2}{\mu}\longrightarrow\frac12.
		\end{equation}
		Along any sequence for which $x_\mu^\pm\to x^\pm$, the functions
		$v_\mu=\lambda_\mu^{-1/(p-2)}u_\mu$ tend to zero in
		$C^1_{\rm loc}(\Omega\setminus\{x^+,x^-\})$.
		\item Set
		\[
		D=8-N(p-2),\qquad \sigma=\frac{(4-N)(p-2)}D,
		\qquad \tau=\frac{p-4}D,
		\qquad K=2M_Q(2bA_Q)^{N/(4-N)}.
		\]
		Then
		\begin{align}
			\lambda_\mu&\sim K^{-\sigma}\mu^\sigma,&
			\varepsilon_\mu&\sim(2bA_Q)^{1/(4-N)}K^\tau\mu^{-\tau},
			\label{geo:mass-scale}\\
			0\le R_2-\Phi(x_\mu^+,x_\mu^-)&\le C\mu^{-\tau}\log\mu.
			\label{geo:mass-rate}
		\end{align}
		For $N=1$, the last bound can improves to $C\mu^{-\tau}$.
		The diffusion coefficient and the least nodal energy satisfy
		\begin{align}
			c_\mu&\sim C_c\mu^{(\sigma+1)/2},&
			C_c&=\left(\frac{bA_Q}{M_Q}\right)^{1/2}K^{-\sigma/2},
			\label{geo:mass-diffusion}\\
			\mnd(\mu)&\sim-\frac{K^{-\sigma}}{2(\sigma+1)}\mu^{\sigma+1}.
			\label{geo:mass-energy}
		\end{align}
		In particular, $c_\mu\to\infty$, whereas $c_\mu/\lambda_\mu=\varepsilon_\mu^2\to0$.
		\item Every sequence $\mu_n\to\infty$ has a subsequence such that
		$(x_{\mu_n}^+,x_{\mu_n}^-)\to(x^+,x^-)\in\mathcal P_2$ and, as measures on $\overline\Omega$,
		\begin{equation}\label{geo:mass-measures}
			\frac{|u_{\mu_n}^\pm|^2}{\mu_n}\,dx\ \rightharpoonup\ \frac12\delta_{x^\pm},
			\qquad
			\frac{|u_{\mu_n}|^2}{\mu_n}\,dx\ \rightharpoonup\
			\frac12\delta_{x^+}+\frac12\delta_{x^-}.
		\end{equation}
		Each limiting pair satisfies
		\begin{equation}\label{geo:macroscopic-separation}
			\dist(x^\pm,\partial\Omega)\ge R_2,\qquad |x^+-x^-|\ge2R_2.
		\end{equation}
		If the optimal unordered pair is unique, the centers converge to it up to interchange. On $(0,L)$, the limiting centers are $L/4$ and $3L/4$, up to interchange. On $B_R(0)$, every limiting pair is $((R/2)e,-(R/2)e)$ for some $e\in\mathbb S^{N-1}$.
	\end{enumerate}
\end{theorem}

\begin{remark}\label{geo:NW-remark}
	Noussair and Wei~\cite[Theorem~1.1 and Remark~1.2]{geo:NW} studied the local perturbation equation
	\[
	-\eta^2\Delta v+v=|v|^{p-2}v\quad\text{in }\Omega,\qquad v=0\quad\text{on }\partial\Omega.
	\]
	As the prescribed parameter $\eta$ tends to zero, their least energy nodal solution develops two opposite peaks selected by the same functional $\Phi$. Theorem~\ref{geo:mass-theorem} establishes the corresponding concentration result for the Kirchhoff problem at prescribed mass, with the solution-dependent scale $\varepsilon_\mu$. Although the rescaled function $v_\mu=\lambda_\mu^{-1/(p-2)}u_\mu$ solves the local equation above with $\eta=\varepsilon_\mu$, its local least energy property does not follow from rescaling. Our proof uses instead Theorem~\ref{thm:optimized-comparison} and the identity \eqref{geo:square}.
\end{remark}

To state the small-mass result, let
\begin{align}
	V_2&=\{\phi\in\Hh:-\Delta\phi=\Lambda_2\phi\},
	&\mathbb S_2&=\left\{\phi\in V_2:\int_\Omega\phi^2\dd=1\right\},\label{eq:sphere2}\\
	K_2&=\max_{\phi\in\mathbb S_2}\int_\Omega|\phi|^p\dd,
	&\mathcal K_2&=\left\{\phi\in\mathbb S_2:\int_\Omega|\phi|^p\dd=K_2\right\}.
	\label{eq:K2}
\end{align}
Both $\mathbb S_2$ and $\mathcal K_2$ are nonempty compact subsets of $\Hh$. By the small-mass convergence result in \cite{wangchang2026}, the normalized profiles approach $\mathbb S_2$. The reduction below refines this limit: minimizing the reduced energy on the eigensphere selects the limiting profiles and retains the contribution of the Kirchhoff term in the next-order expansion.

\begin{theorem}\label{thm:small}
	Assume \eqref{eq:basic}, and suppose that either
	\begin{enumerate}[label=\textup{(\roman*)},leftmargin=*]
		\item $p\le\pc$; or
		\item $p>\pc$ and $\Omega$ is star-shaped with a $C^2$ boundary.
	\end{enumerate}
	There exists $\mu_s>0$ such that, for every $0<\mu<\mu_s$, each least energy normalized nodal solution $u_\mu$ is obtained by minimizing the reduced energy constructed in Section~\ref{sec:reduction} on $\mathbb S_2$. Moreover, as $\mu\downarrow0$, uniformly over these solutions,
	\begin{equation}\label{eq:selection-main}
		\dist_{H^1_0}\left(\frac{u_\mu}{\sqrt\mu},\mathcal K_2\right)\longrightarrow0.
	\end{equation}
	As $\mu\downarrow0$,
	\begin{equation}\label{eq:smallenergy-main}
		\mnd(\mu)=\frac{a\Lambda_2}{2}\mu+\frac{b\Lambda_2^2}{4}\mu^2
		-\frac{K_2}{p}\mu^{p/2}+O(\mu^{p-1}).
	\end{equation}
	Uniformly over all least energy normalized nodal solutions $u_\mu$,
	\begin{align}
		\int_\Omega|\nabla u_\mu|^2\dd
		&=\Lambda_2\mu+O(\mu^{p-1}),\label{eq:smallgradient-main}\\
		\lambda(u_\mu)
		&=-a\Lambda_2-b\Lambda_2^2\mu
		+K_2\mu^{(p-2)/2}+O(\mu^{p-2}).\label{eq:smallfrequency-main}
	\end{align}
\end{theorem}

\begin{remark}
	The existence of the solutions in Theorem~\ref{thm:small} and convergence to $\mathbb S_2$ follow from Wang-Chang~\cite[Theorem~1.2]{wangchang2026}. The expansion above identifies the first selection within that eigenspace. For sufficiently small mass, $\mnd(\mu)>0$ and the frequency satisfies $\lambda(u_\mu)<-a\Lambda_2$.
\end{remark}

The comparison above holds for masses above a threshold. Since the frequency of a least energy normalized nodal solution approaches $-a\Lambda_2$ as the mass tends to zero, one may ask whether the action characterization remains valid for small masses. The following counterexample shows that this need not be the case: at the same frequency, there is a competing nodal solution with negative action.

\begin{theorem}\label{thm:counter-main}
	For every $p\in(4,6]$, there exist a smooth bounded domain $\Omega\subset\R^2$ and a number $b>0$ with the following property. For $a=1$ and all sufficiently small $\mu>0$, the least energy normalized nodal solutions form one pair $\{u_\mu,-u_\mu\}$. At the same frequency $\lambda(u_\mu)$, a nodal solution $w_\mu$ satisfies
	\begin{equation}\label{eq:counter-main}
		I_{\lambda(u_\mu)}(w_\mu)<0,\qquad
		I_{\lambda(u_\mu)}(w_\mu)<I_{\lambda(u_\mu)}(u_\mu).
	\end{equation}
	Consequently, $u_\mu$ minimizes neither the action among nodal solutions at its frequency nor the action on the nodal Nehari set.
\end{theorem}

The nodal projection is constructed in Section~\ref{sec:projection}. Sections~\ref{sec:parameters}-\ref{sec:reduction} prove the action comparison and the large and small-mass results. The counterexample is proved in Section~\ref{sec:counter}.

\section{Nodal Nehari projection and variational framework}\label{sec:projection}
Throughout this section, let $p>4$ and $\lambda\in J_\delta$.

Given a nodal function $v\in\Hh$, set
\[
A_\pm=\int_\Omega|\nabla v^\pm|^2\dd,\qquad
M_\pm=\int_\Omega|v^\pm|^2\dd,\qquad
B_\pm=\int_\Omega|v^\pm|^p\dd,
\]
and define $F:[0,\infty)^2\to\R$ by $F(t,s)=I_\lambda(tv^++sv^-)$.

\begin{lemma}\label{lem:projection}
	For every nodal $v\in\Hh$, there is exactly one pair $(t,s)\in(0,\infty)^2$ such that $tv^++sv^-\in\mathcal N_\lambda^{\nod}$. This pair is the unique global maximizer of $F(t,s)$ on $[0,\infty)^2$. The Hessian of $F$ at this pair is negative definite, and the projection factors depend smoothly on $\lambda$ and the six integral coefficients near the projection.
\end{lemma}
\begin{proof}
	\noindent\textbf{Step 1. Reduction to a scalar equation.}
	The gradients of $v^+$ and $v^-$ have disjoint supports up to a null set. Consequently,
	\begin{equation}
		F(t,s)=\frac{t^2}{2}(aA_++\lambda M_+)+\frac{s^2}{2}(aA_-+\lambda M_-)
		+\frac b4(t^2A_++s^2A_-)^2-\frac{t^p}{p}B_+-\frac{s^p}{p}B_-.
		\label{eq:fiber}
	\end{equation}
	For $t,s>0$, the critical-point equations are
	\begin{equation}\label{eq:coupled-fiber}
		\begin{cases}
			aA_++\lambda M_++bt^2A_+^2+bs^2A_+A_-=t^{p-2}B_+,\\
			aA_-+\lambda M_-+bt^2A_+A_-+bs^2A_-^2=s^{p-2}B_-.
		\end{cases}
	\end{equation}
	Put
	\[
	c_0=\max\left\{a,-\frac{\lambda M_+}{A_+},-\frac{\lambda M_-}{A_-}\right\}
	\le a+\frac\delta{\Lambda_1}.
	\]
	With $c=a+b(t^2A_++s^2A_-)$, the equations imply $c>c_0$ and
	\begin{equation}\label{eq:factors}
		t=\left(\frac{cA_++\lambda M_+}{B_+}\right)^{1/(p-2)},\qquad
		s=\left(\frac{cA_-+\lambda M_-}{B_-}\right)^{1/(p-2)}.
	\end{equation}
	Conversely, these factors solve \eqref{eq:coupled-fiber} precisely when
	\begin{align}
		G(c):={}&c-a-bA_+\left(\frac{cA_++\lambda M_+}{B_+}\right)^{2/(p-2)}\notag\\
		&-bA_-\left(\frac{cA_-+\lambda M_-}{B_-}\right)^{2/(p-2)}=0.
		\label{eq:scalar}
	\end{align}
	The two sign parts span a two-dimensional space. Its maximum Rayleigh quotient is $\max\{A_+/M_+,A_-/M_-\}$. By the minimax characterization of $\Lambda_2$, we can choose $\sigma\in\{+,-\}$ with $A_\sigma/M_\sigma\ge\Lambda_2$. Then
	\begin{equation}\label{eq:high-Rayleigh}
		aA_\sigma+\lambda M_\sigma\ge\kappa_\delta A_\sigma.
	\end{equation}
	For $\lambda<0$, the left-hand side is at least $(a+\lambda/\Lambda_2)A_\sigma$; for $\lambda\ge0$, it is at least $aA_\sigma$. The Sobolev inequality therefore gives
	\[
	A_\sigma\left(\frac{c_0A_\sigma+\lambda M_\sigma}{B_\sigma}\right)^{2/(p-2)}
	\ge A_\sigma\left(\frac{\kappa_\delta A_\sigma}{C_p^p A_\sigma^{p/2}}\right)^{2/(p-2)}=\eta_\delta.
	\]
	Consequently,
	\begin{equation}\label{eq:extended-G-bound}
		G(c_0)\le\frac\delta{\Lambda_1}-b\eta_\delta<0.
	\end{equation}
	For $c>c_0$, differentiation yields
	\begin{align}
		G'(c)&=1-\frac{2b}{p-2}\sum_{\sigma\in\{+,-\}}
		\frac{A_\sigma^2}{B_\sigma}\left(\frac{cA_\sigma+\lambda M_\sigma}{B_\sigma}\right)^{\frac{4-p}{p-2}},\label{eq:Gfirst}\\
		G''(c)&=\frac{2b(p-4)}{(p-2)^2}\sum_{\sigma\in\{+,-\}}
		\frac{A_\sigma^3}{B_\sigma^2}\left(\frac{cA_\sigma+\lambda M_\sigma}{B_\sigma}\right)^{\frac{6-2p}{p-2}}>0.
		\label{eq:Gsecond}
	\end{align}
	Since $2/(p-2)<1$, $G(c)\to\infty$ as $c\to\infty$. Strict convexity and \eqref{eq:extended-G-bound} give a unique zero $c_*>c_0$, with
	\[
	G'(c_*)\ge\frac{G(c_*)-G(c_0)}{c_*-c_0}>0.
	\]
	The unique positive critical pair follows from \eqref{eq:factors}.
	
	\medskip
	\noindent\textbf{Step 2. Global maximality and nondegeneracy.}
	Put $r=(t^2+s^2)^{1/2}$, $B_0=\min\{B_+,B_-\}>0$, and
	\[
	C_2=\frac12\max_{\tau\in\{+,-\}}|aA_\tau+\lambda M_\tau|,
	\qquad
	C_4=\frac b4\max\{A_+,A_-\}^2.
	\]
	Since $t^p+s^p\ge2^{1-p/2}r^p$, \eqref{eq:fiber} yields
	\[
	F(t,s)\le C_2r^2+C_4r^4-\frac{B_0\,2^{1-p/2}}p\,r^p
	\longrightarrow-\infty\qquad(r\to\infty).
	\]
	Thus $F$ attains its maximum on $[0,\infty)^2$.
	
	Let $\sigma$ be the sign chosen in \eqref{eq:high-Rayleigh}. For $h>0$,
	\[
	I_\lambda(hv^\sigma)
	=\frac{h^2}{2}(aA_\sigma+\lambda M_\sigma)
	+\frac{bh^4}{4}A_\sigma^2-\frac{h^p}{p}B_\sigma
	\ge\frac{\kappa_\delta A_\sigma}{2}h^2
	-\frac{B_\sigma}{p}h^p.
	\]
	The right-hand side is positive for sufficiently small $h>0$, so the
	origin is not a maximizer.
	
	If $w=t v^{-\sigma}$ with $t>0$, adding the missing sign gives
	$$
	I_\lambda(w+h v^\sigma)-I_\lambda(w)
	=\frac{h^2}{2}\left(aA_\sigma+\lambda M_\sigma
	+bt^2A_{-\sigma}A_\sigma\right)+\frac{bh^4}{4}A_\sigma^2-\frac{h^p}{p}B_\sigma
	\ge\frac{\kappa_\delta A_\sigma}{2}h^2
	-\frac{B_\sigma}{p}h^p>0
	$$
	for sufficiently small $h>0$. Thus such a boundary point cannot maximize
	$F$.
	
	It remains to exclude a boundary maximum $w=t v^\sigma$, $t>0$.
	At this point the derivative along the occupied axis vanishes, so
	\[
	\int_\Omega|w|^p\dd
	=a\int_\Omega|\nabla w|^2\dd+\lambda\int_\Omega w^2\dd
	+b\left(\int_\Omega|\nabla w|^2\dd\right)^2
	\ge\kappa_\delta\int_\Omega|\nabla w|^2\dd.
	\]
	Writing $A_w=\int_\Omega|\nabla w|^2\dd$, the Sobolev inequality gives
	\[
	\kappa_\delta A_w\le C_p^p A_w^{p/2},
	\qquad A_w\ge
	\left(\frac{\kappa_\delta}{C_p^p}\right)^{2/(p-2)}
	=\eta_\delta.
	\]
	By Poincar\'e's inequality and $\lambda\ge\ell_\delta$,
	\[
	aA_{-\sigma}+\lambda M_{-\sigma}
	\ge-\frac{\delta}{\Lambda_1}A_{-\sigma},
	\qquad
	aA_{-\sigma}+\lambda M_{-\sigma}+bA_wA_{-\sigma}
	\ge\left(b\eta_\delta-\frac{\delta}{\Lambda_1}\right)A_{-\sigma}>0.
	\]
	Consequently, for sufficiently small $h>0$,
	$$
	I_\lambda(w+h v^{-\sigma})-I_\lambda(w)
	=\frac{h^2}{2}
	\left(aA_{-\sigma}+\lambda M_{-\sigma}+bA_wA_{-\sigma}\right)+\frac{bh^4}{4}A_{-\sigma}^2-\frac{h^p}{p}B_{-\sigma}>0,
	$$
	contradicting maximality. Therefore the maximum is interior and, by
	Step 1, is the unique positive critical point.
	
	To prove nondegeneracy, replace $v$ by its projection and work at $(t,s)=(1,1)$. Then
	\begin{equation}\label{eq:Nidentity}
		B_\pm=aA_\pm+\lambda M_\pm+b(A_++A_-)A_\pm,
	\end{equation}
	and the negative Hessian is
	\begin{equation}\label{eq:Mmatrix}
		\mathsf M=\begin{pmatrix}
			(p-2)B_+-2bA_+^2&-2bA_+A_-\\
			-2bA_+A_-&(p-2)B_{-}-2bA_-^2
		\end{pmatrix}.
	\end{equation}
	At the scalar root $c_*=a+b(A_++A_-)$, \eqref{eq:Gfirst} becomes
	\[
	G'(c_*)=1-\frac{2b}{p-2}\left(\frac{A_+^2}{B_+}+\frac{A_-^2}{B_-}\right)>0.
	\]
	For $(x,y)\in\R^2$, weighted Cauchy-Schwarz gives
	\[
	(A_+x+A_-y)^2\le\left(\frac{A_+^2}{B_+}+\frac{A_-^2}{B_-}\right)(B_+x^2+B_-y^2),
	\]
	and hence
	\[
	(x,y)\mathsf M(x,y)^T\ge(p-2)G'(c_*)(B_+x^2+B_-y^2).
	\]
	Thus $\mathsf M$ is positive definite. The Hessian for the original $v$ is obtained by an invertible diagonal congruence. It is therefore negative definite at the critical pair. The implicit function theorem applied to \eqref{eq:coupled-fiber} gives smooth dependence of the projection factors.
\end{proof}

\begin{remark}
	For every $\lambda\in J_\delta$, the projection gives
	\begin{equation}\label{eq:minmax-action}
		d(\lambda)=\inf_{v^\pm\ne0}\ \max_{t,s\ge0}I_\lambda(tv^++sv^-).
	\end{equation}
\end{remark}

\section{Nodal action ground states and frequency dependence}\label{sec:parameters}
This section is devoted to the proof of Theorem~\ref{thm:action}.

\begin{proof}
	\noindent\textbf{Step 1. Bounds on the nodal parts.}
	Fix $\lambda\in J_\delta$ and $u\in\mathcal N_\lambda^{\nod}$. Choose $\sigma\in\{+,-\}$ so that $u^\sigma$ has Rayleigh quotient at least $\Lambda_2$. Set
	\[
	A=\int_\Omega|\nabla u|^2\dd,\qquad A_\pm=\int_\Omega|\nabla u^\pm|^2\dd.
	\]
	The nodal Nehari identities $\langle I_\lambda'(u),u^\pm\rangle=0$
	give, for each sign,
	\begin{equation}\label{eq:nodal-component-identity}
		\int_\Omega|u^\pm|^p\dd
		=aA_\pm+\lambda\int_\Omega|u^\pm|^2\dd+bAA_\pm.
	\end{equation}
	In particular, \eqref{eq:high-Rayleigh} and the Sobolev inequality yield
	\[
	\kappa_\delta A_\sigma\le\int_\Omega|u^\sigma|^p\dd\le C_p^p A_\sigma^{p/2},
	\qquad A\ge A_\sigma\ge\eta_\delta.
	\]
	Then, $aA_\pm+\lambda\int|u^\pm|^2\ge-\delta A_\pm/\Lambda_1$. Write
	$k_\delta:=b\eta_\delta-\delta/\Lambda_1>0$. It follows that
	\begin{equation}\label{eq:extended-nonvanishing}
		\int_\Omega|u^\pm|^p\dd\ge k_\delta A_\pm.
	\end{equation}
	Combining this with the Sobolev inequality yields
	\begin{equation}\label{eq:nonvanishing}
		A_\pm\ge\left(\frac{k_\delta}{C_p^p}\right)^{2/(p-2)},\qquad
		\int_\Omega|u^\pm|^p\dd\ge k_\delta\left(\frac{k_\delta}{C_p^p}\right)^{2/(p-2)}.
	\end{equation}
	Adding \eqref{eq:nodal-component-identity} for the two signs and substituting into the action gives
	\begin{equation}
		I_\lambda(u)
		=\frac{p-2}{2p}\left(aA+\lambda\int_\Omega u^2\dd\right)+\frac{b(p-4)}{4p}A^2
		\ge -\frac{(p-2)\delta}{2p\Lambda_1}A+\frac{b(p-4)}{4p}A^2.
		\label{eq:extended-coercive}
	\end{equation}
	Every minimizing sequence is consequently bounded. For a positive lower bound on the action, we put $w=u^\sigma/\sqrt{A_\sigma}$ and choose $t_0>0$ so small that $C_p^p t_0^{p-2}/p\le\kappa_\delta/4$. The fiber maximum property then yields
	\[
	I_\lambda(u)\ge I_\lambda(t_0w)\ge\frac{\kappa_\delta}{2}t_0^2-\frac{C_p^p}{p}t_0^p\ge\frac{\kappa_\delta t_0^2}{4}>0.
	\]
	The nodal Nehari set is nonempty by Lemma~\ref{lem:projection}, so $0<d(\lambda)<\infty$.
	
	\medskip
	\noindent\textbf{Step 2. Attainment of the action level.}
	Let $u_n$ be a minimizing sequence. After passing to a subsequence, $u_n\rightharpoonup u$ in $\Hh$ and $u_n\to u$ in $L^2(\Omega)\cap L^p(\Omega)$. The positive and negative parts also converge strongly in these Lebesgue spaces. Both sequences are bounded in $\Hh$. After passing to a further subsequence, their weak limits in $\Hh$ coincide with $u^+$ and $u^-$ by the strong $L^2$ convergence. By \eqref{eq:nonvanishing}, both parts of $u$ are nonzero. Passing to a further subsequence, write
	\[
	\int_\Omega|\nabla u_n^\pm|^2\dd\longrightarrow R_\pm,
	\qquad A_\pm:=\int_\Omega|\nabla u^\pm|^2\dd\le R_\pm.
	\]
	Choose the unique $t,s>0$ such that $z=tu^++su^-\in\mathcal N_\lambda^{\nod}$. The fiber maximum property gives
	\[
	I_\lambda(u_n)\ge I_\lambda(tu_n^++su_n^-).
	\]
	The mass and nonlinear terms converge strongly. Expanding the two gradient terms and taking the limit therefore gives
	\begin{equation}
		d(\lambda)\ge I_\lambda(z)
		+\frac a2\big[t^2(R_+-A_+)+s^2(R_{-}-A_-)\big]+\frac b4\big[(t^2R_++s^2R_-)^2-(t^2A_++s^2A_-)^2\big].
		\label{eq:defect}
	\end{equation}
	The first term is at least $d(\lambda)$. Both differences on the right are nonnegative because $R_\pm\ge A_\pm$. Equality must therefore hold throughout. Since $a,t,s>0$, we conclude that $
	R_+=A_+$ and $ R_-=A_-$.
	
	Weak convergence of $u_n^\pm$ in $\Hh$, together with convergence of their norms, implies $u_n^\pm\to u^\pm$ strongly in $\Hh$. Thus $u_n\to u$ strongly. Passing to the limit in \eqref{eq:nodal-component-identity} and in the action yields $u\in\mathcal G_\lambda$.
	
	\medskip
	\noindent\textbf{Step 3. Criticality of the minimizer.}
	Lemma~\ref{lem:projection} gives a positive definite matrix $\mathsf M$ at a minimizer. It remains to prove that $I_\lambda'(u)=0$. Suppose otherwise.
	Choose a unit vector $e\in\Hh$, a number $\alpha>0$, and $r_0>0$ such that
	\[
	I_\lambda'(z)[e]\ge\alpha,\qquad\text{if }\|z-u\|_{H^1_0}<r_0.
	\]
	For $0<r<1$, put
	$D_r=(1-r,1+r)^2$ and $w(t,s)=tu^++su^-$. The fiber has its unique
	maximum $d(\lambda)$ at $(1,1)$. Define
	\[
	H(z)=\big(I_\lambda'(z)[z^+],I_\lambda'(z)[z^-]\big).
	\]
	The map $H$ is continuous because truncation is continuous in $\Hh$.
	Along the fiber, $H(w)=(t\partial_t I_\lambda(w),
	s\partial_s I_\lambda(w))$. Thus its only zero on $\overline D_r$ is
	$(1,1)$, and its derivative there is $-\mathsf M$. Since $\mathsf M$ is
	positive definite, the local formula for the Brouwer degree $\deg$ gives
	\begin{equation}\label{eq:nodal-degree}
		\deg(H\circ w,D_r,0)=\operatorname{sign}\det(-\mathsf M)=1.
	\end{equation}
	The distance
	$d_0=\min_{(t,s)\in\partial D_r}\|w(t,s)-u\|_{H^1_0}$ is positive.
	Choose $\rho>0$ with $3\rho<\min\{r_0,d_0\}$, and a continuous cutoff
	$\chi:[0,\infty)\to[0,1]$ equal to one on $[0,\rho]$ and zero on
	$[2\rho,\infty)$. For $0\le\theta\le1$ define
	\[
	\eta_\theta(z)=z-\theta\tau\chi(\|z-u\|_{H^1_0})e,
	\qquad 0<\tau<\rho.
	\]
	If the cutoff is nonzero, the whole translation segment lies in
	$B_{3\rho}(u)$. The fundamental theorem of calculus gives
	\begin{align*}
		I_\lambda(\eta_\theta(z))-I_\lambda(z)
		&=-\tau\chi(\|z-u\|_{H^1_0})
		\int_0^\theta I_\lambda'(z-q\tau\chi(\|z-u\|_{H^1_0})e)[e]\,dq\\
		&\le-\alpha\theta\tau\chi(\|z-u\|_{H^1_0})\le0.
	\end{align*}
	Put $m_0=(1-r)\min\{\|u^+\|_2,\|u^-\|_2\}>0$. To keep both sign parts
	nonzero along the homotopy, choose $\tau$ so that $\tau\|e\|_2<m_0/2$.
	Since $w(1,1)=u$ and $\chi(0)=1$, the preceding estimate gives
	\[
	I_\lambda(\eta_1(w(1,1)))
	\le I_\lambda(u)-\alpha\tau=d(\lambda)-\alpha\tau.
	\]
	The map $(t,s)\mapsto I_\lambda(\eta_1(w(t,s)))$ is continuous.
	Hence there is an open neighborhood $U$ of $(1,1)$, chosen sufficiently
	small that $\overline D_r\setminus U\ne\varnothing$, such that
	\[
	I_\lambda(\eta_1(w(t,s)))
	\le d(\lambda)-\frac{\alpha\tau}{2}
	\qquad\bigl((t,s)\in U\cap\overline D_r\bigr).
	\]
	The fiber map has its unique maximum $d(\lambda)$ at $(1,1)$. Thus,
	on the compact set $\overline D_r\setminus U$,
	\[
	\gamma:=d(\lambda)-
	\max_{(t,s)\in\overline D_r\setminus U}I_\lambda(w(t,s))>0.
	\]
	The deformation does not increase the action, so
	\[
	I_\lambda(\eta_1(w(t,s)))
	\le I_\lambda(w(t,s))
	\le d(\lambda)-\gamma
	\qquad\bigl((t,s)\in\overline D_r\setminus U\bigr).
	\]
	Combining the two estimates gives
	\[
	\max_{(t,s)\in\overline D_r}I_\lambda(\eta_1(w(t,s)))
	\le d(\lambda)-\min\left\{\frac{\alpha\tau}{2},\gamma\right\}
	<d(\lambda).
	\]
	The scalar inequalities
	$|x^\pm-y^\pm|\le|x-y|$ imply
	\[
	\|\eta_\theta(w(t,s))^\pm\|_2
	\ge\|w(t,s)^\pm\|_2-\tau\|e\|_2>m_0/2.
	\]
	For every $(t,s)\in\partial D_r$,
	\[
	\|w(t,s)-u\|_{H^1_0}\ge d_0>2\rho,
	\qquad
	\chi(\|w(t,s)-u\|_{H^1_0})=0.
	\]
	Consequently, for every $\theta\in[0,1]$,
	\[
	\eta_\theta(w(t,s))
	=w(t,s)-\theta\tau
	\chi(\|w(t,s)-u\|_{H^1_0})e
	=w(t,s)
	\qquad\text{on }\partial D_r.
	\]
	Since $H\circ w$ has no zero point on $\partial D_r$, the same holds for
	$H\circ\eta_\theta\circ w$ for every $\theta\in[0,1]$. Homotopy
	invariance and \eqref{eq:nodal-degree} therefore give
	\[
	\deg(H\circ\eta_\theta\circ w,D_r,0)=1,\qquad\theta\in[0,1].
	\]
	It follows that $H(\eta_1(w(t,s)))=0$ at an interior point. The corresponding function belongs to $\mathcal N_\lambda^{\nod}$ and has action below $d(\lambda)$, a contradiction. Therefore $I_\lambda'(u)=0$.
	
	Every nodal solution belongs to $\mathcal N_\lambda^{\nod}$, and the minimizer just constructed is a solution. It follows that
	\[
	d(\lambda)\le c_{\mathrm{act}}(\lambda)
	\le I_\lambda(u)=d(\lambda).
	\]
	A nodal solution attains $c_{\mathrm{act}}(\lambda)$ if and only if it belongs to $\mathcal G_\lambda$.
	
	\medskip
	\noindent\textbf{Step 4. Compactness under frequency variation.}
	Let $\lambda_n\in J_\delta$, $\lambda_n\to\lambda\in J_\delta$ and $u_n\in\mathcal G_{\lambda_n}$.
	
	Fix $u\in\mathcal G_\lambda$. Lemma~\ref{lem:projection} supplies $t_n,s_n\to1$ such that $t_nu^++s_nu^-\in\mathcal N_{\lambda_n}^{\nod}$. Therefore
	\[
	\limsup_{n\to\infty}d(\lambda_n)
	\le\lim_{n\to\infty}I_{\lambda_n}(t_nu^++s_nu^-)=d(\lambda).
	\]
	By \eqref{eq:nonvanishing} and \eqref{eq:extended-coercive}, $(u_n)$ is
	bounded and neither sign part can vanish. Choose a subsequence along which
	$d(\lambda_n)\to\liminf_{j\to\infty}d(\lambda_j)$. After passing to a
	further subsequence, still denoted by $n$,
	\[
	u_n\rightharpoonup u_0\quad\text{in }\Hh,\qquad
	u_n\to u_0\quad\text{in }L^2(\Omega)\cap L^p(\Omega),
	\]
	where $u_0^\pm\ne0$, and
	\[
	u_n^\pm\rightharpoonup u_0^\pm\quad\text{in }\Hh,\qquad
	\int_\Omega|\nabla u_n^\pm|^2\dd\longrightarrow R_\pm.
	\]
	Set
	\[
	A_\pm=\int_\Omega|\nabla u_0^\pm|^2\dd,\qquad
	\Delta_\pm=R_\pm-A_\pm\ge0.
	\]
	Let $t,s>0$ be the projection factors for
	$z=tu_0^++su_0^-\in\mathcal N_\lambda^{\nod}$. The fiber maximum
	property gives
	\[
	d(\lambda_n)=I_{\lambda_n}(u_n)
	\ge I_{\lambda_n}(tu_n^++su_n^-).
	\]
	Using $\lambda_n\to\lambda$ and the strong $L^2$ and $L^p$ convergence,
	we obtain
	$$
	\liminf_{n\to\infty}d(\lambda_n)
	\ge I_\lambda(z)
	+\frac a2(t^2\Delta_++s^2\Delta_-)+\frac b4\left[
	(t^2R_++s^2R_-)^2-(t^2A_++s^2A_-)^2\right]
	\ge d(\lambda).
	$$
	Both additional terms are nonnegative. Together with the upper bound,
	this proves $d(\lambda_n)\to d(\lambda)$ for the original sequence.
	Equality in the displayed inequality then gives
	\[
	0\le\frac a2(t^2\Delta_++s^2\Delta_-)\le
	d(\lambda)-I_\lambda(z)\le0.
	\]
	Since $a,t,s>0$ and $\Delta_\pm\ge0$, it follows that
	$R_\pm=A_\pm$. Weak convergence and convergence of the gradient
	norms therefore imply
	\[
	u_n^\pm\longrightarrow u_0^\pm\quad\text{strongly in }\Hh,
	\qquad u_n\longrightarrow u_0\quad\text{strongly in }\Hh.
	\]
	Passing to the limit in \eqref{eq:nodal-component-identity}, with
	$\lambda_n$ in place of $\lambda$, gives
	$u_0\in\mathcal N_\lambda^{\nod}$. Continuity of the action yields
	$I_\lambda(u_0)=\lim_n d(\lambda_n)=d(\lambda)$, so
	$u_0\in\mathcal G_\lambda$.
	
	\medskip
	\noindent\textbf{Step 5. Derivatives of the action level.}
	Fix $\lambda\in J_\delta$ and $u\in\mathcal G_\lambda$, and let $\eta\in J_\delta$ be close to $\lambda$. Lemma~\ref{lem:projection} gives smooth positive functions $t(\eta)$ and $s(\eta)$ such that
	\[
	z_\eta=t(\eta)u^++s(\eta)u^-\in\mathcal N_\eta^{\nod},
	\qquad t(\lambda)=s(\lambda)=1.
	\]
	The chain rule gives
	$$
	\frac{d}{d\eta}I_\eta(z_\eta)
	=\frac12\int_\Omega z_\eta^2\dd
	+\langle I_\eta'(z_\eta),u^+\rangle t'(\eta)
	+\langle I_\eta'(z_\eta),u^-\rangle s'(\eta)
	=\frac12\int_\Omega z_\eta^2\dd.
	$$
	The compactness just proved applies to all pairs $(\lambda,u)$ with $\lambda$ in a compact subinterval of $J_\delta$ and $u\in\mathcal G_\lambda$. The six coefficients in the projection equations therefore range in a compact set, and the smallest eigenvalue of \eqref{eq:Mmatrix} has a positive lower bound. A finite cover by implicit-function neighborhoods yields the following uniform expansion whenever $\lambda,\lambda+h\in J_\delta$:
	\begin{equation}\label{eq:projected-Taylor}
		I_{\lambda+h}(z_{\lambda+h})
		=d(\lambda)+\frac h2\int_\Omega u^2\dd+O(h^2).
	\end{equation}
	
	Use the projected function as a competitor for $d(\lambda+h)$. This gives
	\begin{equation}\label{eq:d-upper}
		d(\lambda+h)-d(\lambda)
		\le\frac h2\int_\Omega u^2\dd+Ch^2
		\qquad(u\in\mathcal G_\lambda).
	\end{equation}
	Conversely, choose $u_h\in\mathcal G_{\lambda+h}$ and project it back to $\mathcal N_\lambda^{\nod}$. The same expansion yields
	\begin{equation}\label{eq:d-lower}
		d(\lambda+h)-d(\lambda)
		\ge\frac h2\int_\Omega u_h^2\dd-Ch^2.
	\end{equation}
	Parameter compactness bounds the masses uniformly on compact parameter intervals. The two inequalities therefore establish local Lipschitz continuity.
	
	For $\lambda>\ell_\delta$ and $h>0$, choose in \eqref{eq:d-upper} a ground state with the smallest mass. After division by $h$, this gives
	\[
	\limsup_{h\downarrow0}\frac{d(\lambda+h)-d(\lambda)}h
	\le\frac12\min_{u\in\mathcal G_\lambda}\int_\Omega u^2\dd.
	\]
	For the reverse bound, take a sequence $h_n\downarrow0$ realizing the lower limit of the difference quotients. Parameter compactness gives a subsequence of the ground states $u_{h_n}$ in \eqref{eq:d-lower} that converges strongly to a element of $\mathcal G_\lambda$. The mass of the limit is at least the minimum above. This gives the reverse inequality for the lower limit and proves that the right derivative is the first expression in \eqref{eq:dder-main}.
	
	For $h<0$, divide by $h$ and reverse the inequalities. Choose a ground state of largest mass in \eqref{eq:d-upper}; the reverse bound follows from \eqref{eq:d-lower} and parameter compactness. This gives the left derivative formula. The extrema are attained because the nonempty set $\mathcal G_\lambda$ is compact. At $\lambda=\ell_\delta$, the same argument with $h>0$ proves \eqref{eq:endpoint-derivative}.
	
	\medskip
	\noindent\textbf{Step 6. Monotonicity and mass selection.}
	To prove strict monotonicity, let $\lambda_1<\lambda_2$ in $J_\delta$, take $u\in\mathcal G_{\lambda_2}$, and project it to $z=tu^++su^-\in\mathcal N_{\lambda_1}^{\nod}$. Then
	\[
	d(\lambda_1)\le I_{\lambda_1}(z)
	<I_{\lambda_2}(z)\le I_{\lambda_2}(u)=d(\lambda_2).
	\]
	Finally, suppose that $\lambda_*$ is an interior local minimum of $d(\lambda)-\mu\lambda/2$. At this minimum the left derivative is nonpositive and the right derivative is nonnegative. Equation~\eqref{eq:dder-main} therefore gives
	\[
	\max_{u\in\mathcal G_{\lambda_*}}\int_\Omega u^2\dd
	\le\mu\le
	\min_{u\in\mathcal G_{\lambda_*}}\int_\Omega u^2\dd.
	\]
	Both extrema are therefore equal to $\mu$, and $d'(\lambda_*)=\mu/2$.
	
	The proof   of Theorem~\ref{thm:action} is now complete.
\end{proof}

\section{The energy threshold and the sign of the least nodal energy}\label{sec:all-masses}
Throughout this section, $4<p<\min\{\pc,2^*\}$. Existence of least energy normalized nodal solutions follows from Wang-Chang~\cite[Theorem~1.2]{wangchang2026}.

\subsection{Growth of the action level}
\begin{lemma}\label{lem:growth}
	If $4<p<\min\{\pc,2^*\}$, then
	\begin{equation}\label{eq:growth}
		\lim_{\lambda\to\infty}\frac{d(\lambda)}\lambda=+\infty.
	\end{equation}
\end{lemma}
\begin{proof}
	Fix $\nu>0$ and let $e(\nu)=\inf_{v\in S_\nu}E(v)$. By the Gagliardo-Nirenberg inequality, we obtain
	\begin{equation}
		E(v)\ge\frac a2\int_\Omega|\nabla v|^2\dd
		+\frac b4\left(\int_\Omega|\nabla v|^2\dd\right)^2
		-\frac{C_{N,p}}p\nu^{\frac{2N-(N-2)p}{4}}
		\left(\int_\Omega|\nabla v|^2\dd\right)^{\frac{N(p-2)}4}.
		\label{eq:sphere-lower}
	\end{equation}
	Since $N(p-2)/4<2$, the right-hand side is bounded from below. Thus $e(\nu)>-\infty$.
	
	For $u\in\mathcal G_\lambda$, choose $r>0$ such that $r^2\int u^2=\nu$. The fiber maximum property with equal factors gives
	\[
	d(\lambda)=I_\lambda(u)\ge I_\lambda(ru)
	=E(ru)+\frac{\lambda\nu}{2}\ge e(\nu)+\frac{\lambda\nu}{2}.
	\]
	It follows that $\liminf_{\lambda\to\infty}d(\lambda)/\lambda\ge\nu/2$. The arbitrariness of $\nu$ proves \eqref{eq:growth}.
\end{proof}

\subsection{Attainment and the sign of the least nodal energy}
\begin{proof}[Proof of Theorem~\ref{thm:all-masses}]
	
	\noindent\textbf{Step 1. Attainment of the threshold.}
	Theorem~\ref{thm:action} shows that $d$ is positive and continuous at zero. Thus $2d(\lambda)/\lambda\to\infty$ as $\lambda\downarrow0$. By Lemma~\ref{lem:growth}, the same limit holds as $\lambda\to\infty$. Hence the infimum in \eqref{eq:muA} is positive and is attained at some $\lambda_A>0$.
	
	\medskip
	\noindent\textbf{Step 2. Sign of the least nodal energy.}
	For a nodal solution $v\in S_\mu$, testing its equation with $v$ and substituting into the energy gives
	\begin{equation}\label{eq:nonpositive-frequency}
		E(v)=\frac{a(p-2)}{2p}\int_\Omega|\nabla v|^2\dd
		+\frac{b(p-4)}{4p}\left(\int_\Omega|\nabla v|^2\dd\right)^2
		-\frac{\lambda(v)\mu}{p}.
	\end{equation}
	If $\lambda(v)\le0$, then $E(v)>0$. If $\lambda(v)>0$ and $\mu<\mu_A$, then
	\[
	E(v)\ge d(\lambda(v))-\frac{\lambda(v)\mu}{2}
	\ge\frac{\lambda(v)}2(\mu_A-\mu)>0.
	\]
	Applying these inequalities to a least energy normalized nodal solution proves $\mnd(\mu)>0$ for $0<\mu<\mu_A$.
	
	For $\mu\ge\mu_A$, set $f_\mu(\lambda)=d(\lambda)-\mu\lambda/2$ on $[0,\infty)$. By Lemma~\ref{lem:growth}, $f_\mu$ attains a minimum. At $\lambda_A$,
	\[
	f_\mu(\lambda_A)=-\frac{\lambda_A}2(\mu-\mu_A)\le0,
	\qquad f_\mu(0)=d(0)>0,
	\]
	so every minimizing frequency $\lambda_\mu$ is positive. By Theorem~\ref{thm:action}, every $u\in\mathcal G_{\lambda_\mu}$ has mass $\mu$ and energy $f_\mu(\lambda_\mu)$. Thus $\mnd(\mu)<0$ for $\mu>\mu_A$. At $\mu=\mu_A$, every positive-frequency nodal solution $v$ satisfies $E(v)\ge f_{\mu_A}(\lambda(v))\ge0$. For nonpositive frequency, \eqref{eq:nonpositive-frequency} gives positive energy. The constructed solution has zero energy, so $\mnd(\mu_A)=0$.
\end{proof}

\section{Mass thresholds and the action characterization}\label{sec:extension}

\begin{proposition}\label{prop:comparison-prelim}
	Assume $4<p<\min\{\pc,2^*\}$. The mass infima $\mu_\delta$ and $\mu_{\mathrm{act}}$ are attained, $\mu_\delta\le\mu_{\mathrm{act}}$, and
	\begin{align}
		\left\{\int_\Omega u^2\dd:\lambda\in J_\delta,\ u\in\mathcal G_\lambda\right\}
		&=[\mu_\delta,\infty),\label{eq:extended-mass-set}\\
		\left\{\int_\Omega u^2\dd:\lambda\ge-a\Lambda_1,\ u\in\mathcal G_\lambda\right\}
		&=[\mu_{\mathrm{act}},\infty),\label{eq:action-mass-interval}\\
		\mu_\delta&\ge\left(\frac{b_\delta\Lambda_1^{\,2-N(p-2)/4}}{C_{N,p}}\right)^{2/(p-4)},\label{eq:mu-delta-lower}\\
		\mu_{\mathrm{act}}&\ge\left(\frac{b\Lambda_1^{\,2-N(p-2)/4}}{C_{N,p}}\right)^{2/(p-4)}.\label{eq:muact-lower}
	\end{align}
	For every $\mu>\mu_{\mathrm{act}}$, a nodal action ground state of mass $\mu$ can be chosen at a frequency greater than $-a\Lambda_1$.
\end{proposition}

\subsection{Mass range of nodal action ground states}

\begin{proof}
	\noindent\textbf{Step 1. Lower bounds for the masses.}
	Let $\lambda\in J_\delta$ and $u\in\mathcal G_\lambda$. Put $\mu=\int_\Omega u^2\dd$ and $A=\int_\Omega|\nabla u|^2\dd$. As in the proof of Theorem~\ref{thm:action}, $A\ge\eta_\delta$. Adding \eqref{eq:nodal-component-identity} for the two signs and using the Poincar\'e inequality yields
	\[
	\int_\Omega|u|^p\dd\ge bA^2-\frac\delta{\Lambda_1}A\ge b_\delta A^2.
	\]
	With $\theta=N(p-2)/4<2$ and $\beta=[2N-(N-2)p]/4>0$, the Gagliardo-Nirenberg inequality gives
	\[
	b_\delta A^2\le C_{N,p}\mu^\beta A^\theta.
	\]
	Since $A\ge\Lambda_1\mu$ and $\beta+\theta=p/2$, division gives
	\[
	\mu^{(p-4)/2}\ge\frac{b_\delta\Lambda_1^{2-\theta}}{C_{N,p}},
	\qquad
	A\le\left(\frac{C_{N,p}}{b_\delta}\right)^{1/(2-\theta)}\mu^{\beta/(2-\theta)}.
	\]
	The first estimate proves \eqref{eq:mu-delta-lower}; the second bounds the gradients when the masses are bounded. Testing the equation with $u$ also gives
	\[
	\lambda\mu=\int_\Omega|u|^p\dd-aA-bA^2\le C_{N,p}\mu^\beta A^\theta.
	\]
	The masses are bounded away from zero. Hence, for each finite $R$, there is a constant $C_R$ such that
	\begin{equation}\label{eq:bounded-mass-parameters}
		u\in\mathcal G_\lambda,\quad \lambda\in J_\delta,\quad \|u\|_2^2\le R
		\quad\Longrightarrow\quad
		\|\nabla u\|_2^2\le C_R,\qquad \ell_\delta\le\lambda\le C_R.
	\end{equation}
	
	For $\lambda\ge-a\Lambda_1$, the Poincar\'e inequality gives $aA+\lambda\mu\ge0$, and hence
	\[
	bA^2\le\int_\Omega|u|^p\dd\le C_{N,p}\mu^\beta A^\theta.
	\]
	The same division, with $b$ in place of $b_\delta$, proves \eqref{eq:muact-lower}. Since $\mathcal G_0\ne\varnothing$, the mass sets defining $\mu_\delta$ and $\mu_{\mathrm{act}}$ are nonempty, so $\mu_\delta$ and $\mu_{\mathrm{act}}$ are finite. The lower bounds show that they are strictly positive.
	
	\medskip
	\noindent\textbf{Step 2. Attainment of $\mu_\delta$ and $\mu_{\mathrm{act}}$.}
	Choose $\lambda_n\in J_\delta$ and $u_n\in\mathcal G_{\lambda_n}$ with $\|u_n\|_2^2\to\mu_\delta$. By \eqref{eq:bounded-mass-parameters}, a subsequence satisfies $\lambda_n\to\lambda_\delta^*\in J_\delta$. Theorem~\ref{thm:action} then gives
	\[
	u_n\longrightarrow u_\delta^*\quad\text{strongly in }\Hh,
	\qquad u_\delta^*\in\mathcal G_{\lambda_\delta^*},
	\qquad \|u_\delta^*\|_2^2=\mu_\delta.
	\]
	
	For $\mu_{\mathrm{act}}$, choose $\widehat\lambda_n\ge-a\Lambda_1$ and $\widehat u_n\in\mathcal G_{\widehat\lambda_n}$ with $\|\widehat u_n\|_2^2\to\mu_{\mathrm{act}}$. The same bounded-mass estimate gives a subsequence with $\widehat\lambda_n\to\lambda_{\mathrm{act}}^*\ge-a\Lambda_1$. Parameter compactness yields
	\[
	\widehat u_n\longrightarrow u_{\mathrm{act}}^*\quad\text{strongly in }\Hh,
	\qquad u_{\mathrm{act}}^*\in\mathcal G_{\lambda_{\mathrm{act}}^*},
	\qquad \|u_{\mathrm{act}}^*\|_2^2=\mu_{\mathrm{act}}.
	\]
	Thus $\mu_\delta$ and $\mu_{\mathrm{act}}$ are attained by ground states in their respective frequency intervals.
	
	\medskip
	\noindent\textbf{Step 3. Absence of gaps above $\mu_\delta$ and $\mu_{\mathrm{act}}$.}
	Use $(m_*,\lambda_*)=(\mu_\delta,\lambda_\delta^*)$ or $(m_*,\lambda_*)=(\mu_{\mathrm{act}},\lambda_{\mathrm{act}}^*)$. Every ground state at $\lambda_*$ belongs to the corresponding mass set and therefore has mass at least $m_*$. Step 2 supplies one of mass exactly $m_*$. Hence
	\[
	\min_{w\in\mathcal G_{\lambda_*}}\|w\|_2^2=m_*.
	\]
	For any $\mu>m_*$, set $f_\mu(\nu)=d(\nu)-\mu\nu/2$ on $[\lambda_*,\infty)$. The right derivative formula, including \eqref{eq:endpoint-derivative} if $\lambda_*=\ell_\delta$, gives
	\[
	(f_\mu)'_+(\lambda_*)=\frac{m_*-\mu}{2}<0.
	\]
	Thus $f_\mu(\lambda_*+h)<f_\mu(\lambda_*)$ for all sufficiently small positive $h$. Lemma~\ref{lem:growth} gives $f_\mu(\nu)\to\infty$ as $\nu\to\infty$, so a global minimum exists and every minimizing frequency $\nu_\mu$ satisfies $\nu_\mu>\lambda_*$. At such a frequency the two derivative inequalities yield
	\[
	\max_{w\in\mathcal G_{\nu_\mu}}\|w\|_2^2
	\le\mu\le
	\min_{w\in\mathcal G_{\nu_\mu}}\|w\|_2^2.
	\]
	All these ground states have mass $\mu$. Step 2 supplies the endpoint $m_*$, and its definition as an infimum excludes smaller masses. This proves both \eqref{eq:extended-mass-set} and \eqref{eq:action-mass-interval}. For $m_*=\mu_{\mathrm{act}}$, we have $\nu_\mu>\lambda_{\mathrm{act}}^*\ge-a\Lambda_1$. Finally, $\mu_\delta\le\mu_{\mathrm{act}}$ follows by inclusion of the frequency intervals.
\end{proof}

\subsection{Variational comparison above a frequency cutoff}

\begin{proof}[Proof of Theorem~\ref{thm:optimized-comparison}]
	For $\ell\in[\ell_\delta,0]$ and $m>0$, write
	\begin{equation}\label{eq:cutoff-barrier-definition}
		B_\ell(m)=L(m)-\frac{\ell m}{p}.
	\end{equation}
	This function is strictly increasing in $m$, since $L'(m)>0$ and $\ell\le0$.
	
	\noindent\textbf{Step 1. An interior comparison.}
	Fix $\ell,\lambda$ and $\mu>T(\ell,\lambda)$, and put
	$f_\mu(\nu)=d(\nu)-\mu\nu/2$. The exact difference at the test frequency and the cutoff is
	\[
	f_\mu(\lambda)-f_\mu(\ell)
	=\frac{\lambda-\ell}{2}
	\left[\frac{2(d(\lambda)-d(\ell))}{\lambda-\ell}-\mu\right].
	\]
	Since $\lambda>\ell$, the first term in \eqref{eq:comparison-T} therefore gives
	\[
	f_\mu(\lambda)<f_\mu(\ell).
	\]
	This excludes the cutoff as a global minimizing frequency on $[\ell,\infty)$.
	
	To check the second term, define
	$$
	q_{\ell,\lambda}(m)
	=B_\ell(m)-f_m(\lambda)
	=\frac{b(p-4)\Lambda_1^2}{4p}m^2
	+\left[\frac{a(p-2)\Lambda_1}{2p}+\frac\lambda2-\frac\ell p\right]m-d(\lambda).
	$$
	The leading coefficient is positive and the constant term is negative. Its two real roots have opposite signs, so $\rho_\ell(\lambda)$ is its unique positive root even when the linear coefficient is negative. For $m>0$, $q_{\ell,\lambda}(m)>0$ holds exactly when $m>\rho_\ell(\lambda)$. Thus the second term in the threshold gives
	\begin{equation}\label{eq:cutoff-barrier-test}
		f_\mu(\lambda)<B_\ell(\mu)=L(\mu)-\frac{\ell\mu}{p}.
	\end{equation}
	
	For later use, the energy barrier is strict even at the cutoff. Let $v$ be any nodal solution with mass $m>0$, frequency $\nu_v\le\ell$, and $A_v=\|\nabla v\|_2^2$. Connectedness of $\Omega$ and simplicity of its first Dirichlet eigenvalue give $A_v>\Lambda_1m$: equality in Poincar\'e's inequality would make $v$ a first eigenfunction, which has constant sign. Equation~\eqref{eq:nonpositive-frequency} consequently gives
	\begin{align}
		E(v)-B_\ell(m)
		={}&\frac{a(p-2)}{2p}(A_v-\Lambda_1m)
		+\frac{b(p-4)}{4p}(A_v^2-\Lambda_1^2m^2)
		+\frac{(\ell-\nu_v)m}{p}>0.
		\label{eq:strict-cutoff-barrier}
	\end{align}
	
	\medskip
	\noindent\textbf{Step 2. Mass selection and energy comparison.}
	Since $f_\mu(\nu)\to\infty$ as $\nu\to\infty$, it attains its minimum on $[\ell,\infty)$. The strict boundary comparison places every minimizing frequency $\nu_\mu$ in the interior. Theorem~\ref{thm:action} therefore yields $u_\mu\in\mathcal G_{\nu_\mu}$ with mass $\mu$ and
	\[
	E(u_\mu)=f_\mu(\nu_\mu)
	\le f_\mu(\lambda)<L(\mu)-\frac{\ell\mu}{p}.
	\]
	Let $v\in\mathcal Z_\mu^{\nod}$ have frequency $\nu_v$. If $\nu_v>\ell$, then
	\[
	E(v)\ge d(\nu_v)-\frac{\mu\nu_v}{2}
	\ge f_\mu(\nu_\mu)=E(u_\mu).
	\]
	If $\nu_v\le\ell$, \eqref{eq:strict-cutoff-barrier} and \eqref{eq:cutoff-barrier-test} give
	\[
	E(v)>B_\ell(\mu)>E(u_\mu).
	\]
	This proves \eqref{eq:cutoff-energy-level}. Every minimizing frequency is interior, so Theorem~\ref{thm:action} gives mass $\mu$ for every ground state at such a frequency; its energy is therefore $\mnd(\mu)$. If $v$ is a least energy normalized nodal solution, the second case is impossible. Both inequalities in the first case are then equalities. Thus $v\in\mathcal G_{\nu_v}$ and $\nu_v>\ell$.
	
	For any $\mu>\mu_{\mathrm{cmp}}$, the definition of the infimum supplies an admissible pair with $T(\ell,\lambda)<\mu$. The preceding argument applies. Such masses belong to \eqref{eq:extended-mass-set}, so taking $\mu\downarrow\mu_{\mathrm{cmp}}$ gives $\mu_\delta\le\mu_{\mathrm{cmp}}$. The inequality $\mu_{\mathrm{cmp}}\le\mu_+$ follows by taking $\ell=0$. Likewise, if $\mu>\mu_+$, there is a $\lambda>0$ with $T(0,\lambda)<\mu$. Taking $\ell=0$ in the strict comparison gives \eqref{eq:large-level} and shows that every least energy normalized nodal solution has positive frequency. The endpoint $\mu=\mu_+$ is treated below.
	
	Choose $\lambda_A>0$ attaining \eqref{eq:muA}. Then
	\[
	\frac{2(d(\lambda_A)-d(0))}{\lambda_A}
	=\mu_A-\frac{2d(0)}{\lambda_A}<\mu_A.
	\]
	Moreover, $L(\mu_A)+\lambda_A\mu_A/2=L(\mu_A)+d(\lambda_A)>d(\lambda_A)$. By the defining quadratic, $\rho_0(\lambda_A)<\mu_A$, so
	\[
	\mu_+\le T(0,\lambda_A)<\mu_A.
	\]
	\medskip
	\noindent\textbf{Step 3. Compactness at each endpoint.}
	We apply the following argument for both $\mu_0=\mu_{\mathrm{cmp}}$ and $\mu_0=\mu_+$. In each case choose $\mu_n\downarrow\mu_0$ with $\mu_n>\mu_0$. For $\mu_0=\mu_{\mathrm{cmp}}$, the definition of the infimum supplies admissible pairs $(\ell_n,\lambda_n)$ with $T(\ell_n,\lambda_n)<\mu_n$. For $\mu_0=\mu_+$, set $\ell_n=0$ and choose $\lambda_n>0$ with $T(0,\lambda_n)<\mu_n$.
	
	The strict-cutoff comparison supplies a minimizing frequency $\nu_n>\ell_n$ of
	$f_n(\nu)=d(\nu)-\mu_n\nu/2$ on $[\ell_n,\infty)$ and a ground state $u_n\in\mathcal G_{\nu_n}$ such that
	\begin{equation}\label{eq:endpoint-comparison-sequence}
		\int u_n^2=\mu_n,\qquad E(u_n)=f_n(\nu_n)
		<L(\mu_n)-\frac{\ell_n\mu_n}{p}.
	\end{equation}
	Estimate~\eqref{eq:bounded-mass-parameters} bounds $\|u_n\|_{\Hh}$ and $\nu_n$ uniformly. Since $\nu_n\ge\ell_\delta$ and $\ell_n\in[\ell_\delta,0]$, Theorem~\ref{thm:action} gives a subsequence satisfying
	\[
	\ell_n\to\ell_*,\qquad \nu_n\to\nu_*\ge\ell_*,\qquad
	u_n\to u_*\ \text{strongly in }\Hh,
	\qquad u_*\in\mathcal G_{\nu_*},\quad \int u_*^2=\mu_0.
	\]
	The preceding comparison and Proposition~\ref{prop:comparison-prelim} give $\mu_0\ge\mu_\delta>0$. Strong $\Hh$ convergence implies convergence of the masses and of $E$, since $p<2^*$. Passing to the limit in \eqref{eq:endpoint-comparison-sequence} yields the non-strict inequality
	\begin{equation}\label{eq:endpoint-comparison-limit}
		E(u_*)\le L(\mu_0)-\frac{\ell_*\mu_0}{p}.
	\end{equation}
	For each $\nu\ge\ell_*$, put $\nu_n'=\max\{\nu,\ell_n\}$. Then $\nu_n'\ge\ell_n$ and $\nu_n'\to\nu$. The minimality of $\nu_n$, the convergence $\mu_n\to\mu_0$, and continuity of $d$ give
	\[
	d(\nu_*)-\frac{\mu_0\nu_*}{2}
	\le d(\nu)-\frac{\mu_0\nu}{2}
	\qquad(\nu\ge\ell_*).
	\]
	Since $u_*\in\mathcal G_{\nu_*}$, it follows that
	\begin{equation}\label{eq:endpoint-minimum}
		E(u_*)=d(\nu_*)-\frac{\mu_0\nu_*}{2}
		=\min_{\nu\ge\ell_*}\left(d(\nu)-\frac{\mu_0\nu}{2}\right).
	\end{equation}
	\medskip
	\noindent\textbf{Step 4. Comparison at the limiting mass.}
	For any nodal solution $v$ of mass $\mu_0$ with frequency $\nu_v\le\ell_*$, the strict barrier \eqref{eq:strict-cutoff-barrier} gives
	\[
	E(v)>B_{\ell_*}(\mu_0)\ge E(u_*).
	\]
	Applying this to $u_*$ excludes $\nu_*\le\ell_*$, so $\nu_*>\ell_*$. For any solution of the same mass with $\nu_v>\ell_*$, its nodal Nehari identities and \eqref{eq:endpoint-minimum} give
	\[
	E(v)=I_{\nu_v}(v)-\frac{\mu_0\nu_v}{2}
	\ge d(\nu_v)-\frac{\mu_0\nu_v}{2}\ge E(u_*).
	\]
	Thus $u_*$ is a least energy normalized nodal solution. Every least energy normalized nodal solution must lie in this second case, with equality in both inequalities. It therefore belongs to $\mathcal G_{\nu_v}$ and has $\nu_v>\ell_*$.
	
	At $\mu_0=\mu_{\mathrm{cmp}}$, this proves the action characterization and $\nu_v>\ell_*\ge\ell_\delta$ for every least energy normalized nodal solution. At $\mu_0=\mu_+$, the choice $\ell_n=0$ gives $\ell_*=0$, so every least energy normalized nodal solution has positive frequency and \eqref{eq:endpoint-minimum} is exactly \eqref{eq:large-level}.
	
	At $\mu_0=\mu_+$, zero cannot be another minimizing frequency in \eqref{eq:large-level}. Otherwise the right derivative at zero would be nonnegative, so every $w\in\mathcal G_0$ would have mass $m:=\int_\Omega w^2\dd\ge\mu_0$. By the strict Poincar\'e inequality and \eqref{eq:nonpositive-frequency},
	\[
	d(0)=E(w)>L(m)\ge L(\mu_0)\ge E(u_*),
	\]
	contradicting minimality at zero. Thus every minimizing frequency in \eqref{eq:large-level} is positive at the endpoint as well.
	
	\medskip
	\noindent\textbf{Step 5. The strict inequality $\mu_\delta<\mu_{\mathrm{cmp}}$.}
	Return to the endpoint $\mu_0=\mu_{\mathrm{cmp}}$ and the corresponding limits $(\ell_*,\nu_*,u_*)$ in \eqref{eq:endpoint-comparison-limit}-\eqref{eq:endpoint-minimum}. Step 2 gives $\mu_\delta\le\mu_{\mathrm{cmp}}$. Suppose now that $\mu_0=\mu_\delta$. Every ground state on $J_\delta$ has mass at least $\mu_\delta$. At almost every point where $d$ is differentiable, Theorem~\ref{thm:action} gives $d'(\nu)\ge\mu_\delta/2$. Set
	\[
	f(\nu)=d(\nu)-\frac{\mu_\delta\nu}{2}.
	\]
	Local Lipschitz continuity, including at the left endpoint, makes $f$ absolutely continuous on every compact interval in $J_\delta$. For $\ell_\delta\le r<s<\infty$,
	\[
	f(s)-f(r)=\int_r^s\left(d'(t)-\frac{\mu_\delta}{2}\right)\,dt\ge0.
	\]
	Thus $f$ is nondecreasing. By \eqref{eq:endpoint-minimum}, $f(\nu_*)\le f(\ell_*)$, whereas monotonicity gives the opposite inequality. Since $\nu_*>\ell_*$, $f$ is constant on the whole interval $[\ell_*,\nu_*]$. It follows that
	\[
	d'_+(\ell_*)=\frac{\mu_\delta}{2},\qquad
	\min_{w\in\mathcal G_{\ell_*}}\|w\|_2^2=\mu_\delta.
	\]
	The right derivative formula remains valid if $\ell_*=\ell_\delta$. Compactness of $\mathcal G_{\ell_*}$ ensures that this mass minimum is attained. Choose $w\in\mathcal G_{\ell_*}$ with mass $\mu_\delta$. The constancy of $f$ gives
	\[
	E(w)=d(\ell_*)-\frac{\mu_\delta\ell_*}{2}
	=f(\ell_*)=f(\nu_*)=E(u_*).
	\]
	But \eqref{eq:strict-cutoff-barrier} at frequency $\ell_*$ and \eqref{eq:endpoint-comparison-limit} give
	\[
	E(w)>B_{\ell_*}(\mu_\delta)\ge E(u_*),
	\]
	a contradiction. Hence $\mu_\delta<\mu_{\mathrm{cmp}}$. Together with the inequalities in Step 2, this yields \eqref{eq:improved-order}.
	
	Every minimizing frequency in \eqref{eq:cutoff-energy-level} or \eqref{eq:large-level} is interior. By Theorem~\ref{thm:action}, every ground state there has mass $\mu$. Subtracting $\mu$ times the frequency divided by two gives energy $\mnd(\mu)$.
\end{proof}

\section{Large-mass concentration and optimal two-peak geometry}\label{sec:large-mass-geometry}
Throughout this section $1\le N\le3$ and $4<p<2^*$. The notation $Q$, $A_Q$, $M_Q$, $P_Q$, $m_Q$, $\Phi$, $R_2$ and $\mathcal P_2$ is fixed in Section~\ref{sec:intro}.

For $\lambda>0$ let $\bar c_\lambda>a$ be the unique root of
\begin{equation}\label{geo:cbar}
	\bar c_\lambda-a=2bA_Q\bar c_\lambda^{(N-2)/2}\lambda^k,
	\qquad k=\frac p{p-2}-\frac N2>0.
\end{equation}
Indeed, the derivative of $(c-a)c^{-(N-2)/2}$ is
\[
c^{-(N-2)/2}\left(\frac{4-N}{2}+\frac{(N-2)a}{2c}\right)>0
\qquad(c>a).
\]
The function increases from zero to infinity. Since $k>0$, its defining equation implies $\bar c_\lambda\to\infty$ and
\[
\bar c_\lambda^{(4-N)/2}\left(1-\frac a{\bar c_\lambda}\right)
=2bA_Q\lambda^k,\qquad
\bar c_\lambda\sim(2bA_Q)^{2/(4-N)}\lambda^{2k/(4-N)}.
\]
Set
\begin{align}
	\bar\varepsilon_\lambda&=\sqrt{\bar c_\lambda/\lambda},&
	T_\lambda&=\lambda^{p/(p-2)}\bar\varepsilon_\lambda^N,\label{geo:scale}\\
	\bar d(\lambda)&=2m_Q\bar c_\lambda^{N/2}\lambda^k
	-\frac{(\bar c_\lambda-a)^2}{4b}.\label{geo:baseline}
\end{align}
Since $k/(4-N)-1/2=-(p-4)/((p-2)(4-N))$, this gives
\begin{equation}\label{geo:width-frequency}
	\bar\varepsilon_\lambda\sim(2bA_Q)^{1/(4-N)}
	\lambda^{-(p-4)/((p-2)(4-N))}\longrightarrow0.
\end{equation}

\subsection{A quantitative scalar ground-state estimate}
For a function on $\R^N$ write $A(v)=\|\nabla v\|_2^2$, $M(v)=\|v\|_2^2$, $P(v)=\|v\|_p^p$, and
\[
J(v)=\tfrac12\big(A(v)+M(v)\big)-\tfrac1pP(v),\qquad
\mathcal N=\{v\ne0:A(v)+M(v)=P(v)\}.
\]
Testing the scalar equation with $Q$ and using its Pohozaev identity gives
\[
A_Q+M_Q=P_Q,\qquad
\frac{N-2}{2}A_Q+\frac N2M_Q=\frac NpP_Q.
\]
Consequently,
\begin{equation}\label{geo:scalar-ratios}
	A_Q=\frac{N(p-2)}{2p}P_Q,\qquad
	M_Q=\frac{2p-N(p-2)}{2p}P_Q,\qquad J(Q)=\frac{A_Q}{N}=m_Q.
\end{equation}
The argument uses scalar uniqueness and compactness facts associated with $Q$ \cite{geo:Kwong,geo:Lions}, its nondegeneracy
\begin{equation}\label{geo:kernel}
	\ker\big(-\Delta+1-(p-1)Q^{p-2}\big)
	=\operatorname{span}\{\partial_1Q,\ldots,\partial_NQ\},
\end{equation}
and its radial tail
\begin{equation}\label{geo:tail}
	c(1+r)^{-(N-1)/2}e^{-r}\le Q(r)
	\le C(1+r)^{-(N-1)/2}e^{-r},\qquad
	|Q'(r)|\le C(1+r)^{-(N-1)/2}e^{-r}.
\end{equation}
For $N=2,3$, the nondegeneracy result follows from \cite[Lemma 3.1]{geo:BW}; see also \cite[Theorem 1.2 and Section 5.6]{geo:Frank}. The kernel in \eqref{geo:kernel} is understood in $H^1(\R^N)$. In dimension one, if $-h''+h-(p-1)Q^{p-2}h=0$ and $h\in H^1(\R)$, the equation gives $h\in H^2(\R)$, so $h$ and $h'$ tend to zero at infinity. The Wronskian of $h$ and the decaying solution $Q'$ is constant and tends to zero. These two solutions of the second-order equation are therefore linearly dependent, which gives the same kernel identity.

The tail bounds \eqref{geo:tail} follow from the asymptotic properties of the scalar ground state stated in \cite[\textup{(0.3)--(0.4)}]{geo:LiNirenberg}: for $q=p-1$,
\[
r^{(N-1)/2}e^rQ(r)\longrightarrow c_Q>0,
\qquad\frac{Q'(r)}{Q(r)}\longrightarrow-1.
\]
These two limits give \eqref{geo:tail} for large $r$; continuity and positivity of $Q$ extend the bounds to all $r\ge0$.

We record the radial properties needed to count the peaks. The equation for $Q$ is
\[
Q''+\frac{N-1}{r}Q'=Q-Q^{p-1}\quad(r>0),\qquad Q'(0)=0.
\]
Multiplication by $r^{N-1}$ and integration from zero give
\begin{equation}\label{geo:radial-integral}
	Q(r)=Q(0)+\int_0^r t^{1-N}\int_0^t s^{N-1}
	\big[Q(s)-Q(s)^{p-1}\big]\,ds\,dt.
\end{equation}
To prove strict radial monotonicity directly, consider the ODE energy
\[
\mathcal E_Q(r)=\tfrac12Q'(r)^2-\tfrac12Q(r)^2+\tfrac1pQ(r)^p,
\qquad
\mathcal E_Q'(r)=-\frac{N-1}{r}Q'(r)^2\le0.
\]
Finite energy gives $\int_1^\infty (Q^2+Q'^2)r^{N-1}\,dr<\infty$. Thus there are radii $R_k\to\infty$ with $Q(R_k)+|Q'(R_k)|\to0$, and hence $\mathcal E_Q(R_k)\to0$. Since $\mathcal E_Q$ is nonincreasing, it follows that $\mathcal E_Q(r)\ge0$ for every $r\ge0$. At every radius where $Q'=0$, including zero, positivity of $Q$ now gives $Q^{p-2}\ge p/2$. In particular, \eqref{geo:radial-integral} yields
\begin{equation}\label{geo:radial-shape}
	Q(0)\ge(p/2)^{1/(p-2)}>1,\qquad
	Q''(0)=\frac{Q(0)-Q(0)^{p-1}}N<0.
\end{equation}
Choose $r_1>0$ small enough that $Q'<0$ on $(0,r_1]$. If $Q'$ vanished at a later radius, continuity would give a first such radius $r_*>r_1$. Negativity on $(0,r_*)$ and differentiability imply
\[
Q''(r_*)=\lim_{t\downarrow0}
\frac{Q'(r_*)-Q'(r_*-t)}{t}\ge0.
\]
However, $\mathcal E_Q(r_*)\ge0$ and $Q'(r_*)=0$ give $Q(r_*)^{p-2}\ge p/2>1$. Evaluating the ODE at this positive radius therefore gives
\[
Q''(r_*)=Q(r_*)\big(1-Q(r_*)^{p-2}\big)<0,
\]
a contradiction. Hence
\begin{equation}\label{geo:radial-monotonicity}
	Q'(r)<0\qquad\text{for every }r>0.
\end{equation}
For a smooth radial function, $D^2Q(0)=Q''(0)\mathrm{Id}$, so \eqref{geo:radial-shape} also gives strict concavity on a small ball about the origin.

\begin{lemma}\label{geo:stability}
	There are $\eta>0$ and $c>0$ such that every nonnegative $v\in\mathcal N$ with $J(v)\le m_Q+\eta$ satisfies
	\begin{equation}\label{geo:stability-estimate}
		J(v)-m_Q\ge c\inf_{y\in\R^N}
		\|v-Q(\cdot-y)\|_{H^1(\R^N)}^2.
	\end{equation}
	The infimum is attained when $\eta$ is sufficiently small.
\end{lemma}
\begin{proof}
	First verify the compactness needed to apply the local estimate. Let
	\[
	S=\inf_{f\ne0}\frac{\|f\|_{H^1}^2}{\|f\|_p^2}>0.
	\]
	Normalize a nonnegative minimizing sequence by $\|f_n\|_p^p=1$. It is bounded in $H^1$. If its $L^2$ mass vanished on all unit balls uniformly in the centers, the vanishing lemma of concentration compactness would imply $\|f_n\|_p\to0$, since $2<p<2^*$. This contradicts the normalization. Hence, after translation and passage to a subsequence, local compactness gives $f_n\rightharpoonup f\ne0$ in $H^1$ and almost everywhere convergence. Write $\theta=\|f\|_p^p\in(0,1]$. The Hilbert space norm splitting and the Brezis-Lieb splitting give
	\[
	S=\lim\|f_n\|_{H^1}^2
	\ge S\big(\theta^{2/p}+(1-\theta)^{2/p}\big).
	\]
	Since $2/p<1$, the right-hand side exceeds $S$ whenever $0<\theta<1$. Thus $\theta=1$. The definition of $S$ then gives $\|f\|_{H^1}^2\ge S$, and norm splitting forces strong $H^1$ convergence. The Euler-Lagrange equation, positivity and scalar uniqueness identify the positive minimizer, after its Nehari scaling, with a translate of $Q$. More explicitly, on $\mathcal N$,
	\[
	\frac{\|v\|_{H^1}^2}{\|v\|_p^2}
	=\|v\|_{H^1}^{2(p-2)/p},\qquad
	\inf_{\mathcal N}J=\left(\frac12-\frac1p\right)S^{p/(p-2)}=J(Q).
	\]
	Consequently a Nehari minimizing sequence, divided by its $L^p$ norm, is a minimizing sequence for $S$, and its normalization factors converge to $\|Q\|_p$. Every nonnegative Nehari minimizing sequence is therefore compact modulo translations. If arbitrarily small action defects did not imply closeness to the orbit of $Q$, a sequence of such functions would contradict this compactness. The distance to that orbit is attained near it: the squared distance to a translate tending to infinity tends to $\|v\|_{H^1}^2+\|Q\|_{H^1}^2$, which is strictly larger than the small distance already available.
	
	Let $L=-\Delta+1-(p-1)Q^{p-2}$. The tangent space to $\mathcal N$ at $Q$ is
	\[
	\mathcal T=\left\{h:\int_{\R^N}Q^{p-1}h=0\right\}.
	\]
	Since $Q$ is a constrained minimizer and $J'(Q)=0$, the quadratic form of $L$ is nonnegative on $\mathcal T$. We first identify its zero directions. If $h\in\mathcal T$ and $\langle Lh,h\rangle=0$, then nonnegativity of $\langle L(h+tk),h+tk\rangle$ for every $k\in\mathcal T$ and $t\in\R$ implies $\langle Lh,k\rangle=0$. The annihilator of $\mathcal T$ is spanned by the functional $k\mapsto\int Q^{p-1}k$, so $Lh=sQ^{p-1}$ in $H^{-1}$ for some $s\in\R$. Since $LQ=-(p-2)Q^{p-1}$,
	\[
	L\left(h+\frac{s}{p-2}Q\right)=0.
	\]
	The element in parentheses belongs to the $H^1$ kernel in \eqref{geo:kernel}. It is therefore a linear combination of the translations $\partial_jQ$. These translations lie in $\mathcal T$, because $\int Q^{p-1}\partial_jQ=0$, whereas $\int Q^p>0$. Applying the tangent functional to the last kernel element gives $s=0$. Thus $h$ itself is a linear combination of translations. Conversely, every translation lies in $\mathcal T$ and has zero quadratic form. The zero space of the restricted form is exactly their span.
	
	To obtain a uniform positive bound after removing these directions, set
	\[
	\mathcal X=\{h\in\mathcal T:(h,\partial_jQ)_{H^1}=0,\ 1\le j\le N\}.
	\]
	Suppose there were $h_n\in\mathcal X$ with $\|h_n\|_{H^1}=1$ and $\langle Lh_n,h_n\rangle\to0$. The space $\mathcal X$ is weakly closed: both its tangent condition and its orthogonality conditions are continuous linear functionals on $H^1$. After passing to a subsequence, $h_n\rightharpoonup h\in\mathcal X$. Local compactness in $L^2$ and $Q^{p-2}\to0$ at infinity imply
	\[
	\int Q^{p-2}|h_n-h|^2\longrightarrow0.
	\]
	Indeed, $Q$ is bounded, so strong $L^2$ convergence on each fixed ball controls the integral there. The uniform $L^2$ bound controls the complement by a constant times $\sup_{|x|>R}Q^{p-2}$, which tends to zero as $R\to\infty$. Weighted Cauchy--Schwarz then also gives $\int Q^{p-2}h_n^2\to\int Q^{p-2}h^2$. Since $\langle Lh_n,h_n\rangle=1-(p-1)\int Q^{p-2}h_n^2\to0$, it follows that
	\[
	(p-1)\int Q^{p-2}h^2=1,\qquad
	\langle Lh,h\rangle=\|h\|_{H^1}^2-1\le0.
	\]
	In particular $h\ne0$. Weak lower semicontinuity gives $\|h\|_{H^1}\le1$, and hence the displayed quadratic form is nonpositive. On the other hand, $h\in\mathcal T$, where the form is nonnegative. Thus $\langle Lh,h\rangle=0$. The restricted-kernel argument above makes $h$ a linear combination of translations, while $h\in\mathcal X$ is $H^1$-orthogonal to their span. Therefore $h=0$, contradicting the positive weighted integral. Consequently, there exists $\gamma>0$ such that
	\[
	\langle Lh,h\rangle\ge\gamma\|h\|_{H^1}^2
	\quad\text{if }h\in\mathcal T,\quad
	(h,\partial_jQ)_{H^1}=0\quad(1\le j\le N).
	\]
	Choose a minimizing translation and write the translated $v$ as $Q+h$. Differentiating the squared distance in each translation parameter gives $(h,\partial_jQ)_{H^1}=0$. Put $\mathcal B(v)=\|v\|_{H^1}^2-\|v\|_p^p$. Since $\mathcal B(Q+h)=\mathcal B(Q)=0$ and
	\[
	\mathcal B'(Q)[h]=-(p-2)\int Q^{p-1}h,
	\]
	Taylor's formula yields $\int Q^{p-1}h=O(\|h\|_{H^1}^2)$. Define
	\[
	t=\frac{\int Q^{p-1}h}{P_Q},\qquad \widetilde h=h-tQ.
	\]
	Then $\widetilde h\in\mathcal T$, $t=O(\|h\|_{H^1}^2)$, and $\widetilde h$ remains orthogonal to the translations because $(Q,\partial_jQ)_{H^1}=0$. The quadratic form is bounded on $H^1$, so
	\[
	\langle Lh,h\rangle
	=\langle L\widetilde h,\widetilde h\rangle+O(\|h\|_{H^1}^3)
	\ge\gamma\|h\|_{H^1}^2+O(\|h\|_{H^1}^3).
	\]
	Finally, $J'(Q)=0$ gives
	\[
	J(Q+h)-J(Q)=\tfrac12\langle Lh,h\rangle+o(\|h\|_{H^1}^2)
	\ge\frac\gamma4\|h\|_{H^1}^2
	\]
	when $\|h\|_{H^1}$ is small. The compactness established above makes this neighborhood valid for every nonnegative $v\in\mathcal N$ with sufficiently small action defect. This proves \eqref{geo:stability-estimate} with a uniform constant.
\end{proof}

\begin{proof}[Proof of Theorem~\ref{geo:mass-theorem}]
	\noindent\textbf{Step 1. The fixed-frequency baseline and upper bound.}
	Fix $\lambda>0$, let $u_\lambda$ be any nodal action ground state, and put
	\[
	\Gamma_\lambda=\frac{d(\lambda)-\bar d(\lambda)}{T_\lambda},
	\qquad \varepsilon=\bar\varepsilon_\lambda.
	\]
	On $\Omega_\varepsilon=\Omega/\varepsilon$, set
	$u(x)=\lambda^{1/(p-2)}w(x/\varepsilon)$. A change of variables gives
	\begin{align*}
		\int_\Omega u^2\dd
		&=\lambda^{2/(p-2)}\varepsilon^N M(w),\\
		\int_\Omega|\nabla u|^2\dd
		&=\lambda^{2/(p-2)}\varepsilon^{N-2}A(w),\\
		\int_\Omega|u|^p\dd
		&=\lambda^{p/(p-2)}\varepsilon^N P(w).
	\end{align*}
	Since $T_\lambda=\lambda^{p/(p-2)}\varepsilon^N$ and
	$\varepsilon^2=\bar c_\lambda/\lambda$, substitution into the action gives
	\begin{align}
		I_\lambda(u)&=T_\lambda\mathcal J_{\alpha,\beta}(w),&
		\mathcal J_{\alpha,\beta}(w)&=\frac\alpha2 A(w)+\frac\beta4 A(w)^2
		+\frac12M(w)-\frac1pP(w),\label{geo:scaled-action}\\
		\alpha&=\frac a{\bar c_\lambda},&
		\beta&=b\lambda^{2/(p-2)-1}\varepsilon^{N-4}.
		\notag
	\end{align}
	Moreover, \eqref{geo:cbar} gives
	\[
	2\beta A_Q
	=2bA_Q\bar c_\lambda^{(N-4)/2}
	\lambda^{p/(p-2)-N/2}
	=\frac{\bar c_\lambda-a}{\bar c_\lambda}.
	\]
	Consequently,
	\begin{equation}\label{geo:balance}
		\alpha+2\beta A_Q=1,\qquad \alpha\to0,\qquad
		\beta\to\frac1{2A_Q}.
	\end{equation}
	With $A_0=2A_Q$, we have $\alpha=1-\beta A_0$ and hence
	\begin{equation}\label{geo:square}
		\mathcal J_{\alpha,\beta}(w)
		=J(w)-\frac\beta4 A_0^2+\frac\beta4\big(A(w)-A_0\big)^2.
	\end{equation}
	In particular the full-space nodal infimum is
	\[
	D_\lambda=2m_Q-\frac\beta4 A_0^2,
	\qquad T_\lambda D_\lambda=\bar d(\lambda).
	\]
	The second equality is exact: from \eqref{geo:cbar} and \eqref{geo:scale},
	\[
	T_\lambda=\bar c_\lambda^{N/2}\lambda^k,\qquad
	2\beta A_Q=\frac{\bar c_\lambda-a}{\bar c_\lambda},\qquad
	T_\lambda\beta A_Q^2=\frac{(\bar c_\lambda-a)^2}{4b}.
	\]
	Here the infimum is over full-space nodal Nehari functions. For such a
	function $v$, set $v_\pm=\max\{\pm v,0\}$ and
	\[
	t_\pm=\left(\frac{A(v_\pm)+M(v_\pm)}{P(v_\pm)}\right)^{1/(p-2)},
	\qquad g_\pm=t_\pm v_\pm\in\mathcal N,\quad z=g_+-g_-.
	\]
	The fiber maximum property, applied on $\R^N$, and \eqref{geo:square} yield
	$$
	\mathcal J_{\alpha,\beta}(v)
	\ge\mathcal J_{\alpha,\beta}(z)=J(g_+)+J(g_-)-\frac{\beta A_0^2}{4}
	+\frac{\beta}{4}\bigl(A(g_+)+A(g_-)-A_0\bigr)^2
	\ge2m_Q-\frac{\beta A_0^2}{4}.
	$$
	For the full-space fiber projection, the quadratic coefficient of each sign
	is $\alpha A(v_\pm)+M(v_\pm)>0$; the scalar equation in the proof of
	Lemma~\ref{lem:projection} has a unique zero above $\alpha$, giving the
	fiber maximum. For the reverse bound, use two separated, compactly
	supported cutoffs of $Q$ and let their cutoff radii tend to infinity. Their
	nodal projections converge to the two copies of $Q$, so the corresponding
	actions converge to $2m_Q-\beta A_0^2/4$.
	
	For the rescaled ground state $w(y)=\lambda^{-1/(p-2)}u_\lambda(\varepsilon y)$,
	extended by zero, write $w_\pm=\max\{\pm w,0\}$. Choose $t_\pm>0$ such
	that $g_\pm=t_\pm w_\pm\in\mathcal N$, and put $z=g_+-g_-$. Then
	\[
	\frac{d(\lambda)}{T_\lambda}
	=\mathcal J_{\alpha,\beta}(w)
	\ge\mathcal J_{\alpha,\beta}(z)
	=J(g_+)+J(g_-)-\frac{\beta A_0^2}{4}
	+\frac{\beta}{4}\bigl(A(z)-A_0\bigr)^2.
	\]
	Subtracting $\bar d(\lambda)/T_\lambda=D_\lambda$ gives
	\begin{equation}\label{geo:defect}
		\Gamma_\lambda\ge
		\big(J(g_+)-m_Q\big)+\big(J(g_-)-m_Q\big)
		+\frac\beta4\big(A(z)-A_0\big)^2.
	\end{equation}
	Every term on the right is nonnegative. Equality $\Gamma_\lambda=0$ is impossible on a bounded domain. Otherwise, $g_+$ would be a translate of the everywhere positive $Q$ while vanishing outside $\Omega_\varepsilon$.
	
	For the upper bound, we choose $(\xi_+,\xi_-)\in\mathcal P_2$. The open balls $B_{R_2}(\xi_\pm)$ are disjoint and contained in $\Omega$. Cut off $Q(\cdot-\xi_\pm/\varepsilon)$ radially, using cutoffs with uniformly bounded first derivatives. Each cutoff equals one up to radius $R_2/\varepsilon-2$ and vanishes by radius $R_2/\varepsilon-1$. Call the resulting nonnegative functions $q_\pm$. By \eqref{geo:tail}, for each sign,
	\begin{equation}\label{geo:cutoff-coefficients}
		|A(q_\pm)-A_Q|+|M(q_\pm)-M_Q|+|P(q_\pm)-P_Q|
		\le C e^{-2R_2/\varepsilon}.
	\end{equation}
	To verify this bound, put $R=R_2/\varepsilon$ and take $\chi_R(r)=\chi(r-R+2)$, where $0\le\chi\le1$ is fixed, equals one on $(-\infty,0]$ and vanishes on $[1,\infty)$. Write $q=\chi_RQ$. The gradient difference satisfies the exact identity
	\[
	A(q)-A_Q=\int\big[(\chi_R^2-1)|\nabla Q|^2
	+2\chi_RQ\nabla\chi_R\cdot\nabla Q+Q^2|\nabla\chi_R|^2\big].
	\]
	All terms are supported in $\{r\ge R-2\}$, and the mixed term is bounded by $C(Q^2+|\nabla Q|^2)$ there. The mass and nonlinear integral differences have the same support. Their absolute values are therefore bounded by
	\[
	C\int_{R-2}^\infty\big(Q'(r)^2+Q(r)^2+Q(r)^p\big)r^{N-1}\,dr
	\le C\int_{R-2}^\infty e^{-2r}\,dr\le Ce^{-2R}.
	\]
	Here $p>2$ and the factor $r^{N-1}$ cancels the squared algebraic factor in \eqref{geo:tail}.
	
	For the limiting two-copy fiber
	\[
	H(t,s)=\frac{\alpha A_Q+M_Q}{2}(t^2+s^2)
	+\frac{\beta A_Q^2}{4}(t^2+s^2)^2
	-\frac{P_Q}{p}(t^p+s^p),
	\qquad t,s\ge0,
	\]
	\[
	DH(1,1)=0,\qquad
	D^2H(1,1)=
	\begin{pmatrix}
		-(p-2)P_Q+2\beta A_Q^2&2\beta A_Q^2\\
		2\beta A_Q^2&-(p-2)P_Q+2\beta A_Q^2
	\end{pmatrix}.
	\]
	Its larger eigenvalue obeys
	\[
	-(p-2)P_Q+4\beta A_Q^2
	\le -(p-4)A_Q-(p-2)M_Q<0.
	\]
	The displayed bound is uniform for $\alpha+2\beta A_Q=1$ with $\alpha\ge0$.
	By the implicit function theorem and \eqref{geo:cutoff-coefficients}, the
	nodal projection $t_+q_+-t_-q_-$ satisfies
	\[
	t_\pm=1+O(e^{-2R_2/\varepsilon}),\qquad
	\mathcal J_{\alpha,\beta}(t_+q_+-t_-q_-)
	=D_\lambda+O(e^{-2R_2/\varepsilon}).
	\]
	The projection is the global fiber maximum. Therefore
	\[
	\frac{d(\lambda)}{T_\lambda}
	\le\mathcal J_{\alpha,\beta}(t_+q_+-t_-q_-)
	\le D_\lambda+Ce^{-2R_2/\varepsilon}.
	\]
	Together with the strict lower bound this yields
	\begin{equation}\label{geo:upper}
		0<\Gamma_\lambda\le C e^{-2R_2/\varepsilon}.
	\end{equation}
	
	\medskip
	\noindent\textbf{Step 2. Boundary and sign-separation lower bounds.}
	From \eqref{geo:defect} and \eqref{geo:upper},
	\[
	0\le J(g_\pm)-m_Q\le\Gamma_\lambda
	\le Ce^{-2R_2/\varepsilon}\longrightarrow0,
	\qquad
	|A(g_+-g_-)-2A_Q|
	\le2\beta^{-1/2}\Gamma_\lambda^{1/2}.
	\]
	Since $\beta\to(2A_Q)^{-1}>0$, Lemma~\ref{geo:stability} yields
	centers $y_\pm$ such that
	\begin{equation}\label{geo:errors}
		\|g_+-Q(\cdot-y_+)\|_{H^1}^2+
		\|g_{-}-Q(\cdot-y_-)\|_{H^1}^2\le C\Gamma_\lambda.
	\end{equation}
	Smoothness and compactness of $\partial\Omega$ give a radius $r_0>0$, independent of $z\in\partial\Omega$, such that
	\[
	B_{r_0}(z+r_0\nu(z))\subset\R^N\setminus\Omega,
	\]
	where $\nu(z)$ is the outward normal. For $0<\varepsilon<r_0/3$,
	\[
	B_\varepsilon(z+2\varepsilon\nu(z))
	\subset B_{r_0}(z+r_0\nu(z))\subset\R^N\setminus\Omega.
	\]
	Indeed, the distance between the two ball centers is $r_0-2\varepsilon$, and adding the smaller radius gives $r_0-\varepsilon<r_0$.
	
	The centers $x_\pm=\varepsilon y_\pm$ lie in $\Omega$ for small $\varepsilon$ and satisfy $\dist(x_\pm,\partial\Omega)/\varepsilon\to\infty$. We give the boundary compactness argument explicitly. If this assertion failed for either sign, there would be $\lambda_n\to\infty$, $\varepsilon_n=\bar\varepsilon_{\lambda_n}\to0$, and corresponding centers $x_n=\varepsilon_n y_n$ that either lie outside $\Omega$ or satisfy $\dist(x_n,\partial\Omega)\le M\varepsilon_n$. Write $g_n$ for the corresponding scalar projection. By \eqref{geo:errors},
	\[
	g_n(y_n+\cdot)\longrightarrow Q\quad\text{strongly in }H^1(\R^N).
	\]
	If $x_n\notin\Omega$ and $\dist(x_n,\Omega)/\varepsilon_n\to\infty$ along a subsequence, then $g_n(y_n+\cdot)=0$ on $B_1(0)$ for large $n$, contradicting this convergence. In the remaining case, pass to a subsequence with $\dist(x_n,\partial\Omega)/\varepsilon_n$ bounded.
	
	Choose a nearest boundary point $z_n$ and let $\nu_n$ be its outward normal. For some fixed $M$ we have $|x_n-z_n|\le M\varepsilon_n$. The uniform exterior-ball construction above gives
	\[
	B_1\left(\frac{z_n}{\varepsilon_n}+2\nu_n\right)
	\subset\R^N\setminus\Omega_{\varepsilon_n}.
	\]
	Every $y$ in this ball satisfies $|y-y_n|\le M+3$. Since $Q$ is continuous and strictly positive, $c_M:=\min_{|z|\le M+3}Q(z)>0$. As $g_n$ is zero outside $\Omega_{\varepsilon_n}$,
	\[
	\|g_n-Q(\cdot-y_n)\|_{L^2(\R^N)}^2
	\ge\int_{B_1(z_n/\varepsilon_n+2\nu_n)}
	Q(y-y_n)^2\,dy\ge c_M^2|B_1|>0,
	\]
	contradicting \eqref{geo:errors} and \eqref{geo:upper}. This proves the assertion for both signs, including the possibility that a center lies outside $\Omega$.
	
	Let $d_\pm=\dist(x_\pm,\partial\Omega)$. Choose a nearest boundary point $z_\pm$ and its outward normal $\nu_\pm$. The uniform construction above gives
	\[
	B_\varepsilon(z_\pm+2\varepsilon\nu_\pm)\subset\R^N\setminus\Omega
	\]
	for all small $\varepsilon$. Put
	\[
	\mathcal B_\pm=B_1(z_\pm/\varepsilon+2\nu_\pm)
	\subset\R^N\setminus\Omega_\varepsilon.
	\]
	For $y\in\mathcal B_\pm$,
	\[
	g_\pm(y)=0,\qquad
	|y-y_\pm|\le d_\pm/\varepsilon+3.
	\]
	By \eqref{geo:tail} and \eqref{geo:errors},
	\[
	C\Gamma_\lambda
	\ge\int_{\mathcal B_\pm}|g_\pm-Q(\cdot-y_\pm)|^2\,dy
	\ge c(1+d_\pm/\varepsilon)^{-(N-1)}
	e^{-2d_\pm/\varepsilon}.
	\]
	Consequently,
	\begin{equation}\label{geo:boundary-lower}
		\Gamma_\lambda\ge c(1+d_\pm/\varepsilon)^{-(N-1)}
		e^{-2d_\pm/\varepsilon}
		\ge c\varepsilon^{N-1}e^{-2d_\pm/\varepsilon}.
	\end{equation}
	All constants depend only on the scalar estimates and the fixed domain. For the last inequality, use $d_\pm\le\operatorname{diam}\Omega$ and $\varepsilon\le1$ to obtain
	\[
	(1+d_\pm/\varepsilon)^{-(N-1)}
	\ge\frac{\varepsilon^{N-1}}{(1+\operatorname{diam}\Omega)^{N-1}}.
	\]
	
	For the interaction estimate, put $Q_\pm=Q(\cdot-y_\pm)$. At almost every point at least one of $g_+,g_-$ is zero. The squared error for that sign equals the square of its corresponding profile, which gives
	\[
	(g_+-Q_+)^2+(g_{-}-Q_-)^2\ge\min\{Q_+^2,Q_-^2\}.
	\]
	Put $L=|y_+-y_-|$ and $\mathcal B=B_1((y_++y_-)/2)$. For
	$y\in\mathcal B$ we have $|y-y_\pm|\le L/2+1$. Hence, by
	\eqref{geo:tail} and \eqref{geo:errors},
	\[
	C\Gamma_\lambda\ge
	\int_{\mathcal B}\min\{Q_+^2,Q_-^2\}\,dy
	\ge c(1+L)^{-(N-1)}e^{-L}.
	\]
	Since $L=|x_+-x_-|/\varepsilon$, this yields
	\begin{equation}\label{geo:interaction-lower}
		\Gamma_\lambda\ge c(1+L)^{-(N-1)}e^{-L}
		\ge c\varepsilon^{N-1}e^{-|x_+-x_-|/\varepsilon}.
	\end{equation}
	The last constant is uniform because $|x_+-x_-|\le\operatorname{diam}\Omega$. The first lower bound also implies $L\to\infty$: a bounded subsequence of $L$ would give a positive lower bound for $\Gamma_\lambda$, contradicting \eqref{geo:upper}.
	Put $\phi_\lambda=\min\{d_+,d_-,|x_+-x_-|/2\}=\Phi(x_+,x_-)$. Choosing the corresponding one of the three lower bounds gives
	\begin{equation}\label{geo:two-sided}
		c\varepsilon^{N-1}e^{-2\phi_\lambda/\varepsilon}
		\le\Gamma_\lambda\le Ce^{-2R_2/\varepsilon},
	\end{equation}
	where the constants are uniform over all ground states. Since
	$\phi_\lambda\le R_2$, taking logarithms gives
	\[
	2(R_2-\phi_\lambda)
	\le (N-1)\varepsilon|\log\varepsilon|
	+\varepsilon\log(C/c).
	\]
	Thus
	\begin{equation}\label{geo:rate}
		0\le R_2-\phi_\lambda
		\le \frac{N-1}{2}\varepsilon|\log\varepsilon|+C\varepsilon.
	\end{equation}
	In particular, $\phi_\lambda\to R_2$. Moreover,
	\[
	-2\phi_\lambda+(N-1)\varepsilon\log\varepsilon+\varepsilon\log c
	\le\varepsilon\log\Gamma_\lambda
	\le-2R_2+\varepsilon\log C,
	\]
	so squeezing yields
	\begin{equation}\label{geo:loglevel}
		\varepsilon\log\Gamma_\lambda\longrightarrow-2R_2.
	\end{equation}
	Compactness of $\overline\Omega^2$ and $\phi_\lambda\to R_2$ imply
	\begin{equation}\label{geo:setlimit}
		\dist\big((x_+,x_-),\mathcal P_2\big)\longrightarrow0.
	\end{equation}
	
	To recover $w_\pm$, use \eqref{geo:errors}, the Sobolev embedding, and
	\[
	\left|\|f\|_p^p-\|g\|_p^p\right|
	\le C(\|f\|_p+\|g\|_p)^{p-1}\|f-g\|_p
	\]
	together with $|\|f\|^2-\|g\|^2|\le(\|f\|+\|g\|)\|f-g\|$, to obtain
	\[
	|A(g_\pm)-A_Q|+|M(g_\pm)-M_Q|
	+|P(g_\pm)-P_Q|\le C\sqrt{\Gamma_\lambda}.
	\]
	The uniform projection estimate gives factors $r_\pm=1+O(\sqrt{\Gamma_\lambda})$.
	Since $g_\pm=t_\pm w_\pm$ and $w_+-w_-$ belongs to the Kirchhoff
	nodal Nehari set, uniqueness gives $r_\pm=t_\pm^{-1}$. Hence
	\[
	w_\pm=r_\pm g_\pm,\qquad
	r_\pm=1+O(\sqrt{\Gamma_\lambda}),\qquad
	A(w)=2A_Q+O(\sqrt{\Gamma_\lambda}).
	\]
	In particular,
	\begin{equation}\label{geo:sign-profile-rate}
		\|w_+-Q(\cdot-y_+)\|_{H^1}
		+\|w_{-}-Q(\cdot-y_-)\|_{H^1}\le C\sqrt{\Gamma_\lambda}.
	\end{equation}
	Consequently,
	\begin{equation}\label{geo:profile-rate}
		\|w-Q(\cdot-y_+)+Q(\cdot-y_-)\|_{H^1(\R^N)}
		\le C\sqrt{\Gamma_\lambda}.
	\end{equation}
	Moreover,
	\begin{equation}\label{geo:diffusion-rate}
		\frac{a+b\|\nabla u_\lambda\|_2^2}{\bar c_\lambda}
		=\alpha+\beta A(w)=1+O(\sqrt{\Gamma_\lambda}).
	\end{equation}
	
	The peak points and the number of nodal domains remain to be identified. Put $d_\lambda=\alpha+\beta A(w)\to1$. The rescaled equation is
	\[
	-d_\lambda\Delta w+w=|w|^{p-2}w\quad\text{in }\Omega_\varepsilon,
	\qquad w=0\quad\text{on }\partial\Omega_\varepsilon.
	\]
	The $H^1(\R^N)$ norm of the zero extension of $w$ is uniformly bounded by \eqref{geo:sign-profile-rate}. Choose $q>N/2$, also $q>1$, such that $(p-2)q\le2^*$ if $N=3$. This is possible because $p<2^*$. In dimension two use the whole-space Sobolev embedding with the finite exponent $(p-2)q$. In dimension one, the $L^2$ and $L^\infty$ bounds give $\|w\|_s^s\le\|w\|_\infty^{s-2}\|w\|_2^2$ for $s=(p-2)q>2$. Consequently, $V=|w|^{p-2}$ has a uniform $L^q$ bound, with no factor involving the volume of $\Omega_\varepsilon$. We prove the uniform local estimate
	\begin{equation}\label{geo:local-boundedness}
		\|w\|_{L^\infty(B_1(z)\cap\Omega_\varepsilon)}
		\le C\|w\|_{L^2(B_2(z)\cap\Omega_\varepsilon)}.
	\end{equation}
	We first justify the subsolution inequality across the boundary. Put $v=|w|$ and denote its zero extension by $\widetilde v$. Since $v\in H^1_0(\Omega_\varepsilon)$, $\widetilde v\in H^1(\R^N)$ and its weak gradient is the zero extension of $\nabla v$. Extend $V$ by zero as well, writing $\widetilde V$.
	
	For $\eta>0$ let $j_\eta(s)=\sqrt{s^2+\eta^2}-\eta$. Given any nonnegative $\varphi\in C_c^\infty(\R^N)$, the function $j_\eta'(w)\varphi$ is an admissible test in the original weak equation: $j_\eta'$ is Lipschitz for fixed $\eta$ and $j_\eta'(0)=0$, so its trace is zero even when $\varphi$ meets the boundary. The chain rule gives, with all integrals over $\Omega_\varepsilon$,
	$$
	d_\lambda\int\nabla j_\eta(w)\cdot\nabla\varphi
	+\int wj_\eta'(w)\varphi
	=\int Vwj_\eta'(w)\varphi
	-d_\lambda\int\varphi j_\eta''(w)|\nabla w|^2\le\int Vwj_\eta'(w)\varphi.
	$$
	The last term has the required sign because $j_\eta$ is convex. Also $j_\eta(0)=0$, so $j_\eta(w)$ has zero trace. As $\eta\downarrow0$, dominated convergence gives $j_\eta(w)\to v$ in $H^1$: use $|j_\eta'(w)|\le1$ and $\nabla w=0$ almost everywhere on $\{w=0\}$ for the gradient. Moreover, $wj_\eta'(w)\to v$ and $|wj_\eta'(w)|\le v$. Since $Vv=|w|^{p-1}$ is locally integrable, passage to the limit yields
	\begin{equation}\label{geo:extended-subsolution}
		d_\lambda\int_{\R^N}\nabla\widetilde v\cdot\nabla\varphi
		+\int_{\R^N}\widetilde v\varphi
		\le\int_{\R^N}\widetilde V\widetilde v\varphi
		\qquad(0\le\varphi\in C_c^\infty(\R^N)).
	\end{equation}
	Thus the zero extension is a distributional subsolution on all of $\R^N$.
	
	For the iteration, use $v=\widetilde v$ and $V=\widetilde V$ from now on. H\"older's inequality and $H^1\hookrightarrow L^{2q/(q-1)}$ make the potential pairing continuous on $H^1$. Approximation therefore extends \eqref{geo:extended-subsolution} to nonnegative compactly supported $H^1$ tests. Fix $r\ge2$ for which $v$ is locally in $L^r$, starting with $r=2$. For $k>0$, put $v_k=\min\{v,k\}$ and $F_k=v v_k^{(r-2)/2}$. Test with $\chi^2v v_k^{r-2}$, where $0\le\chi\le1$ is a smooth cutoff supported in a Euclidean ball of radius at most $2$. The test is admissible for finite $k$ because $s\mapsto s\min\{s,k\}^{r-2}$ is Lipschitz on $[0,\infty)$ and vanishes at zero. Dropping the nonnegative zeroth-order term and using the chain rule and Young's inequality gives
	\[
	\nabla F_k=
	\left(v_k^{(r-2)/2}
	+\frac{r-2}{2}v\,v_k^{(r-4)/2}\mathbf1_{\{v<k\}}\right)\nabla v,
	\]
	\[
	\int|\nabla(\chi F_k)|^2
	\le Cr^2\left(\int|\nabla\chi|^2F_k^2+\int V\chi^2F_k^2\right).
	\]
	Here $F_k^2\le v^r$. All integrals are over $\R^N$, so the same computation applies whether or not the ball meets $\partial\Omega_\varepsilon$. H\"older's inequality bounds the potential term by $\|V\|_q\|\chi F_k\|_{2q/(q-1)}^2$. Put $\theta=N/(2q)<1$. Sobolev interpolation and Young's inequality give
	\[
	\|f\|_{2q/(q-1)}^2
	\le C\|\nabla f\|_2^{2\theta}\|f\|_2^{2(1-\theta)}
	\le t\|\nabla f\|_2^2+C t^{-\theta/(1-\theta)}\|f\|_2^2.
	\]
	Choose fixed $0<d_0\le d_\lambda\le d_1$ for large $\lambda$, and let $M=\sup_\lambda\|V\|_q<\infty$. The constant $C_0$ in the gradient estimate depends only on $d_0,d_1$. Taking $f=\chi F_k$ and $t=[2C_0r^2(1+M)]^{-1}$ absorbs the potential contribution to the gradient term. With $\omega=2/(1-\theta)$, this gives
	\[
	r^2t^{-\theta/(1-\theta)}
	\le C r^{2+2\theta/(1-\theta)}
	=Cr^{2/(1-\theta)}.
	\]
	\[
	\|\nabla(\chi F_k)\|_2^2
	\le Cr^\omega(1+\|\nabla\chi\|_\infty^2)
	\int_{\operatorname{supp}\chi}|w|^r.
	\]
	The bound is independent of $k$. Choose $\kappa=3$ in dimension three and $\kappa=2$ in dimensions one and two. Apply the whole-space embedding $H^1\hookrightarrow L^{2\kappa}$ and then let $k\to\infty$ by monotone convergence. Cutoffs between radii $1\le\rho<R\le2$ yield
	\[
	\|w\|_{L^{\kappa r}(B_\rho(z)\cap\Omega_\varepsilon)}
	\le\big[Cr^\omega(1+(R-\rho)^{-2})\big]^{1/r}
	\|w\|_{L^r(B_R(z)\cap\Omega_\varepsilon)}.
	\]
	Take $r_j=2\kappa^j$ and $R_j=1+2^{-j}$. The logarithm of the product of the iteration factors is bounded by
	\[
	\sum_{j=0}^\infty
	\frac{\log C+\omega\log r_j+\log(1+4^{j+1})}{r_j}<\infty.
	\]
	This proves \eqref{geo:local-boundedness} with $C=C(N,q,d_0,d_1,M)$ for the fixed radii $1$ and $2$. The Euclidean cutoff bounds and whole-space Sobolev constants are independent of the center, the scaled domain, and its boundary coordinates. Hence this is the same estimate for interior balls and for balls meeting the boundary, uniformly in $\varepsilon$.
	
	In particular, $w$ is uniformly bounded in $L^\infty$. If $z$ has distance at least $R>3$ from both centers, then every point of $B_2(z)$ has distance at least $R-2$ from them. Equation~\eqref{geo:sign-profile-rate} and the local estimate therefore give the essential supremum bound
	\[
	\begin{aligned}
		\|w\|_{L^2(B_2(z))}
		&\le \|w_+-Q(\cdot-y_+)\|_2
		+\|w_--Q(\cdot-y_-)\|_2+\sum_{\sigma\in\{+,-\}}
		\|Q(\cdot-y_\sigma)\|_{L^2(B_2(z))}\\
		&\le C\sqrt{\Gamma_\lambda}
		+2\|Q\|_{L^2(\{|y|\ge R-2\})}.
	\end{aligned}
	\] and
	\begin{equation}\label{geo:far-small-bound}
		\mathop{\mathrm{ess\,sup}}_{\Omega_\varepsilon\setminus(B_R(y_+)\cup B_R(y_-))}|w|
		\le C\left(\|Q\|_{L^2(\{|y|\ge R-2\})}+\sqrt{\Gamma_\lambda}\right).
	\end{equation}
	Consequently,
	\begin{equation}\label{geo:far-small}
		\lim_{R\to\infty}\limsup_{\lambda\to\infty}
		\mathop{\mathrm{ess\,sup}}_{\Omega_\varepsilon\setminus(B_R(y_+)\cup B_R(y_-))}|w|=0.
	\end{equation}
	
	For each fixed $\lambda$, the equation can be written as
	\[
	-\Delta w=F_\lambda,
	\qquad F_\lambda:=d_\lambda^{-1}\bigl(|w|^{p-2}w-w\bigr)
	\in L^\infty(\Omega_\varepsilon),
	\qquad w\in H^1_0(\Omega_\varepsilon).
	\]
	The boundedness of $F_\lambda$ follows from the Moser estimate above and $d_\lambda>0$. The domain $\Omega_\varepsilon$ is bounded with smooth, hence $C^{1,1}$, boundary. The Dirichlet solvability theorem \cite[Theorem 9.15]{geo:GT} gives a solution in $W^{2,r}\cap W^{1,r}_0$ for each $r\ge2$. Uniqueness of the $H^1_0$ weak solution identifies it with $w$. The case $1<r<2$ follows by inclusion on this bounded domain. For $N=1$, the same regularity follows directly from $-w''=F_\lambda$. Taking $r>\max\{N,2\}$ and $0<\vartheta<1-N/r$, the Sobolev--Morrey embedding \cite[Theorem 7.26]{geo:GT} yields
	\[
	w\in C^{1,\vartheta}(\overline{\Omega_\varepsilon}).
	\]
	The continuous boundary values agree with the zero Sobolev trace, so $w=0$ at every point of $\partial\Omega_\varepsilon$. Since $s\mapsto |s|^{p-2}s-s$ is locally Lipschitz, $F_\lambda$ is locally $C^{0,\vartheta}$. Interior regularity \cite[Theorem 9.19]{geo:GT} then gives $w\in C^{2,\vartheta}_{\mathrm{loc}}(\Omega_\varepsilon)$, and the equation holds pointwise. For this continuous representative, applying \eqref{geo:local-boundedness} at each $z\in\Omega_\varepsilon$ shows that \eqref{geo:far-small-bound} and \eqref{geo:far-small} also hold with the pointwise supremum. These boundary regularity statements are for fixed $\lambda$; their constants may depend on $\Omega_\varepsilon$.
	
	Both centers have scaled boundary distance tending to infinity. On every fixed translated ball, the global $L^\infty$ bound and $d_\lambda\to1$ give uniform interior $W^{2,r}$ bounds for any finite $r$. Taking $r>N$ gives $C^{1,\vartheta}$ bounds for some $0<\vartheta<1$; the equation then gives interior $C^{2,\vartheta}$ bounds. The strong profiles in \eqref{geo:sign-profile-rate} identify every convergent subsequence with $Q$ or $-Q$, because the other center escapes to infinity. Thus the entire families satisfy
	\[
	w(y_++\cdot)\to Q,\qquad w(y_-+\cdot)\to-Q
	\quad\text{in }C^2_{\rm loc}(\R^N).
	\]
	Choose a fixed $R>3$ so that \eqref{geo:far-small-bound} is less than $1/2$ for all sufficiently large $\lambda$. The balls $B_R(y_+)$ and $B_R(y_-)$ are then disjoint and contained in $\Omega_\varepsilon$. Since $\min_{\overline B_R}Q>0$, the local convergence gives $w>0$ on the first ball and $w<0$ on the second.
	
	We now exclude additional nodal domains. Let $D$ be a connected component of $\{w>0\}$. It is an open subset of $\Omega_\varepsilon$, and its closure is compact. If $z\in\partial D\cap\Omega_\varepsilon$, continuity gives $w(z)\ge0$. If $w(z)>0$, a sufficiently small ball about $z$ would lie in $\{w>0\}$ and intersect $D$. Its union with $D$ would be connected, so the ball would belong to the same component, contradicting $z\in\partial D$. Thus $w=0$ on $\partial D\cap\Omega_\varepsilon$. On the remaining boundary points, $w=0$ follows from the pointwise Dirichlet condition. No regularity of $\partial D$ is required.
	
	Since $D$ is nonempty, $w$ has a positive value somewhere in $D$. Its maximum on $\overline D$ exists by continuity and compactness, is positive, and cannot lie on $\partial D$. It is therefore attained at a point $z_D\in D$, where the interior $C^2$ regularity gives $\Delta w(z_D)\le0$. The pointwise equation yields
	\[
	w(z_D)^{p-1}-w(z_D)=-d_\lambda\Delta w(z_D)\ge0,
	\qquad w(z_D)\ge1.
	\]
	Applying the same argument to $-w$ shows that each negative component contains an interior minimum with absolute value at least one. Each core ball is connected and lies in a single nodal component of its sign. Any further component would be disjoint from both core balls, where \eqref{geo:far-small-bound} gives $|w|<1/2$. Its interior extremum would contradict the amplitude bound just proved. Hence there is exactly one positive nodal domain and exactly one negative nodal domain.
	
	It remains to prove uniqueness of the peak within each of these domains. Every positive local maximum and negative local minimum has absolute value at least one, so all such points lie in the two core balls, with the corresponding signs. Also
	\[
	D^2Q(0)=\frac{Q(0)-Q(0)^{p-1}}{N}\,\mathrm{Id}<0.
	\]
	The strict inequality follows from \eqref{geo:radial-shape}. Choose $0<r_*<R$ and $\gamma_*>0$ such that $D^2Q\le-\gamma_*\mathrm{Id}$ on $\overline B_{r_*}$. By $C^2$ convergence, $w$ is strictly concave on $B_{r_*}(y_+)$ and strictly convex on $B_{r_*}(y_-)$. Each such ball contains at most one critical point. The strict monotonicity proved in \eqref{geo:radial-monotonicity} gives
	\[
	m_*:=\min_{r_*\le r\le R}(-Q'(r))>0.
	\]
	By $C^1$ convergence, $|\nabla w(y_\pm+y)|\ge m_*/2$ whenever $r_*\le|y|\le R$, for all sufficiently large $\lambda$. Thus neither annulus contains a critical point. A positive global maximum and a negative global minimum exist by continuity and the boundary condition. They are therefore the unique positive local maximum and negative local minimum. For every fixed $0<r<r_*$, the same annulus argument on $r\le|y|\le R$ places the extrema within distance $r$ of their centers for large $\lambda$. Their offsets consequently tend to zero. All bounds are independent of the chosen ground state; a sequence violating any of these conclusions would satisfy the same estimates and yield the same contradiction. The Lipschitz continuity of $\Phi$ transfers \eqref{geo:rate} to the peak points.
	
	\medskip
	\noindent\textbf{Step 3. Concentration at prescribed mass.}
	By Theorem~\ref{thm:optimized-comparison}, every sufficiently large-mass least energy normalized nodal solution is a nodal action ground state at its own positive frequency. The parameter compactness in Theorem~\ref{thm:action} implies $\lambda_\mu\to\infty$. Indeed, a bounded frequency subsequence would have a strongly convergent subsequence of action ground states and hence bounded masses. The preceding fixed-frequency estimates therefore apply.
	
	Write $\bar\varepsilon=\bar\varepsilon_{\lambda_\mu}$ and let $\bar x_\mu^\pm$ be the approximation centers constructed above. Estimate~\eqref{geo:diffusion-rate} gives
	\begin{equation}\label{geo:actual-width}
		s_\mu:=\frac{\varepsilon_\mu}{\bar\varepsilon}
		=1+O\big(\sqrt{\Gamma_{\lambda_\mu}}\big)\longrightarrow1.
	\end{equation}
	Thus $\varepsilon_\mu\to0$. By Step 2, the unique positive and negative peak points satisfy
	$x_\mu^\pm-\bar x_\mu^\pm=o(\bar\varepsilon)$, and the solution has exactly two nodal domains.
	The boundary distance is $1$-Lipschitz, so the approximation centers and \eqref{geo:actual-width} also yield
	\[
	\frac{\dist(x_\mu^\pm,\partial\Omega)}{\varepsilon_\mu}
	\ge\frac{\bar\varepsilon}{\varepsilon_\mu}
	\left(\frac{\dist(\bar x_\mu^\pm,\partial\Omega)}{\bar\varepsilon}-o(1)\right)
	\longrightarrow\infty.
	\]
	
	To verify the global strong convergence at the actual scale, put
	$f_\mu^+=\lambda_\mu^{-1/(p-2)}u_\mu^+$ and
	$f_\mu^-=-\lambda_\mu^{-1/(p-2)}u_\mu^-$, extended by zero. Equation~\eqref{geo:sign-profile-rate} gives
	\[
	h_\mu^\pm(y):=f_\mu^\pm(\bar x_\mu^\pm+\bar\varepsilon y)
	\longrightarrow Q\quad\text{in }H^1(\R^N).
	\]
	With $\zeta_\mu^\pm=(x_\mu^\pm-\bar x_\mu^\pm)/\bar\varepsilon\to0$,
	\[
	f_\mu^\pm(x_\mu^\pm+\varepsilon_\mu y)
	=h_\mu^\pm(\zeta_\mu^\pm+s_\mu y).
	\]
	For $s>0$, $\zeta\in\R^N$ and $h\in H^1(\R^N)$,
	\[
	\|h(\zeta+s\,\cdot)\|_{H^1}^2
	=s^{-N}\|h\|_2^2+s^{2-N}\|\nabla h\|_2^2.
	\]
	Consequently,
	\begin{align*}
		&\|f_\mu^\pm(x_\mu^\pm+\varepsilon_\mu\,\cdot)-Q\|_{H^1}\\
		&\quad\le C\|h_\mu^\pm-Q\|_{H^1}
		+\|Q(\zeta_\mu^\pm+s_\mu\,\cdot)-Q\|_{H^1}\longrightarrow0,
	\end{align*}
	which proves \eqref{geo:strong-signs}. Translation of the two errors gives
	the $H^1$ part of \eqref{geo:strong-remainder}. The local $C^2$ convergence
	and exterior smallness from Step 2, followed by $R\to\infty$, give the
	$L^\infty$ part; the zero extension is controlled by the boundary-distance
	limit above and the decay of $Q$.
	
	By \eqref{geo:rate}, the Lipschitz continuity of $\Phi$, and
	$x_\mu^\pm-\bar x_\mu^\pm=o(\bar\varepsilon)$,
	\[
	0\le R_2-\Phi(x_\mu^+,x_\mu^-)
	\le\frac{N-1}{2}\bar\varepsilon|\log\bar\varepsilon|+C\bar\varepsilon.
	\]
	Equations~\eqref{geo:actual-width} and \eqref{geo:upper} give
	\[
	\left|\frac{\varepsilon_\mu}{\bar\varepsilon}-1\right|
	=O\!\left(e^{-R_2/\bar\varepsilon}\right).
	\]
	The mean-value theorem applied to $t|\log t|$ therefore yields
	\[
	\left|\varepsilon_\mu|\log\varepsilon_\mu|
	-\bar\varepsilon|\log\bar\varepsilon|\right|
	\le C\bar\varepsilon(1+|\log\bar\varepsilon|)
	e^{-R_2/\bar\varepsilon}=o(\varepsilon_\mu).
	\]
	Thus replacing $\bar\varepsilon$ by $\varepsilon_\mu$ changes the error by at most $C\varepsilon_\mu$. This proves \eqref{geo:main-rate}, and hence \eqref{geo:mass-packing} by compactness. From \eqref{geo:strong-signs},
	\begin{equation}\label{geo:mass-sign-identity}
		\|u_\mu^\pm\|_2^2
		=\lambda_\mu^{2/(p-2)}\varepsilon_\mu^N\big(M_Q+o(1)\big).
	\end{equation}
	Adding the two identities and using $\|u_\mu\|_2^2=\mu$ gives
	\[
	\frac{\|u_\mu^\pm\|_2^2}{\mu}
	=\frac{M_Q+o(1)}{2M_Q+o(1)}\longrightarrow\frac12,
	\]
	which proves \eqref{geo:mass-split-main}.
	
	It remains to establish the asserted decay away from the limiting peaks. In physical variables, $v_\mu=\lambda_\mu^{-1/(p-2)}u_\mu$ solves
	\[
	-\varepsilon_\mu^2\Delta v_\mu+v_\mu=|v_\mu|^{p-2}v_\mu,
	\qquad v_\mu=0\quad\text{on }\partial\Omega.
	\]
	Fix $0<\gamma<1$ and choose $\eta>0$ such that
	$\nu:=1-\eta^{p-2}>\gamma^2$. The uniform two-peak approximation gives an $R>0$, independent of large $\mu$, such that $|v_\mu|\le\eta$ outside
	$B_{R\varepsilon_\mu}(x_\mu^+)\cup B_{R\varepsilon_\mu}(x_\mu^-)$. On this exterior domain Kato's inequality gives
	\[
	-\varepsilon_\mu^2\Delta|v_\mu|+\nu|v_\mu|\le0.
	\]
	For $r=|x-x_\mu^\pm|>0$,
	\[
	(-\varepsilon_\mu^2\Delta+\nu)e^{-\gamma r/\varepsilon_\mu}
	=\left(\nu-\gamma^2+\frac{(N-1)\gamma\varepsilon_\mu}{r}\right)
	e^{-\gamma r/\varepsilon_\mu}>0.
	\]
	Choose a constant that dominates the values on the two inner spheres. The maximum principle then yields
	\begin{equation}\label{geo:uniform-tail}
		|v_\mu(x)|\le C_\gamma\left(
		e^{-\gamma|x-x_\mu^+|/\varepsilon_\mu}
		+e^{-\gamma|x-x_\mu^-|/\varepsilon_\mu}\right)
		\quad(x\in\Omega).
	\end{equation}
	The same bound holds inside the two balls after increasing $C_\gamma$. If $K$ is a compact subset of
	$\Omega\setminus\{x^+,x^-\}$ along a convergent subsequence of centers, it follows that $|v_\mu|\le Ce^{-c/\varepsilon_\mu}$ on a fixed neighborhood of $K$. Interior gradient estimates on balls of radius $\varepsilon_\mu$ give
	$\sup_K|\nabla v_\mu|\le C\varepsilon_\mu^{-1}e^{-c/\varepsilon_\mu}\to0$.
	This proves the $C^1_{\rm loc}$ conclusion and completes part \textup{(i)}.
	
	\medskip
	\noindent\textbf{Part (ii). Concentration scale, diffusion and energy.}
	By \eqref{geo:mass-sign-identity}, \eqref{geo:actual-width}, and \eqref{geo:width-frequency},
	\begin{align*}
		\mu&=2M_Q\lambda_\mu^{2/(p-2)}\bar\varepsilon_{\lambda_\mu}^N(1+o(1))=2M_Q(2bA_Q)^{N/(4-N)}
		\lambda_\mu^{\frac{2}{p-2}-\frac{N(p-4)}{(p-2)(4-N)}}(1+o(1))\\
		&=K\lambda_\mu^{D/((p-2)(4-N))}(1+o(1)),
		\qquad 2(4-N)-N(p-4)=D.
	\end{align*}
	Since $D>0$, the exponent is $1/\sigma>0$. Therefore
	\[
	\frac{\lambda_\mu}{K^{-\sigma}\mu^\sigma}
	=\left(\frac{K\lambda_\mu^{1/\sigma}}{\mu}\right)^\sigma\longrightarrow1.
	\]
	Put $\zeta=(p-4)/((p-2)(4-N))$. Since $\sigma\zeta=\tau$, substitution into \eqref{geo:width-frequency} gives
	\[
	\varepsilon_\mu\sim(2bA_Q)^{1/(4-N)}
	(K^{-\sigma}\mu^\sigma)^{-\zeta}
	=(2bA_Q)^{1/(4-N)}K^\tau\mu^{-\tau}.
	\]
	Thus $|\log\varepsilon_\mu|=\tau\log\mu+O(1)$. Equation~\eqref{geo:main-rate} now proves \eqref{geo:mass-rate}. For $N=1$, its logarithmic coefficient is zero, so the bound improves to $C\mu^{-\tau}$.
	
	For the diffusion and energy constants, set
	\[
	\mathcal T_\mu=\lambda_\mu^{p/(p-2)}\varepsilon_\mu^N,
	\qquad A_\mu=\int_\Omega|\nabla u_\mu|^2\,dx,
	\qquad P_\mu=\int_\Omega|u_\mu|^p\,dx.
	\]
	Strong $H^1(\R^N)$ convergence in \eqref{geo:strong-signs} implies strong $L^p(\R^N)$ convergence, since $p<2^*$. Changing variables separately in each sign part gives
	\begin{align}
		A_\mu&=\lambda_\mu^{2/(p-2)}\varepsilon_\mu^{N-2}(2A_Q+o(1)),\notag\\
		P_\mu&=\mathcal T_\mu(2P_Q+o(1)),&
		\lambda_\mu\mu&=\mathcal T_\mu(2M_Q+o(1)).
		\label{geo:three-integrals}
	\end{align}
	There are no cross terms: the gradients of the two sign parts have disjoint supports almost everywhere. Since $c_\mu=\lambda_\mu\varepsilon_\mu^2$, these identities give
	\[
	\frac{c_\mu A_\mu}{\lambda_\mu\mu}\longrightarrow\frac{A_Q}{M_Q}.
	\]
	Poincar\'e's inequality gives $c_\mu=a+bA_\mu\ge a+b\Lambda_1\mu\to\infty$, so $a/c_\mu\to0$. Using $bA_\mu=c_\mu-a$, we obtain the exact relation and its limit
	\begin{equation}\label{geo:diffusion-mass-ratio}
		\frac{c_\mu^2}{\lambda_\mu\mu}\left(1-\frac a{c_\mu}\right)
		=\frac{bc_\mu A_\mu}{\lambda_\mu\mu}
		\longrightarrow\frac{bA_Q}{M_Q}.
	\end{equation}
	Taking the positive square root and inserting the already proved frequency asymptotic yields \eqref{geo:mass-diffusion}. Equivalently, $c_\mu=\lambda_\mu\varepsilon_\mu^2$ gives the exponent
	\[
	\sigma-2\tau=\frac{2p-N(p-2)}D=\frac{\sigma+1}{2}>0.
	\]
	More explicitly,
	\[
	c_\mu=\left(\frac{bA_Q}{M_Q}\right)^{1/2}
	(\lambda_\mu\mu)^{1/2}(1+o(1))
	=\left(\frac{bA_Q}{M_Q}\right)^{1/2}K^{-\sigma/2}
	\mu^{(\sigma+1)/2}(1+o(1)).
	\]
	
	To compute the least nodal energy $\mnd(\mu)=E(u_\mu)$, substitute these integral limits directly into $E$. Equation~\eqref{geo:three-integrals} gives
	\[
	\frac{aA_\mu}{\lambda_\mu\mu}\to0,\qquad
	\frac{bA_\mu^2}{\lambda_\mu\mu}\to\frac{A_Q}{M_Q},\qquad
	\frac{P_\mu}{\lambda_\mu\mu}\to\frac{P_Q}{M_Q}.
	\]
	For the middle limit, write $bA_\mu^2=(1-a/c_\mu)c_\mu A_\mu$. Therefore
	\begin{align*}
		\frac{\mnd(\mu)}{\lambda_\mu\mu}
		&=\frac{aA_\mu}{2\lambda_\mu\mu}
		+\frac{bA_\mu^2}{4\lambda_\mu\mu}
		-\frac{P_\mu}{p\lambda_\mu\mu}\\
		&\longrightarrow\frac{A_Q}{4M_Q}-\frac{P_Q}{pM_Q}
		=\frac{N(p-2)-8}{4[2p-N(p-2)]}
		=-\frac{D}{4[2p-N(p-2)]}
		=-\frac1{2(\sigma+1)}.
	\end{align*}
	Here \eqref{geo:scalar-ratios} and
	\[
	\sigma+1=\frac{2[2p-N(p-2)]}{D}
	\]
	give the last two equalities. Since $D>0$, multiplication by
	$\lambda_\mu\sim K^{-\sigma}\mu^\sigma$ proves \eqref{geo:mass-energy}.
	
	\medskip
	\noindent\textbf{Part (iii). Limiting mass distribution and geometry.}
	Take a subsequence of centers converging to
	$(x^+,x^-)\in\mathcal P_2$ and let
	$H_n^\pm(y)=\lambda_{\mu_n}^{-1/(p-2)}
	|u_{\mu_n}^\pm|(x_{\mu_n}^\pm+\varepsilon_{\mu_n}y)$.
	Then $H_n^\pm\to Q$ in $L^2(\R^N)$, and
	\[
	\big\||H_n^\pm|^2-Q^2\big\|_1
	\le(\|H_n^\pm\|_2+\|Q\|_2)\|H_n^\pm-Q\|_2\longrightarrow0.
	\]
	For any continuous $\psi$ on $\overline\Omega$, choose a bounded continuous extension to $\R^N$. The change of variables gives
	\[
	\frac1{\mu_n}\int_\Omega\psi(x)|u_{\mu_n}^\pm(x)|^2\,dx
	=\frac{\lambda_{\mu_n}^{2/(p-2)}\varepsilon_{\mu_n}^N}{\mu_n}
	\int_{\R^N}\psi(x_{\mu_n}^\pm+\varepsilon_{\mu_n}y)|H_n^\pm(y)|^2\,dy.
	\]
	The prefactor tends to $1/(2M_Q)$ by \eqref{geo:mass-sign-identity}. The difference between the last integral and $M_Q\psi(x^\pm)$ is bounded in absolute value by
	\begin{align*}
		&\|\psi\|_\infty\big\||H_n^\pm|^2-Q^2\big\|_1\\
		&\quad+\left|\int_{\R^N}
		\big[\psi(x_{\mu_n}^\pm+\varepsilon_{\mu_n}y)-\psi(x^\pm)\big]Q(y)^2\,dy\right|.
	\end{align*}
	Strong $L^1$ convergence and dominated convergence therefore give
	\[
	\lim_{n\to\infty}\frac1{\mu_n}
	\int_\Omega\psi(x)|u_{\mu_n}^\pm(x)|^2\,dx
	=\frac1{2M_Q}\int_{\R^N}\psi(x^\pm)Q^2\,dy
	=\frac12\psi(x^\pm).
	\]
	Since $|u_{\mu_n}|^2=|u_{\mu_n}^+|^2+|u_{\mu_n}^-|^2$,
	\eqref{geo:mass-measures} follows. Moreover,
	\[
	R_2=\Phi(x^+,x^-)
	\le\dist(x^\pm,\partial\Omega),\qquad
	2R_2\le |x^+-x^-|,
	\]
	which proves \eqref{geo:macroscopic-separation}.
	
	If the optimal unordered pair is unique, compactness gives convergence up
	to interchange. For $(0,L)$ and $0<x<y<L$, an admissible radius $r$ satisfies
	\[
	L=x+(y-x)+(L-y)\ge r+2r+r=4r.
	\]
	Equality holds exactly at $(x,y)=(L/4,3L/4)$. For $B_R(0)$,
	\[
	2r\le |x-y|\le |x|+|y|\le2(R-r),\qquad r\le R/2.
	\]
	Equality forces $|x|=|y|=R/2$ and $y=-x$, proving the stated examples.
\end{proof}

\begin{remark}
	The estimate \eqref{geo:main-rate} controls the deficit $R_2-\Phi(x_\mu^+,x_\mu^-)$. A convergence rate for $\dist((x_\mu^+,x_\mu^-),\mathcal P_2)$ depends on the geometry of $\Phi$ near $\mathcal P_2$.
\end{remark}

\section{Small-mass asymptotics and reduction to the second eigenspace}\label{sec:reduction}
Throughout this section, $\Omega$ is a bounded domain with smooth boundary, $a,b>0$, $1\le N\le3$, and $4<p<2^*$.

\subsection{Rescaling and coordinates on the constraint sphere}
For real parameters $\mu,\varepsilon$ and $v\in\Hh$, define
\begin{equation}\label{eq:scaled-functional}
	\mathcal F_{\mu,\varepsilon}(v)
	=\frac a2\int_\Omega|\nabla v|^2\dd
	+\frac{b\mu}{4}\left(\int_\Omega|\nabla v|^2\dd\right)^2
	-\frac{\varepsilon}{p}\int_\Omega|v|^p\dd.
\end{equation}

Let $P_2$ be the $L^2$-orthogonal projection onto $V_2$, and let
\[
Z=\left\{w\in\Hh:\int_\Omega w\phi\dd=0
\ \text{for every }\phi\in V_2\right\}.
\]

Fix $r_0>0$ so small that $\|w\|_{H^1_0}<r_0$ implies $\int_\Omega w^2\dd<1/2$. For $\phi\in\mathbb S_2$ and $w\in Z$ with this bound, define
\begin{equation}\label{eq:chart}
	q(w)=\left(1-\int_\Omega w^2\dd\right)^{1/2},\qquad
	v=q(w)\phi+w.
\end{equation}

For $w\in Z$, set
\begin{equation}\label{eq:Q}
	Q(w)=\int_\Omega|\nabla w|^2\dd-\Lambda_2\int_\Omega w^2\dd.
\end{equation}

\begin{lemma}\label{lem:rescaled-coordinates}
	For $\mu>0$ and $u\in S_\mu$, put $v=u/\sqrt\mu$. Then $v\in S_1$ and
	\begin{equation}\label{eq:energy-scale-identity}
		E(\sqrt\mu\,v)=\mu\mathcal F_{\mu,\mu^{(p-2)/2}}(v).
	\end{equation}
	The representation \eqref{eq:chart} gives smooth coordinates on $S_1$ near $\mathbb S_2$. For every $\varepsilon\in\R$ and every $(\phi,w)$ in this coordinate neighborhood,
	\begin{align}
		\mathcal F_{\mu,\varepsilon}(q(w)\phi+w)
		={}&\frac{a\Lambda_2}{2}+\frac{b\mu\Lambda_2^2}{4}
		+\frac{a+b\mu\Lambda_2}{2}Q(w)+\frac{b\mu}{4}Q(w)^2\notag\\
		&-\frac{\varepsilon}{p}\int_\Omega|q(w)\phi+w|^p\dd.
		\label{eq:exact-reduction}
	\end{align}
\end{lemma}
\begin{proof}
	\noindent\textbf{Step 1. Rescaling the energy.}
	For $u\in S_\mu$, set $v=u/\sqrt\mu$. Then $\int_\Omega v^2\dd=1$, and
	\[
	\int_\Omega|\nabla u|^2\dd=\mu\int_\Omega|\nabla v|^2\dd,
	\qquad
	\int_\Omega|u|^p\dd=\mu^{p/2}\int_\Omega|v|^p\dd.
	\]
	Consequently,
	\begin{align}
		\frac{E(\sqrt\mu\,v)}{\mu}
		&=\frac a2\int_\Omega|\nabla v|^2\dd
		+\frac{b\mu}{4}\left(\int_\Omega|\nabla v|^2\dd\right)^2
		-\frac{\mu^{(p-2)/2}}p\int_\Omega|v|^p\dd.
		\label{eq:rescale-energy}
	\end{align}
	
	Taking $\varepsilon=\mu^{(p-2)/2}$ gives \eqref{eq:energy-scale-identity}.
	
	The decomposition $\Hh=V_2\oplus Z$ is also orthogonal in the Dirichlet inner product. Indeed, for $\phi\in V_2$ and $w\in Z$,
	\begin{equation}\label{eq:spectral-orthogonality}
		\int_\Omega\nabla\phi\cdot\nabla w\dd
		=\Lambda_2\int_\Omega\phi w\dd=0.
	\end{equation}
	
	By orthogonality,
	$$
	\int_\Omega(q(w)\phi+w)^2\dd
	=q(w)^2\int_\Omega\phi^2\dd
	+2q(w)\int_\Omega\phi w\dd+\int_\Omega w^2\dd=1-\int_\Omega w^2\dd+\int_\Omega w^2\dd=1.
	$$
	\medskip
	\noindent\textbf{Step 2. Coordinates near the eigensphere.}
	Conversely, suppose $v\in S_1$ is sufficiently close to $\mathbb S_2$. Then $P_2v\ne0$ and its coordinates are
	\begin{equation}\label{eq:chart-inverse}
		w=(1-P_2)v,\qquad
		\phi=\frac{P_2v}{\|P_2v\|_2},\qquad
		\|P_2v\|_2^2=1-\|w\|_2^2.
	\end{equation}
	Thus \eqref{eq:chart} gives smooth coordinates near $\mathbb S_2$ in $S_1$.
	
	Equation~\eqref{eq:spectral-orthogonality} gives
	\begin{align}
		\int_\Omega|\nabla(q(w)\phi+w)|^2\dd
		&=q(w)^2\int_\Omega|\nabla\phi|^2\dd
		+2q(w)\int_\Omega\nabla\phi\cdot\nabla w\dd
		+\int_\Omega|\nabla w|^2\dd\notag\\
		&=\Lambda_2\left(1-\int_\Omega w^2\dd\right)
		+\int_\Omega|\nabla w|^2\dd\notag\\
		&=\Lambda_2+Q(w),\label{eq:exact-gradient}
	\end{align}
	by the definition of $Q$.
	Substitution of \eqref{eq:exact-gradient} into \eqref{eq:scaled-functional} gives \eqref{eq:exact-reduction}.
\end{proof}

\subsection{The equation in the orthogonal complement}
\begin{lemma}\label{lem:normal-equation}
	For $\phi\in\mathbb S_2$ and $w\in Z$ in the coordinate neighborhood,
	stationarity of $w\mapsto\mathcal F_{\mu,\varepsilon}(q(w)\phi+w)$
	in $Z$ is equivalent to
	\begin{align}
		&\big[a+b\mu(\Lambda_2+Q(w))\big]
		\left(\int_\Omega\nabla w\cdot\nabla h\dd-\Lambda_2\int_\Omega wh\dd\right)\notag\\
		&\qquad=\varepsilon\int_\Omega|q(w)\phi+w|^{p-2}(q(w)\phi+w)
		\left(h-\frac{\int_\Omega wh\dd}{q(w)}\phi\right)\dd,
		\qquad h\in Z.
		\label{eq:normal}
	\end{align}
\end{lemma}
\begin{proof}
	For $h\in Z$, differentiating $q(w)^2=1-\int_\Omega w^2\dd$ gives
	\[
	Dq(w)[h]=-\frac{\int_\Omega wh\dd}{q(w)}.
	\]
	In particular,
	\begin{equation}\label{eq:coordinate-w-derivative}
		D_w(q(w)\phi+w)[h]
		=h-\frac{\int_\Omega wh\dd}{q(w)}\phi.
	\end{equation}
	The derivatives of the gradient terms in \eqref{eq:exact-reduction} are
	\begin{align*}
		DQ(w)[h]
		&=2\int_\Omega\nabla w\cdot\nabla h\dd
		-2\Lambda_2\int_\Omega wh\dd,\\
		D_w\left(\frac{a+b\mu\Lambda_2}{2}Q(w)\right)[h]
		&=(a+b\mu\Lambda_2)
		\left(\int_\Omega\nabla w\cdot\nabla h\dd-\Lambda_2\int_\Omega wh\dd\right),\\
		D_w\left(\frac{b\mu}{4}Q(w)^2\right)[h]
		&=b\mu Q(w)
		\left(\int_\Omega\nabla w\cdot\nabla h\dd-\Lambda_2\int_\Omega wh\dd\right).
	\end{align*}
	For the nonlinear term, the chain rule and \eqref{eq:coordinate-w-derivative} yield
	\begin{align*}
		&D_w\left(\frac{\varepsilon}{p}
		\int_\Omega|q(w)\phi+w|^p\dd\right)[h]\\
		&\qquad=\varepsilon\int_\Omega|q(w)\phi+w|^{p-2}(q(w)\phi+w)
		\left(h-\frac{\int_\Omega wh\dd}{q(w)}\phi\right)\dd.
	\end{align*}
	Stationarity with respect to $w$ is therefore equivalent to \eqref{eq:normal}.
\end{proof}

\begin{lemma}\label{lem:normal}
	After decreasing $r_0$ if necessary, there are $\mu_0,\varepsilon_0>0$ such that, for
	$|\mu|<\mu_0$, $|\varepsilon|<\varepsilon_0$ and $\phi\in\mathbb S_2$,
	equation \eqref{eq:normal} has exactly one solution with $\|w\|_{H^1_0}<r_0$.
	Denote this solution by $W(\mu,\varepsilon,\phi)$. It is $C^1$ in local coordinates and satisfies
	\begin{equation}\label{eq:normal-W-bound}
		\|W(\mu,\varepsilon,\phi)\|_{H^1_0}\le C|\varepsilon|,
		\qquad W(\mu,0,\phi)=0.
	\end{equation}
	The constants are independent of $\phi$, and
	\begin{equation}\label{eq:normal-W-odd}
		W(\mu,\varepsilon,-\phi)=-W(\mu,\varepsilon,\phi).
	\end{equation}
\end{lemma}
\begin{proof}
	\noindent\textbf{Step 1. Invertibility of the normal linearization.}
	Let $Z^*$ be the continuous dual of $Z$ with its Dirichlet norm. Define $\mathcal L:Z\to Z^*$ by
	\[
	\langle \mathcal Lw,h\rangle
	=\int_\Omega\nabla w\cdot\nabla h\dd-\Lambda_2\int_\Omega wh\dd.
	\]
	Let $\{e_j\}$ be an $L^2$-orthonormal basis of Dirichlet eigenfunctions, indexed so that $-\Delta e_j=\Lambda_j e_j$. If
	$w=\sum_{\Lambda_j\ne\Lambda_2}w_je_j\in Z$, then
	\[
	\|w\|_{H^1_0}^2=\sum_{\Lambda_j\ne\Lambda_2}\Lambda_jw_j^2,
	\qquad
	\langle \mathcal Lw,e_j\rangle=(\Lambda_j-\Lambda_2)w_j.
	\]
	Since $\Lambda_2$ is isolated and $\Lambda_j\to\infty$,
	\begin{equation}\label{eq:spectral-inverse}
		\gamma_2:=\inf_{\Lambda_j\ne\Lambda_2}
		\frac{|\Lambda_j-\Lambda_2|}{\Lambda_j}>0.
	\end{equation}
	For $f\in Z^*$, put $f_j=\langle f,e_j\rangle$. Since
	$\{e_j/\sqrt{\Lambda_j}:\Lambda_j\ne\Lambda_2\}$ is an orthonormal basis for $Z$ in the Dirichlet inner product,
	\[
	\|f\|_{Z^*}^2=\sum_{\Lambda_j\ne\Lambda_2}\frac{|f_j|^2}{\Lambda_j}.
	\]
	The function
	\[
	w=\sum_{\Lambda_j\ne\Lambda_2}\frac{f_j}{\Lambda_j-\Lambda_2}e_j
	\]
	belongs to $Z$, and
	\begin{equation}
		\|w\|_{H^1_0}^2
		=\sum_{\Lambda_j\ne\Lambda_2}
		\frac{\Lambda_j|f_j|^2}{(\Lambda_j-\Lambda_2)^2}\le\gamma_2^{-2}
		\sum_{\Lambda_j\ne\Lambda_2}\frac{|f_j|^2}{\Lambda_j}
		=\gamma_2^{-2}\|f\|_{Z^*}^2.
		\label{eq:L-inverse-bound}
	\end{equation}
	Testing against finite sums of eigenfunctions and using density shows that the series solves $\mathcal Lw=f$. Its coefficients are uniquely determined. Thus $\mathcal L$ is an isomorphism and $\|\mathcal L^{-1}\|\le\gamma_2^{-1}$.
	Let $\mathcal R(\mu,\varepsilon,\phi,w)\in Z^*$ be the difference between the left and right sides of \eqref{eq:normal}. For all small $\mu$ and all $\phi\in\mathbb S_2$,
	\[
	\mathcal R(\mu,0,\phi,0)=0.
	\]
	At $w=0$, the identities $Q(0)=0$, $DQ(0)=0$ and $Dq(0)=0$ hold. Differentiation with respect to $w$ at $\varepsilon=0$ consequently gives
	\begin{equation}\label{eq:normal-linearization}
		D_w\mathcal R(\mu,0,\phi,0)=(a+b\mu\Lambda_2)\mathcal L.
	\end{equation}
	Choose $\mu_0$ so that $|\mu|<\mu_0$ implies $a+b\mu\Lambda_2\ge a/2$. Then
	\[
	\left\|[D_w\mathcal R(\mu,0,\phi,0)]^{-1}\right\|
	\le\frac{2}{a\gamma_2}.
	\]
	
	The map $\mathcal R$ is $C^1$ for $4<p<2^*$. Indeed, the functional $P(v)=\int_\Omega |v|^p\dd$ is $C^2$ on $\Hh$, with
	\[
	D^2P(v)[h,k]=p(p-1)\int_\Omega |v|^{p-2}hk\dd.
	\]
	H\"older's inequality and continuity of $v\mapsto |v|^{p-2}$ from $L^p$ to $L^{p/(p-2)}$ show that this derivative is continuous. The other terms are smooth in the coordinate neighborhood.
	
	\medskip
	\noindent\textbf{Step 2. Uniform solution of the normal equation.}
	To obtain existence and uniqueness in a ball independent of $\phi\in\mathbb S_2$, put
	$A_\mu=(a+b\mu\Lambda_2)\mathcal L$ and define
	\[
	\mathcal T_{\mu,\varepsilon,\phi}(w)
	=w-A_\mu^{-1}\mathcal R(\mu,\varepsilon,\phi,w).
	\]
	At $\varepsilon=0,w=0$, its derivative in $w$ is zero, uniformly in
	$\phi$ and in a smaller closed $\mu$ interval. Continuity of
	$D_w\mathcal R$, the uniform inverse bound, and compactness of that
	interval times $\mathbb S_2$ allow us to decrease $r_0$ and choose $\varepsilon_0>0$ such
	that
	\[
	\|D_w\mathcal T_{\mu,\varepsilon,\phi}(w)\|\le\frac12
	\quad\text{for }\|w\|_{H^1_0}\le r_0,
	\quad |\varepsilon|\le\varepsilon_0.
	\]
	The residual at zero is
	$\mathcal R(\mu,\varepsilon,\phi,0)[h]
	=-\varepsilon\int|\phi|^{p-2}\phi h$, so
	$\|\mathcal T_{\mu,\varepsilon,\phi}(0)\|_{H^1_0}
	\le C|\varepsilon|$ uniformly. Decrease $\varepsilon_0$ so that
	$C\varepsilon_0\le r_0/4$. For brevity, write $\mathcal T=\mathcal T_{\mu,\varepsilon,\phi}$. The mean-value formula then gives
	\[
	\|\mathcal T(w)\|_{H^1_0}\le r_0/2+r_0/4<r_0,
	\qquad
	\|\mathcal T(w_1)-\mathcal T(w_2)\|_{H^1_0}
	\le\frac12\|w_1-w_2\|_{H^1_0}.
	\]
	The contraction theorem gives a unique fixed point $W$ in the closed ball. This point lies in the interior and satisfies
	\[
	\|W\|_{H^1_0}\le\tfrac12\|W\|_{H^1_0}+C|\varepsilon|,
	\]
	which proves \eqref{eq:normal-W-bound}, including $W(\mu,0,\phi)=0$.
	
	Write $\operatorname{Id}_Z$ for the identity on $Z$. Then
	$D_w\mathcal R=A_\mu(\operatorname{Id}_Z-D_w\mathcal T)$ is invertible
	throughout this ball by the convergent Neumann series, with inverse norm
	at most $4/(a\gamma_2)$. The implicit function theorem applied at each fixed
	point yields $C^1$ parameter dependence in local coordinates on
	$\mathbb S_2$. Uniqueness makes these local maps agree on overlaps.
	Both sides of \eqref{eq:normal} change sign when $(\phi,w)$ is replaced by $(-\phi,-w)$. Thus $-W(\mu,\varepsilon,\phi)$ solves the equation for the direction $-\phi$. Uniqueness gives \eqref{eq:normal-W-odd}.
\end{proof}

\subsection{The reduced variational functional}
For $\mu>0$ small, set
\begin{align}
	W_\mu(\phi)&=W(\mu,\mu^{(p-2)/2},\phi),\notag\\
	v_\mu(\phi)&=q(W_\mu(\phi))\phi+W_\mu(\phi),\label{eq:reduced-v}\\
	\Psi(\mu,\phi)&=E(\sqrt\mu\,v_\mu(\phi)).
	\label{eq:Psi}
\end{align}
The function $\Psi(\mu,\cdot)$ is even and $C^1$ on $\mathbb S_2$.

\begin{lemma}\label{lem:critical-correspondence}
	For every sufficiently small $\mu>0$, a direction $\phi\in\mathbb S_2$ is a critical point of $\Psi(\mu,\cdot)$ if and only if
	$u=\sqrt\mu\,v_\mu(\phi)$ is a critical point of $E|_{S_\mu}$.
	Conversely, every constrained critical point $u$ with $u/\sqrt\mu$ sufficiently close to $\mathbb S_2$ has this form.
\end{lemma}
\begin{proof}
	\noindent\textbf{Step 1. Tangent coordinates.}
	Fix $\mu$, put $\varepsilon=\mu^{(p-2)/2}$ and write
	$v=q(w)\phi+w$. The tangent spaces are
	\[
	T_\phi\mathbb S_2=\left\{\psi\in V_2:\int_\Omega\phi\psi\dd=0\right\},
	\qquad
	T_vS_1=\left\{\zeta\in\Hh:\int_\Omega v\zeta\dd=0\right\}.
	\]
	The derivative of the coordinate map in \eqref{eq:chart} is
	\begin{equation}\label{eq:chart-tangent}
		(\psi,h)\longmapsto
		q(w)\psi+h-\frac{\int_\Omega wh\dd}{q(w)}\phi,
		\qquad \psi\in T_\phi\mathbb S_2,\quad h\in Z.
	\end{equation}
	The image lies in $T_vS_1$. Orthogonality eliminates the mixed terms, and the remaining inner product is
	\[
	\int_\Omega v\left(q(w)\psi+h-\frac{\int_\Omega wh\dd}{q(w)}\phi\right)\dd
	=\int_\Omega wh\dd-\int_\Omega wh\dd=0.
	\]
	For the converse, take $\zeta\in T_vS_1$ and set
	\[
	h=(1-P_2)\zeta,\qquad
	\psi=\frac1{q(w)}
	\left(P_2\zeta+\frac{\int_\Omega wh\dd}{q(w)}\phi\right).
	\]
	The equality $\int v\zeta=0$ reads
	\[
	q(w)\int_\Omega\phi P_2\zeta\dd+\int_\Omega wh\dd=0.
	\]
	It follows that $\int\phi\psi=0$. Substitution into \eqref{eq:chart-tangent} gives exactly $\zeta$.
	
	Now let $w=W_\mu(\phi)$. Equation~\eqref{eq:normal} gives
	\begin{equation}\label{eq:normal-annihilation}
		\mathcal F_{\mu,\varepsilon}'(v)
		\left[h-\frac{\int_\Omega wh\dd}{q(w)}\phi\right]=0
		\qquad(h\in Z).
	\end{equation}
	For $\psi\in T_\phi\mathbb S_2$, differentiating \eqref{eq:Psi} along $\mathbb S_2$ gives
	\begin{equation}\label{eq:reduced-tangent-derivative}
		D_\phi\Psi(\mu,\phi)[\psi]
		=\mu\mathcal F_{\mu,\varepsilon}'(v)
		\left[q(w)\psi+D_\phi W_\mu(\phi)[\psi]
		-\frac{\int_\Omega wD_\phi W_\mu(\phi)[\psi]\dd}{q(w)}\phi\right]
		=\mu q(w)\mathcal F_{\mu,\varepsilon}'(v)[\psi].
	\end{equation}
	Here $D_\phi W_\mu(\phi)[\psi]\in Z$, so \eqref{eq:normal-annihilation} cancels its two contributions. Suppose that $\phi$ is critical for $\Psi(\mu,\cdot)$. Combining \eqref{eq:normal-annihilation}, \eqref{eq:reduced-tangent-derivative} and the decomposition \eqref{eq:chart-tangent}, we obtain
	\[
	\mathcal F_{\mu,\varepsilon}'(v)[\zeta]=0
	\qquad(\zeta\in T_vS_1).
	\]
	Set $\lambda=-\mathcal F_{\mu,\varepsilon}'(v)[v]$. For any $h\in\Hh$, decompose
	$h=(h-(\int vh)v)+(\int vh)v$.
	The first term is tangent to $S_1$, hence
	\[
	\mathcal F_{\mu,\varepsilon}'(v)[h]=-\lambda\int_\Omega vh\dd.
	\]
	Writing out the derivative yields
	\begin{equation}\label{eq:v-weak-equation}
		\left(a+b\mu\int_\Omega|\nabla v|^2\dd\right)
		\int_\Omega\nabla v\cdot\nabla h\dd
		+\lambda\int_\Omega vh\dd
		=\mu^{(p-2)/2}\int_\Omega|v|^{p-2}vh\dd.
	\end{equation}
	Multiplication by $\sqrt\mu$ gives the weak equation for $u=\sqrt\mu\,v$, since
	$\sqrt\mu\,\mu^{(p-2)/2}|v|^{p-2}v=|u|^{p-2}u$.
	
	\medskip
	\noindent\textbf{Step 2. The converse correspondence.}
	Conversely, let $u$ be a constrained critical point and suppose $v=u/\sqrt\mu$ belongs to the coordinate neighborhood. Write $v=q(w)\phi+w$. Its constrained derivative vanishes on every vector in \eqref{eq:chart-tangent}, in particular on the vectors with $\psi=0$. Therefore $w$ solves \eqref{eq:normal}. Lemma~\ref{lem:normal} gives $w=W_\mu(\phi)$. From \eqref{eq:reduced-tangent-derivative}, it follows that $D_\phi\Psi(\mu,\phi)=0$.
\end{proof}

\subsection{Selection of the limiting profiles and energy expansion}
\begin{proposition}\label{prop:local-construction}
	For every sufficiently small $\mu>0$, any minimum point $\phi_\mu$ of $\Psi(\mu,\cdot)$ gives a normalized nodal solution
	\begin{equation}\label{eq:small-constructed}
		u_\mu=\sqrt\mu\,v_\mu(\phi_\mu).
	\end{equation}
	Uniformly over these minimum points,
	\begin{equation}\label{eq:comparison-energy}
		E(u_\mu)=\frac{a\Lambda_2}{2}\mu+\frac{b\Lambda_2^2}{4}\mu^2
		-\frac{K_2}{p}\mu^{p/2}+O(\mu^{p-1}).
	\end{equation}
	There is a constant $C_0$ such that $E(u_\mu)\le C_0\mu$ for all such $\mu$.
\end{proposition}
\begin{proof}
	\noindent\textbf{Step 1. Construction and sign of the solution.}
	Compactness of $\mathbb S_2$ ensures that $\Psi(\mu,\cdot)$ attains its minimum. By Lemma~\ref{lem:critical-correspondence}, the corresponding $u_\mu$ is a constrained critical point of mass $\mu$.
	
	Let $e_1$ be a positive first eigenfunction. Every $\phi\in\mathbb S_2$ satisfies $\int\phi e_1=0$ and $\|\phi\|_2=1$. Both $\phi^+$ and $\phi^-$ are therefore nonzero. Compactness and continuity give
	\[
	\sigma_2:=\min_{\phi\in\mathbb S_2}
	\min\{\|\phi^+\|_2,\|\phi^-\|_2\}>0.
	\]
	For $w=W_\mu(\phi)$, rationalizing the square root gives the exact identity
	\begin{equation}\label{eq:q-difference}
		q(w)-1=-\frac{\int_\Omega w^2\dd}{1+q(w)}.
	\end{equation}
	Lemma~\ref{lem:normal}, Poincar\'e's inequality and $\|\phi\|_{H^1_0}=\sqrt{\Lambda_2}$ yield
	\begin{equation}
		\|v_\mu(\phi)-\phi\|_{H^1_0}
		\le\|W_\mu(\phi)\|_{H^1_0}
		+\sqrt{\Lambda_2}\frac{\|W_\mu(\phi)\|_2^2}{1+
			q(W_\mu(\phi))}\le C\mu^{(p-2)/2}.\label{eq:v-phi-bound}
	\end{equation}
	Consequently,
	\[
	\|v_\mu(\phi)^\pm\|_2
	\ge\|\phi^\pm\|_2-\|v_\mu(\phi)-\phi\|_2
	\ge\sigma_2-C\mu^{(p-2)/2}>0
	\]
	for small $\mu$, uniformly in $\phi$. In particular, $u_\mu$ is nodal.
	
	\medskip
	\noindent\textbf{Step 2. Expansion of the reduced minimum.}
	For the energy estimate, put $\varepsilon=\mu^{(p-2)/2}$. Poincar\'e's inequality gives
	\begin{equation}\label{eq:Q-bound}
		|Q(w)|\le\left(1+\frac{\Lambda_2}{\Lambda_1}\right)\|w\|_{H^1_0}^2.
	\end{equation}
	Thus $Q(W_\mu(\phi))=O(\varepsilon^2)$ uniformly on $\mathbb S_2$. The integral form of the first-order Taylor formula gives
	$$\int_\Omega|v_\mu(\phi)|^p\dd-\int_\Omega|\phi|^p\dd=p\int_0^1\int_\Omega
	|\phi+t(v_\mu(\phi)-\phi)|^{p-2}
	(\phi+t(v_\mu(\phi)-\phi))(v_\mu(\phi)-\phi)\dd\,dt.
	$$
	By H\"older's inequality and \eqref{eq:v-phi-bound}, the absolute value is bounded by
	\[
	C\big(\|\phi\|_p+\|v_\mu(\phi)-\phi\|_p\big)^{p-1}
	\|v_\mu(\phi)-\phi\|_p\le C\varepsilon.
	\]
	Multiply \eqref{eq:exact-reduction} by $\mu$. The errors contributed by its last three terms are, respectively,
	\[
	O(\mu\varepsilon^2),\qquad
	O(\mu^2\varepsilon^4),\qquad
	O(\mu\varepsilon^2).
	\]
	Since $\mu\varepsilon^2=\mu^{p-1}$ and $\mu\varepsilon=\mu^{p/2}$, it follows that
	\begin{equation}\label{eq:uniform-reduced-energy}
		\Psi(\mu,\phi)
		=\frac{a\Lambda_2}{2}\mu+\frac{b\Lambda_2^2}{4}\mu^2
		-\frac{\mu^{p/2}}p\int_\Omega|\phi|^p\dd+O(\mu^{p-1}),
	\end{equation}
	uniformly in $\phi$.
	
	Choose $\phi_*\in\mathcal K_2$. Minimality and \eqref{eq:uniform-reduced-energy} give
	\[
	\frac{\mu^{p/2}}p
	\left(K_2-\int_\Omega|\phi_\mu|^p\dd\right)\le C\mu^{p-1}.
	\]
	The expression in parentheses is nonnegative by the definition of $K_2$. Division by $\mu^{p/2}/p$ yields
	\begin{equation}\label{eq:first-selection}
		0\le K_2-\int_\Omega|\phi_\mu|^p\dd\le C\mu^{(p-2)/2}.
	\end{equation}
	Its contribution to the energy is at most
	$C\mu^{p/2}\mu^{(p-2)/2}=C\mu^{p-1}$. This proves \eqref{eq:comparison-energy}. Dividing that expansion by $\mu$ gives $E(u_\mu)/\mu=a\Lambda_2/2+o(1)$.
\end{proof}

\subsection{The least nodal energy property}\label{sec:comparison}
Wang-Chang~\cite[Theorem~1.2]{wangchang2026} proved attainment of the least nodal energy under the hypotheses of Theorem~\ref{thm:small} for sufficiently small mass. They also showed that every family of minimizers satisfies
\[
\operatorname{dist}_{H^1_0}\left(\frac{z_\mu}{\sqrt\mu},\mathbb S_2\right)\longrightarrow0.
\]
The convergence is uniform over all least energy normalized nodal solutions. Otherwise, there would be $\epsilon_0>0$, masses $\mu_n\downarrow0$ and least energy normalized nodal solutions $z_n$ of mass $\mu_n$ such that
\[
\operatorname{dist}_{H^1_0}\left(\frac{z_n}{\sqrt{\mu_n}},\mathbb S_2\right)
\ge\epsilon_0
\quad\text{for every }n.
\]
This contradicts the cited convergence result, which applies to any such choice of least energy normalized nodal solutions.

\begin{proof}[Proof of Theorem~\ref{thm:small}]
	\noindent\textbf{Step 1. Identification of the least nodal energy.}
	By the convergence quoted above, every least energy normalized nodal solution belongs to the coordinate neighborhood of Lemma~\ref{lem:critical-correspondence} for sufficiently small mass. Each such solution therefore has the form
	\[
	z_\mu=\sqrt\mu\,[q(W_\mu(\phi))\phi+W_\mu(\phi)]
	\qquad\text{for some }\phi\in\mathbb S_2,
	\]
	and $E(z_\mu)=\Psi(\mu,\phi)\ge\min_{\psi\in\mathbb S_2}\Psi(\mu,\psi)$. Proposition~\ref{prop:local-construction} gives a nodal solution at this reduced minimum. The reverse inequality follows from the definition of $\mnd(\mu)$, so
	\begin{equation}\label{eq:exact-small-level}
		\mnd(\mu)=\min_{\phi\in\mathbb S_2}\Psi(\mu,\phi).
	\end{equation}
	Every minimum point of $\Psi(\mu,\cdot)$ therefore yields a least energy normalized nodal solution. Conversely, every least energy normalized nodal solution corresponds to a minimum point.
	
	\medskip
	\noindent\textbf{Step 2. Energy and frequency expansions.}
	Equation~\eqref{eq:comparison-energy} proves \eqref{eq:smallenergy-main}. Let $u_\mu$ be any least energy normalized nodal solution, and let $\phi_\mu$ be its reduced direction. Write
	$w_\mu=W_\mu(\phi_\mu)$ and $v_\mu=u_\mu/\sqrt\mu$.
	The estimates \eqref{eq:normal-W-bound}, \eqref{eq:Q-bound} and \eqref{eq:exact-gradient} give
	\[
	|Q(w_\mu)|\le C\mu^{p-2},\qquad
	\int_\Omega|\nabla v_\mu|^2\dd=\Lambda_2+Q(w_\mu).
	\]
	Multiplication by $\mu$ proves \eqref{eq:smallgradient-main}. Similarly,
	$$
	\left|\int_\Omega|v_\mu|^p\dd-K_2\right|
	\le\left|\int_\Omega|v_\mu|^p\dd-\int_\Omega|\phi_\mu|^p\dd\right|
	+\left|\int_\Omega|\phi_\mu|^p\dd-K_2\right|\le C\mu^{(p-2)/2},
	$$
	by the Taylor estimate in Proposition~\ref{prop:local-construction} and \eqref{eq:first-selection}.
	
	Testing \eqref{eq:v-weak-equation} with $v_\mu$ gives
	\begin{equation}\label{eq:lambda-exact-small}
		\lambda(u_\mu)=\mu^{(p-2)/2}\int_\Omega|v_\mu|^p\dd
		-\left(a+b\mu\int_\Omega|\nabla v_\mu|^2\dd\right)
		\int_\Omega|\nabla v_\mu|^2\dd.
	\end{equation}
	For its gradient contribution, the exact product is
	$$\left[a+b\mu(\Lambda_2+Q(w_\mu))\right](\Lambda_2+Q(w_\mu))=a\Lambda_2+b\mu\Lambda_2^2
	+(a+2b\mu\Lambda_2)Q(w_\mu)+b\mu Q(w_\mu)^2.
	$$
	The last two terms are $O(\mu^{p-2})$ and $O(\mu^{2p-3})$, respectively. The nonlinear term satisfies
	\[
	\mu^{(p-2)/2}\int_\Omega|v_\mu|^p\dd
	=K_2\mu^{(p-2)/2}+O(\mu^{p-2}).
	\]
	Substitution into \eqref{eq:lambda-exact-small} proves \eqref{eq:smallfrequency-main}.
	
	\medskip
	\noindent\textbf{Step 3. Selection of the limiting profile.}
	To prove \eqref{eq:selection-main}, take any sequence of minimum points $\phi_{\mu_n}$ with $\mu_n\downarrow0$. Compactness gives a subsequence converging in $V_2$ to some $\phi\in\mathbb S_2$. By \eqref{eq:first-selection},
	$\int|\phi|^p=K_2$, so $\phi\in\mathcal K_2$.
	Consequently, $\dist_{H^1_0}(\phi_\mu,\mathcal K_2)\to0$ uniformly over the minimum set. For $u_\mu/\sqrt\mu$, the corresponding conclusion follows from \eqref{eq:v-phi-bound}.
	
	Finally, the energy expansion implies $\mnd(\mu)/\mu\to a\Lambda_2/2>0$. The frequency expansion gives $\lambda(u_\mu)+a\Lambda_2<0$ for sufficiently small mass.
\end{proof}

\section{Failure of action minimization at small mass}\label{sec:counter}

\subsection{Persistence of a competing nodal state}
\begin{lemma}\label{lem:counter-criterion}
	Suppose that a fixed domain and fixed coefficients admit least energy normalized nodal solutions $u_\mu$ for all sufficiently small $\mu>0$. Assume that there is $\lambda_*\in\R$ such that, as $\mu\downarrow0$,
	\[
	\lambda(u_\mu)\longrightarrow\lambda_*,
	\qquad I_{\lambda(u_\mu)}(u_\mu)\longrightarrow0.
	\]
	Suppose also that, at frequency $\lambda_*$, there is a nodal solution $w_*$ with $I_{\lambda_*}(w_*)<0$. Assume that its linearization from $H^1_0$ to its dual is invertible. Then, for all sufficiently small $\mu$, there is a nodal solution $w_\mu$ at frequency $\lambda(u_\mu)$ satisfying \eqref{eq:counter-main}.
\end{lemma}
\begin{proof}
	Define $F:\R\times\Hh\to H^{-1}(\Omega)$ by
	\begin{align*}
		\langle F(\lambda,w),h\rangle
		={}&\left(a+b\int_\Omega|\nabla w|^2\dd\right)
		\int_\Omega\nabla w\cdot\nabla h\dd
		+\lambda\int_\Omega wh\dd
		-\int_\Omega|w|^{p-2}wh\dd,
		\qquad h\in\Hh.
	\end{align*}
	Thus $F(\lambda,w)=I_\lambda'(w)$, and $F(\lambda_*,w_*)=0$.
	The Sobolev embedding and $p<2^*$ imply that $F$ is continuously
	differentiable. Its derivative with respect to $w$ is
	\begin{align*}
		\langle D_wF(\lambda,w)z,h\rangle
		={}&\left(a+b\int_\Omega|\nabla w|^2\dd\right)
		\int_\Omega\nabla z\cdot\nabla h\dd\\
		&+2b\left(\int_\Omega\nabla w\cdot\nabla z\dd\right)
		\left(\int_\Omega\nabla w\cdot\nabla h\dd\right)
		+\lambda\int_\Omega zh\dd\\
		&-(p-1)\int_\Omega|w|^{p-2}zh\dd.
	\end{align*}
	By assumption, $D_wF(\lambda_*,w_*)$ is an isomorphism from $\Hh$ to
	$H^{-1}(\Omega)$. The implicit function theorem therefore gives an open
	interval $U$ containing $\lambda_*$ and a $C^1$ map
	$w:U\to\Hh$ such that
	\[
	w(\lambda_*)=w_*,\qquad F(\lambda,w(\lambda))=0
	\quad(\lambda\in U).
	\]
	In particular, $w(\lambda)\to w_*$ in $\Hh$ and hence in $L^2(\Omega)$
	as $\lambda\to\lambda_*$. Since the positive and negative part maps are
	continuous on $L^2$, and $w_*^\pm\ne0$, both $w(\lambda)^\pm$ remain
	nonzero for $\lambda$ sufficiently close to $\lambda_*$. Thus this branch
	consists of nodal solutions near $\lambda_*$.
	
	Continuity of $(\lambda,w)\mapsto I_\lambda(w)$ on
	$\R\times\Hh$ also yields
	\[
	I_\lambda(w(\lambda))\longrightarrow I_{\lambda_*}(w_*)<0
	\qquad\text{as }\lambda\to\lambda_*.
	\]
	Put $\alpha=-I_{\lambda_*}(w_*)>0$. By the two assumed limits for
	$u_\mu$, for all sufficiently small $\mu>0$ we have
	$\lambda(u_\mu)\in U$ and
	\[
	I_{\lambda(u_\mu)}(w(\lambda(u_\mu)))<-\frac\alpha2,
	\qquad
	I_{\lambda(u_\mu)}(u_\mu)>-\frac\alpha2.
	\]
	Consequently, $w_\mu:=w(\lambda(u_\mu))$ is a nodal solution at the
	same frequency as $u_\mu$, and
	\[
	I_{\lambda(u_\mu)}(w_\mu)<0,\qquad
	I_{\lambda(u_\mu)}(w_\mu)<I_{\lambda(u_\mu)}(u_\mu).
	\]
	This proves \eqref{eq:counter-main}.
\end{proof}

\subsection{Construction of a smooth domain and completion of the counterexample}
\begin{proof}[Proof of Theorem~\ref{thm:counter-main}]
	\noindent\textbf{Step 1. A solution on two separated rectangles.}
	Fix $N=2$, $a=1$ and any $p\in(4,6]$. Set
	\[
	q=\frac{p-2}{2},\qquad s=\frac1{2(p-4)}=\frac1{4(q-1)},
	\qquad R=(2p-7)^{1/q}>1,\qquad \tau=R+\sqrt{R^2-1}.
	\]
	Let $D_2$ be a square of side $\pi\sqrt2$. Take $D_1$ to be a rectangle with side lengths
	\[
	L=\pi\sqrt{1+\tau^2},\qquad W=\frac{\pi\sqrt{1+\tau^2}}{\tau}.
	\]
	Translate the rectangles so that their distance is positive. Both first Dirichlet eigenvalues equal one. Their areas satisfy
	\[
	|D_2|=2\pi^2,\qquad |D_1|=\pi^2(\tau+\tau^{-1})=2\pi^2R.
	\]
	The second eigenvalues are $1+g$ on $D_1$ and $5/2$ on $D_2$, where $g=3/(1+\tau^2)\in(0,3/2)$. Let $\psi_i$ be the positive $L^2$-normalized first eigenfunction on $D_i$, for $i=1,2$. On an $L\times W$ rectangle, with coordinates measured from one corner, it is given by
	\[
	\psi(x,y)=\frac2{\sqrt{LW}}\sin\frac{\pi x}{L}\sin\frac{\pi y}{W}.
	\]
	Thus, with $c_p=\int_0^1\sin^p(\pi t)\,dt$, the corresponding constants are
	\begin{equation}\label{eq:rectangle-constants}
		\kappa_i=\int_{D_i}|\psi_i|^p\dd=2^p|D_i|^{1-p/2}c_p^2,
		\qquad \frac{\kappa_2}{\kappa_1}=R^q=2p-7=\frac{s+1}{s}.
	\end{equation}
	Choose
	\begin{equation}\label{eq:counter-XY}
		X=(s/\kappa_1)^{1/q},\qquad \beta=\frac{1+s}{2X},
		\qquad x_0=\sqrt X,\qquad y_0=-\sqrt X.
	\end{equation}
	Choose $0<\eta<g$ and let $D_{2,\eta}=(1+\eta)^{-1/2}D_2$, keeping the rectangles separated. The first three eigenvalues of $\Omega_{0,\eta}=D_1\cup D_{2,\eta}$ are $1$, $1+\eta$ and $1+g$. Set
	\begin{equation}\label{eq:counter-parameters}
		b=\beta\eta^{(p-4)/(p-2)},\qquad \lambda_0=-(1+\eta).
	\end{equation}
	Put $r_\eta=(1+\eta)^{-1/2}$. Define the $L^2$ isometry $T_\eta:H^1_0(D_2)\to H^1_0(D_{2,\eta})$ by $(T_\eta v_2)(x)=r_\eta^{-1}v_2(x/r_\eta)$ for $v_2\in H^1_0(D_2)$. A change of variables gives
	$$
	\int|T_\eta v_2|^2=\int|v_2|^2,\qquad
	\int|\nabla T_\eta v_2|^2=(1+\eta)\int|\nabla v_2|^2,\qquad
	\int|T_\eta v_2|^p=(1+\eta)^q\int|v_2|^p.
	$$
	For $v_i\in H^1_0(D_i)$, write $u=\eta^{1/(p-2)}(v_1,T_\eta v_2)$. Set $A_i=\int_{D_i}|\nabla v_i|^2$, $M_i=\int_{D_i}v_i^2$, and $B_i=\int_{D_i}|v_i|^p$. The rescaled action is
	\begin{align}
		J_\eta(v_1,v_2):=\frac{I_{\lambda_0}(u)}{\eta^{2/(p-2)}}
		={}&\frac12[A_1+(1+\eta)A_2]-\frac{1+\eta}{2}(M_1+M_2)\notag\\
		&+\frac{\beta\eta}{4}[A_1+(1+\eta)A_2]^2
		-\frac\eta p[B_1+(1+\eta)^qB_2].\label{eq:counter-J}
	\end{align}
	The kernel of $J_0''$ is spanned by $(\psi_1,0)$ and $(0,\psi_2)$. Define
	\begin{equation}\label{eq:counter-P}
		P(x,y)=-\frac{x^2}{2}+\frac\beta4(x^2+y^2)^2
		-\frac1p(\kappa_1|x|^p+\kappa_2|y|^p).
	\end{equation}
	On this space, $J_\eta(x\psi_1,y\psi_2)=\eta P(x,y)+O(\eta^2)$ locally, together with two coordinate derivatives.
	Then $\kappa_1X^q=s$, $\kappa_2X^q=s+1$ and $2\beta X=s+1$. Since
	\[
	P_x=x[-1+\beta(x^2+y^2)-\kappa_1|x|^{p-2}],\qquad
	P_y=y[\beta(x^2+y^2)-\kappa_2|y|^{p-2}],
	\]
	the point $(x_0,y_0)$ is critical. Its value is strictly negative:
	\begin{equation}
		P(x_0,y_0)=-\frac X2+\frac{(s+1)X}{2}-\frac{(2s+1)X}{p}=\frac{X((p-4)s-2)}{2p}=-\frac{3X}{4p}<0.\label{eq:counter-negative}
	\end{equation}
	The Jacobian of the bracketed equations with respect to $x^2,y^2$ is
	\[
	H=\begin{pmatrix}\beta-qs/X&\beta\\\beta&\beta-q(s+1)/X\end{pmatrix}.
	\]
	Using $(q-1)s=1/4$ gives
	$$
	\det H
	=\frac{q^2s(s+1)}{X^2}-\frac{\beta q(2s+1)}{X}=\frac{q(s+1)}{X^2}\left((q-1)s-\frac12\right)
	=-\frac{q(s+1)}{4X^2}<0.
	$$
	Therefore
	\[
	D^2P(x_0,y_0)=2\operatorname{diag}(x_0,y_0)H\operatorname{diag}(x_0,y_0),
	\qquad \det D^2P(x_0,y_0)=-q(s+1)\ne0.
	\]
	Let $Z_0$ be the $L^2$-orthogonal complement of the two first eigenfunctions in $H^1_0(D_1)\oplus H^1_0(D_2)$. Denote its continuous dual by $Z_0^*$ and write
	\[
	(v_1,v_2)=(x\psi_1,y\psi_2)+z,\qquad z\in Z_0.
	\]
	For $h=(h_1,h_2)\in Z_0$, differentiation of \eqref{eq:counter-J} gives the normal equation
	\begin{align*}
		0={}&\left[1+\beta\eta\left(\int_{D_1}|\nabla v_1|^2\dd
		+(1+\eta)\int_{D_2}|\nabla v_2|^2\dd\right)\right]\\
		&\quad\times\left(\int_{D_1}\nabla v_1\cdot\nabla h_1\dd
		+(1+\eta)\int_{D_2}\nabla v_2\cdot\nabla h_2\dd\right)\\
		&-(1+\eta)\left(\int_{D_1}v_1h_1\dd+\int_{D_2}v_2h_2\dd\right)\\
		&-\eta\left(\int_{D_1}|v_1|^{p-2}v_1h_1\dd
		+(1+\eta)^q\int_{D_2}|v_2|^{p-2}v_2h_2\dd\right).
	\end{align*}
	At $\eta=0$, $z=0$ solves this equation for every $(x,y)$. Its derivative with respect to $z$ is
	\[
	(z,h)\longmapsto\sum_{i=1}^2
	\left(\int_{D_i}\nabla z_i\cdot\nabla h_i\dd-\int_{D_i}z_ih_i\dd\right).
	\]
	Since $z_i$ is orthogonal to the first eigenfunction on $D_i$, the next eigenvalues $1+g$ and $5/2$ give
	$$
	\sum_{i=1}^2\left(\int_{D_i}|\nabla z_i|^2\dd-\int_{D_i}z_i^2\dd\right)
	\ge\frac{g}{1+g}\int_{D_1}|\nabla z_1|^2\dd
	+\frac35\int_{D_2}|\nabla z_2|^2\dd\ge\frac{g}{1+g}\|z\|_{H^1_0(D_1)\oplus H^1_0(D_2)}^2.
	$$
	Thus the derivative is an isomorphism from $Z_0$ to $Z_0^*$.
	Since $p>4$, the functional $J_\eta$ is $C^4$ jointly in its variables near $\eta=0$. The implicit function theorem gives a $C^3$ solution $z=\zeta_\eta(x,y)$ for $(x,y)$ near $(x_0,y_0)$, with $\zeta_0(x,y)=0$.
	The identity
	\[
	\zeta_\eta(x,y)=\eta\int_0^1\partial_\eta \zeta_{t\eta}(x,y)\,dt
	\]
	shows that $\zeta_\eta=O(\eta)$ together with its first two derivatives in $(x,y)$.
	
	Set $k(x,y)=(x\psi_1,y\psi_2)$. Since $J_0'(k)=0$, one has $J_\eta'(k)=O(\eta)$ on a fixed neighborhood of $(x_0,y_0)$. Taylor's formula yields
	$$
	J_\eta(k+\zeta_\eta)
	=J_\eta(k)+J_\eta'(k)[\zeta_\eta]
	+\int_0^1(1-t)J_\eta''(k+t\zeta_\eta)[\zeta_\eta,\zeta_\eta]\,dt.
	$$
	The second and third terms are $O(\eta^2)$. The same bound holds after two derivatives in $(x,y)$. Thus
	\begin{equation}\label{eq:counter-reduced}
		J_\eta((x\psi_1,y\psi_2)+\zeta_\eta(x,y))
		=\eta P(x,y)+O(\eta^2).
	\end{equation}
	Write $\mathcal J(\eta,x,y)=J_\eta(k(x,y)+\zeta_\eta(x,y))$.
	It is $C^3$ in all its variables and $\mathcal J(0,x,y)=0$. The
	quotient has the exact extension
	\[
	\widehat{\mathcal J}(\eta,x,y)
	=\int_0^1\partial_\eta\mathcal J(t\eta,x,y)\,dt,
	\qquad \mathcal J(\eta,x,y)=\eta\widehat{\mathcal J}(\eta,x,y).
	\]
	Derivatives up to order two pass under this integral, so the extended quotient is $C^2$.
	Equation~\eqref{eq:counter-reduced} identifies
	$\widehat{\mathcal J}(0,x,y)=P(x,y)$. The implicit function theorem
	applied to $\nabla_{x,y}\widehat{\mathcal J}=0$, using the invertible
	Hessian $D^2P(x_0,y_0)$, therefore gives
	$x_\eta=x_0+O(\eta)$, $y_\eta=y_0+O(\eta)$.
	For either coordinate $t=x,y$, the derivative of the reduced functional is
	\[
	\partial_t[J_\eta(k+\zeta_\eta)]
	=J_\eta'(k+\zeta_\eta)[\partial_tk]
	+J_\eta'(k+\zeta_\eta)[\partial_t\zeta_\eta].
	\]
	The last term is zero because $\partial_t\zeta_\eta\in Z_0$ and the normal equation holds. At $(x_\eta,y_\eta)$, the derivative therefore vanishes on both kernel directions and on $Z_0$. Transforming back to the physical variables gives a weak solution $U_\eta$ on $\Omega_{0,\eta}$, with
	\begin{equation}\label{eq:counter-Uaction}
		I_{\lambda_0}(U_\eta)
		=\eta^{p/(p-2)}\big[P(x_0,y_0)+O(\eta)\big]<0.
	\end{equation}
	Its two nodal parts are nonzero by convergence to the opposite-sign first eigenfunctions on the two rectangles.
	
	To check nondegeneracy, write the Hessian at this critical point in the decomposition $\R^2\oplus Z_0$ as
	\[
	J_\eta''=
	\begin{pmatrix}A_\eta&B_\eta^*\\B_\eta&C_\eta\end{pmatrix}.
	\]
	The normal block $C_\eta$ is a small perturbation of the isomorphism above. Differentiating the normal equation gives
	$D_{(x,y)}\zeta_\eta=-C_\eta^{-1}B_\eta$.
	The Hessian of the reduced functional is consequently
	\[
	A_\eta-B_\eta^*C_\eta^{-1}B_\eta
	=\eta[D^2P(x_0,y_0)+O(\eta)],
	\]
	which is invertible for small positive $\eta$. Given arbitrary right-hand sides $(f,g)\in\R^2\oplus Z_0^*$, solve the block equation by
	\[
	t=(A_\eta-B_\eta^*C_\eta^{-1}B_\eta)^{-1}
	(f-B_\eta^*C_\eta^{-1}g),
	\qquad z=C_\eta^{-1}(g-B_\eta t).
	\]
	Hence $J_\eta''$ is invertible. The change of domain variables and the amplitude scaling are isomorphisms. The linearization in the original variables at $U_\eta$ is therefore invertible as well. Fix one such $\eta$ and the corresponding constant $b=\beta\eta^{(p-4)/(p-2)}>0$.
	
	\medskip
	\noindent\textbf{Step 2. Connecting the rectangles.}
	
	Join $D_1$ and $D_{2,\eta}$ by a horizontal rectangular passage of width $h>0$, with its ends extending into the two rectangles. The center line, length and placement of the passage remain fixed as $h$ tends to zero. Let $G_h$ denote the union of the rectangles and the passage. Choose a bounded domain $\Omega_h$ with smooth boundary such that
	\[
	\overline{G_h}\subset\Omega_h
	\subset\{x\in\mathbb R^2:\operatorname{dist}(x,\overline{G_h})<h\}.
	\]
	To construct it, we convolve the distance to $\overline{G_h}$ with a nonnegative mollifier supported in the ball of radius $h/16$. The mollified function differs from the distance by at most $h/16$. Choose a regular value between $h/4$ and $h/2$. Take the component of the corresponding sublevel set containing $\overline{G_h}$. The regular value theorem gives a smooth boundary and the displayed inclusions. In particular, $\Omega_h$ contains $\Omega_{0,\eta}$, and the excess region shrinks to the connecting line as $h\downarrow0$. Place all these domains inside one fixed rectangle $D$, and extend every Sobolev function by zero into $D$.
	
	The inclusion $H^1_0(\Omega_{0,\eta})\subset H^1_0(\Omega_h)$ holds. Suppose that $z_h\in H^1_0(\Omega_h)$ is bounded and converges weakly in $H^1_0(D)$ to $z$. Then
	\begin{equation}\label{eq:domain-limit}
		z\in H^1_0(\Omega_{0,\eta}).
	\end{equation}
	Indeed, compactness gives strong $L^2(D)$ convergence along a subsequence. Every compact set outside the two rectangles and the limiting center line is eventually disjoint from $\Omega_h$. Hence $z$ vanishes there. The line has zero area, so $z=0$ almost everywhere outside $\Omega_{0,\eta}$. The two rectangles have Lipschitz boundaries. The zero-extension characterization of $H^1_0$ therefore implies \eqref{eq:domain-limit}.
	
	For a bounded open set $G$, write $\Lambda_j(G)$ for its $j$th Dirichlet eigenvalue, repeated according to multiplicity. These facts and the eigenvalue minimax principle give
	\begin{equation}\label{eq:domain-spectrum}
		\Lambda_j(\Omega_h)\longrightarrow\Lambda_j(\Omega_{0,\eta})
		\quad\text{for every fixed }j.
	\end{equation}
	The inclusion gives $\Lambda_j(\Omega_h)\le\Lambda_j(\Omega_{0,\eta})$. For the reverse limit bound, choose the first $j$ orthonormal eigenfunctions on $\Omega_h$. The eigenvalue bound controls their gradient norms. Along a common subsequence they converge weakly in $H^1_0(D)$ and strongly in $L^2(D)$ to $j$ orthonormal functions in $H^1_0(\Omega_{0,\eta})$. For any linear combination, weak lower semicontinuity bounds its Dirichlet integral by the limiting upper eigenvalue times its squared $L^2$ norm. The minimax principle applied to their span gives the required lower bound.
	
	In particular, the first three eigenvalues tend to $1$, $1+\eta$, and $1+g$, respectively. The second eigenvalue on $\Omega_h$ is therefore simple for small $h$. Set
	\begin{equation}\label{eq:lambda-h}
		\lambda_h=-\Lambda_2(\Omega_h)\longrightarrow-(1+\eta)=\lambda_0.
	\end{equation}
	
	\medskip
	\noindent\textbf{Step 3. Persistence of the nodal solution.}
	
	Write $U=U_\eta$ and regard it as an element of every $H^1_0(\Omega_h)$ by zero extension. Define $F_h:H^1_0(\Omega_h)\to H^1_0(\Omega_h)^*$ by
	\begin{align}
		\langle F_h(u),z\rangle
		={}&\left(1+b\int_D|\nabla u|^2\dd\right)\int_D\nabla u\cdot\nabla z\dd
		+\lambda_h\int_Duz\dd-\int_D|u|^{p-2}uz\dd.
		\label{eq:Fh}
	\end{align}
	
	First,
	\begin{equation}\label{eq:small-residual}
		\|F_h(U)\|_{H^1_0(\Omega_h)^*}\longrightarrow0.
	\end{equation}
	Otherwise, there are unit vectors $z_h$ for which the pairings stay away from zero. By \eqref{eq:domain-limit}, a subsequence converges weakly to some $z\in H^1_0(\Omega_{0,\eta})$ and strongly in $L^2(D)$ and $L^p(D)$. Pass to the limit in \eqref{eq:Fh} with $u=U$. This gives the weak equation for $U$ at frequency $\lambda_0$, tested against $z$. The resulting value is zero, a contradiction.
	
	Let $c_U=1+b\int_D|\nabla U|^2\dd$. The derivative of \eqref{eq:Fh} is
	\begin{align}
		\langle F_h'(U)v,z\rangle
		={}&c_U\int_D\nabla v\cdot\nabla z\dd
		+2b\left(\int_D\nabla U\cdot\nabla v\dd\right)
		\left(\int_D\nabla U\cdot\nabla z\dd\right)\notag\\
		&+\lambda_h\int_Dvz\dd-(p-1)\int_D|U|^{p-2}vz\dd.
		\label{eq:Fh-linear}
	\end{align}
	If the uniform lower bound \eqref{eq:uniform-inverse} failed as $h\downarrow0$, there would be $v_h$ with $\|\nabla v_h\|_2=1$ and
	$\|F_h'(U)v_h\|_{H^1_0(\Omega_h)^*}\to0$.
	After passing to a subsequence, $v_h$ converges weakly to some $v\in H^1_0(\Omega_{0,\eta})$ and strongly in $L^2(D)\cap L^p(D)$. Moreover, weak convergence gives $\int_D\nabla U\cdot\nabla v_h\,dx\to\int_D\nabla U\cdot\nabla v\,dx$. Test \eqref{eq:Fh-linear} against a fixed function in $H^1_0(\Omega_{0,\eta})$ and pass to the limit. The result shows that $v$ lies in the kernel of the linearization at $U$. The latter is invertible, so $v=0$.
	
	It follows that $v_h\to0$ in $L^2$ and $L^p$ and that $\int_D\nabla U\cdot\nabla v_h\dd\to0$. Setting $z=v_h$ in \eqref{eq:Fh-linear} gives
	\[
	\langle F_h'(U)v_h,v_h\rangle=c_U+o(1),
	\]
	while the assumed small dual norm makes the left-hand side tend to zero. This contradiction proves
	\begin{equation}\label{eq:uniform-inverse}
		\|v\|_{H^1_0}\le M\|F_h'(U)v\|_{H^1_0(\Omega_h)^*}
	\end{equation}
	with $M$ independent of small $h$. After the Dirichlet Riesz identification on
	$H^1_0(\Omega_h)$, the operator $F_h'(U)$ is bounded and self-adjoint.
	By \eqref{eq:uniform-inverse}, the operator is injective and has closed range.
	The orthogonal complement of its range equals its kernel by
	self-adjointness, and is therefore zero. The range is dense and closed,
	so it is the whole Hilbert space. Undoing the Riesz identification gives
	surjectivity onto $H^1_0(\Omega_h)^*$ and the stated uniformly bounded
	inverse.
	
	Next estimate the variation of the derivative uniformly in $h$. Extend $u,v,z$ by zero to the common rectangle $D$. For $\|u-U\|_{H^1_0(D)}\le1$, the Sobolev embedding on $D$ and the inequality
	\[
	\big||u|^{p-2}-|U|^{p-2}\big|
	\le C\big(|u|+|U|\big)^{p-3}|u-U|
	\]
	give, by H\"older's inequality,
	\[
	\left|\int_D\big(|u|^{p-2}-|U|^{p-2}\big)vz\,dx\right|
	\le C\|u-U\|_{H^1_0(D)}\|v\|_{H^1_0(D)}\|z\|_{H^1_0(D)}.
	\]
	The difference of the Kirchhoff terms satisfies the same bound by Cauchy-Schwarz. Consequently,
	\[
	\|F_h'(u)-F_h'(U)\|\le C\|u-U\|_{H^1_0(D)},
	\]
	where $C$ is independent of $h$. Combine this estimate with \eqref{eq:small-residual} and \eqref{eq:uniform-inverse}. This gives an exact solution $W_h$ with
	\begin{equation}\label{eq:Wh}
		F_h(W_h)=0,\qquad \|W_h-U\|_{H^1_0(D)}\longrightarrow0.
	\end{equation}
	Indeed, writing $W_h=U+v$, we apply the contraction mapping theorem to
	\[
	v\longmapsto-[F_h'(U)]^{-1}
	\big(F_h(U)+F_h(U+v)-F_h(U)-F_h'(U)v\big).
	\]
	Choose a fixed radius $r$ so that $MCr<1/2$. Then choose $h$ so that $M\|F_h(U)\|<r/2$. The map sends the ball into itself and is a contraction. Its fixed point also satisfies
	$\|v\|\le2M\|F_h(U)\|\to0$.
	
	By \eqref{eq:Wh}, both nodal parts remain nonzero and
	\[
	I_{\lambda_h}(W_h)\longrightarrow I_{\lambda_0}(U)<0.
	\]
	The convergence $F_h'(W_h)-F_h'(U)\to0$ in operator norm and the uniform inverse bound imply that $F_h'(W_h)$ is invertible for small $h$.
	
	\medskip
	\noindent\textbf{Step 4. Comparison at small mass.}
	
	Fix a sufficiently small $h>0$ and set
	\[
	\Omega=\Omega_h,\qquad \lambda_*=-\Lambda_2(\Omega),\qquad w_*=W_h.
	\]
	Fix the domain, $b$ and $w_*$. Since $N=2$ and $4<p\le6=\pc$, Theorem~\ref{thm:small} applies without a star-shapedness assumption. The second eigenvalue is simple, so $\mathbb S_2=\{\phi_2,-\phi_2\}$ for a normalized second eigenfunction $\phi_2$. By \eqref{eq:normal-W-odd} and the evenness of $q$, we have $v_\mu(-\phi_2)=-v_\mu(\phi_2)$, and $\Psi(\mu,\cdot)$ takes the same value at both directions. Both directions therefore minimize the reduced energy. The unique normal solution and the coordinate representation in Lemma~\ref{lem:critical-correspondence} leave exactly these two opposite constrained critical points in the coordinate neighborhood. Theorem~\ref{thm:small} places every least energy normalized nodal solution in that neighborhood and identifies both reduced minima as least energy normalized nodal solutions. Thus they form the unique least energy nodal pair for sufficiently small masses. Equations~\eqref{eq:smallenergy-main} and \eqref{eq:smallfrequency-main} give
	\[
	\lambda(u_\mu)\longrightarrow-\Lambda_2(\Omega)=\lambda_*,
	\qquad
	I_{\lambda(u_\mu)}(u_\mu)
	=\mnd(\mu)+\frac{\lambda(u_\mu)\mu}{2}\longrightarrow0.
	\]
	Lemma~\ref{lem:counter-criterion} now gives \eqref{eq:counter-main}. Testing a nodal weak solution with its two sign parts shows that it belongs to the nodal Nehari set. Hence
	\[
	\inf_{z\in\mathcal N_{\lambda(u_\mu)}^{\nod}}I_{\lambda(u_\mu)}(z)
	\le I_{\lambda(u_\mu)}(w_\mu)
	<I_{\lambda(u_\mu)}(u_\mu).
	\] The proof is now complete.
\end{proof}

\section*{Conclusions, perspectives and open problems}

The results of this paper reveal a rich interaction between constrained energy minimization, action ground states and concentration phenomena for nonlocal Kirchhoff equations. In particular, the large-mass regime exhibits a remarkable geometric structure: the two nodal components concentrate at an optimal pair of points determined by the packing geometry of the domain, whereas the small-mass regime is governed by the second Dirichlet eigenspace and a finite-dimensional selection mechanism. The failure of action minimization at small masses further shows that these two variational viewpoints cannot be identified without additional assumptions.
Several questions naturally arise from this analysis.

\begin{openproblem}[Optimality of the action characterization threshold]
	Can the sufficient mass threshold obtained in Theorem~1.3 be characterized intrinsically or improved? In particular, is there a sharp threshold separating the regime in which every least-energy normalized nodal solution is an action ground state from the regime in which this property may fail?\end{openproblem}

\begin{openproblem}[Geometric refinement of two-peak concentration]
	The concentration centers approach the set of optimal two-ball configurations of the domain. Can one obtain sharper convergence rates, or even identify the next-order selection mechanism when this optimal configuration is not unique? This question should involve the local geometry of the boundary and the degeneracy of the maximizing configurations of the packing functional.\end{openproblem}

\begin{openproblem}[Small-mass spectral selection and action failure]
	The counterexample in Theorem~1.6 suggests investigating whether the failure of action minimization at small mass is governed by the spectral structure of the second Dirichlet eigenspace. Can one formulate geometric or spectral conditions ensuring that this phenomenon occurs, or alternatively guaranteeing action minimization for sufficiently small masses?
\end{openproblem}

These problems would clarify how the nonlocal Kirchhoff coupling links the spectral structure of the linearized problem, the geometry of the domain and the global variational character of normalized nodal solutions.

\section*{Declarations}
\subsection*{Data availability} There is no associated data to this paper.
\subsection*{Conflict of interest} The authors have no other conflict of interest to declare that are relevant to the content
of this article.

\subsection*{Acknowledgments} The research of V.D.~R\u adulescu was supported by the AGH University of Krak\'ow under grant no. 16.16.420.054, funded by the Polish Ministry of Science and Higher Education. V.D. R\u adulescu's research was produced within the research group ``Discrete and Continuous Dynamical Systems" at the Brno University of Technology. Da-Bin Wang gratefully acknowledges the support of the National Natural Science Foundation of China (Grant No.12671138), the Natural Science Foundation of Guangdong (2025A1515012082) and STU Scientific Research Initiation Grant (NTF22031).


\begin{thebibliography}{99}
	
	\bibitem{bartschsoave}
	T. Bartsch and N. Soave,
	A natural constraint approach to normalized solutions of nonlinear Schr\"odinger equations and systems,
	\emph{J. Funct. Anal.} \textbf{272} (2017), 4998-5037.
	\href{https://doi.org/10.1016/j.jfa.2017.01.025}{doi:10.1016/j.jfa.2017.01.025}.
	
	\bibitem{geo:BW}
	H. Berestycki and J. Wei,
	On least energy solutions to a semilinear elliptic equation in a strip,
	\emph{Discrete Contin. Dyn. Syst.} \textbf{28} (2010), 1083-1099.
	\href{https://doi.org/10.3934/dcds.2010.28.1083}{doi:10.3934/dcds.2010.28.1083}.
	
	\bibitem{cassani}
	D. Cassani, Z. Liu, C. Tarsi and J. Zhang,
	Multiplicity of sign-changing solutions for Kirchhoff-type equations,
	\emph{Nonlinear Anal.} \textbf{186} (2019), 145-161.
	\href{https://doi.org/10.1016/j.na.2019.01.025}{doi:10.1016/j.na.2019.01.025}.
	
	\bibitem{chentang}
	S. Chen and X. Tang,
	Normalized solutions for Kirchhoff equations with Sobolev critical exponent and mixed nonlinearities,
	\emph{Math. Ann.} \textbf{391} (2025), 2783-2836.
	\href{https://doi.org/10.1007/s00208-024-02982-x}{doi:10.1007/s00208-024-02982-x}.
	
	\bibitem{correiafigueira}
	S. Correia, M. Figueira,
	A note on bifurcations from eigenvalues of the Dirichlet-Laplacian with arbitrary multiplicity,
	Nonlinear Differ. Equ. Appl. 30 (2023), article 37.
	
	\bibitem{action}
	C. De Coster, S. Dovetta, D. Galant and E. Serra,
	An action approach to nodal and least energy normalized solutions for nonlinear Schr\"odinger equations,
	\emph{Ann. Inst. H. Poincar\'e Anal. Non Lin\'eaire} \textbf{43} (2026), 1339-1365.
	\href{https://doi.org/10.4171/AIHPC/160}{doi:10.4171/AIHPC/160}.
	
	\bibitem{dengshuai}
	Y. Deng and W. Shuai,
	Sign-changing multi-bump solutions for Kirchhoff-type equations in $\mathbb R^3$,
	\emph{Discrete Contin. Dyn. Syst.} \textbf{38} (2018), 3139-3168.
	\href{https://doi.org/10.3934/dcds.2018137}{doi:10.3934/dcds.2018137}.
	
	\bibitem{dengpengshuai}
	Y. Deng, S. Peng and W. Shuai,
	Existence and asymptotic behavior of nodal solutions for the Kirchhoff-type problems in $\mathbb R^3$,
	\emph{J. Funct. Anal.} \textbf{269} (2015), 3500-3527.
	\href{https://doi.org/10.1016/j.jfa.2015.09.012}{doi:10.1016/j.jfa.2015.09.012}.
	
	\bibitem{dovettaserratilli}
	S. Dovetta, E. Serra and P. Tilli,
	Action versus energy ground states in nonlinear Schr\"odinger equations,
	\emph{Math. Ann.} \textbf{385} (2023), 1545-1576.
	\href{https://doi.org/10.1007/s00208-022-02382-z}{doi:10.1007/s00208-022-02382-z}.
	
	\bibitem{fengl}
	X. Feng, H. Liu and Z. Zhang,
	Normalized solutions for Kirchhoff type equations with combined nonlinearities: The Sobolev critical case,
	\emph{Discrete Contin. Dyn. Syst.} \textbf{43} (2023), 2935-2972.
	\href{https://doi.org/10.3934/dcds.2023035}{doi:10.3934/dcds.2023035}.
	
	\bibitem{figueiredosantos}
	G. M. Figueiredo and J. R. Santos J\'unior,
	Existence of a least energy nodal solution for a Schr\"odinger-Kirchhoff equation with potential vanishing at infinity,
	\emph{J. Math. Phys.} \textbf{56} (2015), article 051506.
	\href{https://doi.org/10.1063/1.4921639}{doi:10.1063/1.4921639}.
	
	\bibitem{figueiredonascimento}
	G. M. Figueiredo and R. G. Nascimento,
	Existence of a nodal solution with minimal energy for a Kirchhoff equation,
	\emph{Math. Nachr.} \textbf{288} (2015), 48-60.
	\href{https://doi.org/10.1002/mana.201300195}{doi:10.1002/mana.201300195}.
	
	\bibitem{geo:Frank}
	R. L. Frank,
	\emph{Ground States of Semi-Linear PDEs}, lecture notes, 2014.
	\href{https://www.math.lmu.de/~frank/luminy140202.pdf}{Source}.
	
	\bibitem{geo:GT}
	D. Gilbarg and N. S. Trudinger,
	\emph{Elliptic Partial Differential Equations of Second Order},
	Classics in Mathematics, Springer, Berlin, 2001.
	\href{https://doi.org/10.1007/978-3-642-61798-0}{doi:10.1007/978-3-642-61798-0}.
	
	\bibitem{helv}
	Q. He, Z. Lv, Y. Zhang and X. Zhong,
	Existence and blow up behavior of positive normalized solution to the Kirchhoff equation with general nonlinearities: Mass super-critical case,
	\emph{J. Differential Equations} \textbf{356} (2023), 375-406.
	\href{https://doi.org/10.1016/j.jde.2023.01.039}{doi:10.1016/j.jde.2023.01.039}.
	
	\bibitem{geo:Kwong}
	M. K. Kwong,
	Uniqueness of positive solutions of $\Delta u-u+u^p=0$ in $\R^N$,
	\emph{Arch. Rational Mech. Anal.} \textbf{105} (1989), 243-266.
	\href{https://doi.org/10.1007/BF00251502}{doi:10.1007/BF00251502}.
	
	\bibitem{linie}
	Q. Li, J. Nie, W. Wang and J. Zhang,
	Existence and asymptotic behavior of localized nodal solutions for a class of Kirchhoff-type equations,
	\emph{J. Geom. Anal.} \textbf{31} (2021), 12411-12445.
	\href{https://doi.org/10.1007/s12220-021-00722-0}{doi:10.1007/s12220-021-00722-0}.
	
	\bibitem{geo:LiNirenberg}
	Y. Y. Li and L. Nirenberg,
	The Dirichlet problem for singularly perturbed elliptic equations,
	\emph{Comm. Pure Appl. Math.} \textbf{51} (1998), 1445--1490.
	\href{https://sites.math.rutgers.edu/~yyli/linirenberg1998.pdf}{Source}.
	
	\bibitem{geo:Lions}
	P.-L. Lions,
	The concentration-compactness principle in the calculus of variations. The locally compact case, part 1,
	\emph{Ann. Inst. H. Poincar\'e Anal. Non Lin\'eaire} \textbf{1} (1984), 109-145.
	\href{https://www.numdam.org/articles/AIHPC_1984__1_2_109_0/}{Source}.
	
	
	\bibitem{lubounded}
	S. S. Lu,
	Signed and sign-changing solutions for a Kirchhoff-type equation in bounded domains,
	\emph{J. Math. Anal. Appl.} \textbf{432} (2015), 965-982.
	\href{https://doi.org/10.1016/j.jmaa.2015.07.033}{doi:10.1016/j.jmaa.2015.07.033}.
	
	\bibitem{luowang}
	X. Luo and Q. Wang,
	Existence and asymptotic behavior of high energy normalized solutions for the Kirchhoff type equations in $\mathbb R^3$,
	\emph{Nonlinear Anal. Real World Appl.} \textbf{33} (2017), 19-32.
	\href{https://doi.org/10.1016/j.nonrwa.2016.06.001}{doi:10.1016/j.nonrwa.2016.06.001}.
	
	\bibitem{maozhang}
	A. Mao and Z. Zhang,
	Sign-changing and multiple solutions of Kirchhoff type problems without the P.S. condition,
	\emph{Nonlinear Anal.} \textbf{70} (2009), 1275-1287.
	\href{https://doi.org/10.1016/j.na.2008.02.011}{doi:10.1016/j.na.2008.02.011}.
	
	\bibitem{noris}
	B. Noris, H. Tavares and G. Verzini,
	Existence and orbital stability of the ground states with prescribed mass for the $L^2$-critical and supercritical NLS on bounded domains,
	\emph{Anal. PDE} \textbf{7} (2014), 1807-1838.
	\href{https://doi.org/10.2140/apde.2014.7.1807}{doi:10.2140/apde.2014.7.1807}.
	
	\bibitem{geo:NW}
	E. S. Noussair and J. Wei,
	On the effect of domain geometry on the existence of nodal solutions in singular perturbations problems,
	\emph{Indiana Univ. Math. J.} \textbf{46} (1997), 1255-1272.
	\href{https://doi.org/10.1512/iumj.1997.46.1401}{doi:10.1512/iumj.1997.46.1401}.
	
	\bibitem{pierotti}
	D. Pierotti and G. Verzini,
	Normalized bound states for the nonlinear Schr\"odinger equation in bounded domains,
	\emph{Calc. Var. Partial Differential Equations} \textbf{56} (2017), article 133.
	\href{https://doi.org/10.1007/s00526-017-1232-7}{doi:10.1007/s00526-017-1232-7}.
	
	\bibitem{qizou}
	S. Qi and W. Zou,
	Exact number of positive solutions for the Kirchhoff equation,
	\emph{SIAM J. Math. Anal.} \textbf{54} (2022), 5424-5446.
	\href{https://doi.org/10.1137/21M1445879}{doi:10.1137/21M1445879}.
	
	\bibitem{shuai}
	W. Shuai,
	Sign-changing solutions for a class of Kirchhoff-type problem in bounded domains,
	\emph{J. Differential Equations} \textbf{259} (2015), 1256-1274.
	\href{https://doi.org/10.1016/j.jde.2015.02.040}{doi:10.1016/j.jde.2015.02.040}.
	
	\bibitem{sunli}
	J. Sun, L. Li, M. Cencelj and B. Gabrov\v{s}ek,
	Infinitely many sign-changing solutions for Kirchhoff type problems in $\mathbb R^3$,
	\emph{Nonlinear Anal.} \textbf{186} (2019), 33-54.
	\href{https://doi.org/10.1016/j.na.2018.10.007}{doi:10.1016/j.na.2018.10.007}.
	
	\bibitem{tang}
	X. H. Tang and B. Cheng,
	Ground state sign-changing solutions for Kirchhoff type problems in bounded domains,
	\emph{J. Differential Equations} \textbf{261} (2016), 2384-2402.
	\href{https://doi.org/10.1016/j.jde.2016.04.032}{doi:10.1016/j.jde.2016.04.032}.
	
	\bibitem{wangdabin2020}
	D.-B. Wang,
	Least energy sign-changing solutions of Kirchhoff-type equation with critical growth,
	\emph{J. Math. Phys.} \textbf{61} (2020), 011501.
	\href{https://doi.org/10.1063/1.5074163}{doi:10.1063/1.5074163}.
	
	\bibitem{wangchang}
	Q. Wang and X. Chang,
	Normalized solutions of $L^2$-supercritical Kirchhoff equations in bounded domains,
	\emph{J. Geom. Anal.} \textbf{34} (2024), article 358.
	\href{https://doi.org/10.1007/s12220-024-01793-5}{doi:10.1007/s12220-024-01793-5}.
	
	\bibitem{wangchang2026}
	Q. Wang, X. Chang,
	Multiplicity and least energy sign-changing normalized solutions for a Kirchhoff equation on bounded domains,
	preprint (2026), \href{https://arxiv.org/abs/2611.07199}{arXiv:2611.07199}.
	
	\bibitem{yenodal}
	H. Ye,
	The existence of least energy nodal solutions for some class of Kirchhoff equations and Choquard equations in $\mathbb R^N$,
	\emph{J. Math. Anal. Appl.} \textbf{431} (2015), 935-954.
	\href{https://doi.org/10.1016/j.jmaa.2015.06.012}{doi:10.1016/j.jmaa.2015.06.012}.
	
	\bibitem{yesharp}
	H. Ye,
	The sharp existence of constrained minimizers for a class of nonlinear Kirchhoff equations,
	\emph{Math. Methods Appl. Sci.} \textbf{38} (2015), 2663-2679.
	\href{https://doi.org/10.1002/mma.3247}{doi:10.1002/mma.3247}.
	
	\bibitem{zhangcritical}
	H. Zhang,
	Ground state and nodal solutions for critical Schr\"odinger-Kirchhoff-type Laplacian problems,
	\emph{J. Fixed Point Theory Appl.} \textbf{23} (2021), article 34.
	\href{https://doi.org/10.1007/s11784-021-00870-4}{doi:10.1007/s11784-021-00870-4}.
	
	\bibitem{zhangquasilinear}
	H. Zhang,
	Sign-changing solutions for quasilinear elliptic equation with critical exponential growth,
	\emph{J. Appl. Math. Comput.} \textbf{69} (2023), 2595-2616.
	\href{https://doi.org/10.1007/s12190-023-01849-9}{doi:10.1007/s12190-023-01849-9}.
	
	\bibitem{penghuizhang}
	P. Zhang,
	Normalized solutions for Kirchhoff equations on bounded domains with Sobolev critical or subcritical exponent,
	\emph{Z. Angew. Math. Phys.} \textbf{76} (2025), article 120.
	\href{https://doi.org/10.1007/s00033-025-02502-0}{doi:10.1007/s00033-025-02502-0}.
	
	\bibitem{zhangperera}
	Z. Zhang and K. Perera,
	Sign changing solutions of Kirchhoff type problems via invariant sets of descent flow,
	\emph{J. Math. Anal. Appl.} \textbf{317} (2006), 456-463.
	\href{https://doi.org/10.1016/j.jmaa.2005.06.102}{doi:10.1016/j.jmaa.2005.06.102}.
	
	\bibitem{zhuliliang}
	X. Zhu, F. Li and Z. Liang,
	Normalized solutions of a transmission problem of Kirchhoff type,
	\emph{Calc. Var. Partial Differential Equations} \textbf{60} (2021), article 192.
	\href{https://doi.org/10.1007/s00526-021-02064-9}{doi:10.1007/s00526-021-02064-9}.
	
	
\end{thebibliography}
\end{document}